\documentclass{amsart}

\usepackage{amsfonts, amssymb, amsmath, eucal, verbatim, amsthm, amscd, enumerate, mathtools}
\usepackage[utf8]{inputenc}
\usepackage{newunicodechar}

\usepackage{graphicx}
\usepackage{framed}
\usepackage{tikz}
\usepackage{enumitem}
\usepackage{bbm}

\usepackage{ascmac}
\usepackage{ulem}
\usepackage[hidelinks]{hyperref}
\usepackage{cleveref}
\newif\ifshortpreview

\newtheorem{theorem}{Theorem}[section]
\newtheorem{lemma}[theorem]{Lemma}
\newtheorem{proposition}[theorem]{Proposition}

\newtheorem{corollary}[theorem]{Corollary}
\theoremstyle{definition}
\newtheorem{definition}[theorem]{Definition}
\newtheorem{example}[theorem]{Example}

\theoremstyle{remark}
\newtheorem*{remark}{Remark}
\newtheorem{numberedremark}[theorem]{Remark}

\newcommand{\vertiii}[1]{{\left\vert\kern-0.25ex\left\vert\kern-0.25ex\left\vert #1 
\right\vert\kern-0.25ex\right\vert\kern-0.25ex\right\vert}}
\newcommand{\R}{{\mathbb R}}
\newcommand{\indep}{\mathrel{\perp\!\!\!\perp}}

\numberwithin{equation}{section}

\usepackage{setspace}

\def\1{\textbf{\rm 1}}

\def\XXint#1#2#3{{\setbox0=\hbox{$#1{#2#3}{\int}$}
\vcenter{\hbox{$#2#3$}}\kern-.5\wd0}}

\makeatletter
\@namedef{subjclassname@2020}{\textup{2020} Mathematics Subject Classification}
\makeatother

\begin{document}

\author[Ammari]{Bader Ammari}
\address[]{Department of Mathematics, ETH Z\"{u}rich, R\"{a}mistrasse 101, CH-8092 Z\"{u}rich, Switzerland}
\email{bader.ammari@math.ethz.ch}
\author[Nakamura]{Shohei Nakamura}
\address[Shohei Nakamura]{School of Mathematics, The Watson Building, University of Birmingham, Edgbaston, Birmingham, B15 2TT, England.}
\email{s.nakamura@bham.ac.uk}
\author[Tsuji]{Hiroshi Tsuji}
\address[Hiroshi Tsuji]{Department of Mathematics, Institute of Science Tokyo, 2-12-1 Ookayama, Meguro-ku, Tokyo 152-8551,
Japan}
\email{tsujihiroshi@math.sci.isct.ac.jp}

\title[Entropy power Brascamp--Lieb inequalities]{A Brascamp--Lieb inequality for the Gaussian relative entropy power}

\begin{abstract}
We introduce and develop a general framework for inequalities
involving Gaussian relative entropy power. Our approach draws on
three recent works.
The first is the Gaussian relative entropy power inequality of
Aishwarya and Li, whose motivation came from the Gaussian
Brunn--Minkowski inequality. The second is the general framework
of Aras and Courtade for inequalities involving Shannon entropy
power. The third is the work of Milman, Nakamura and Tsuji on
the forward--reverse Brascamp--Lieb inequality with Gaussian
weights and its application to convex geometry.
Our framework gives a unified entropic interpretation of several
inequalities in convex geometry, including the Gaussian
Brunn--Minkowski inequality, the Gaussian correlation inequality,
the Gaussian conjugate Milman--Pajor inequality and the Gaussian
(B)-theorem.
It also yields new entropic inequalities, including the following
version of Aishwarya and Li's inequality for independent random vectors.
Let $\lambda \in [0,1]$, let $G$ be a standard Gaussian random
vector and let $X_0,X_1$ be independent centered random vectors
with strongly log-concave distributions. Then
\[
 (1-\lambda)e^{-\frac2n D(X_0\|G)}
 +\lambda e^{-\frac2n D(X_1\|G)}
 \le e^{-\frac2n D(\sqrt{1-\lambda}\,X_0+\sqrt{\lambda}\,X_1\|G)}. 
\]
\end{abstract}

\maketitle

\section{Introduction}


Let $X$ be a random vector in $\R^n$ with density $\rho_X$ and a finite
second moment. Its Shannon entropy is
\[
 h(X):=-\int_{\R^n}\rho_X(x)\log\rho_X(x)\,dx.
\]
For a symmetric positive definite matrix $\Sigma$, let
$G_\Sigma\sim\gamma_\Sigma$ be a centered Gaussian random vector with covariance $\Sigma$. When $\Sigma={\rm id}_n$, we denote $G=G_{{\rm id}_n}$ and $\gamma = \gamma_{{\rm id}_n}$, which is a standard Gaussian random vector and measure, respectively. Then the density and entropy of $G_\Sigma$ are given by
\[
 \gamma_\Sigma(x)
 =\frac{1}
       {\det(2\pi\Sigma)^{1/2}}e^{-\frac12\langle x,\Sigma^{-1}x\rangle},
 \qquad
 h(G_\Sigma)=\frac n2\log(2\pi e)+\frac12\log\det\Sigma.
\]
The entropy maximization principle singles out Gaussian random
vectors. It states that among all random vectors with
a given covariance matrix, Gaussian random vectors maximize Shannon
entropy. More precisely,
\[
 h(X)\le h(G_{{\rm Cov}(X)}),\qquad
 {\rm Cov}(X):=\mathbb E[X\otimes X]-\mathbb E X\otimes\mathbb E X,
\]
with equality if and only if { $X \overset{d}{=} G_{{\rm Cov}(X)} + \mathbb{E}[X]$}   
(see, for example, \cite[Lemma~5]{Dembo_Cover_Thomas}).

The relative entropy with respect to a Gaussian measure gives a natural
interpretation of this maximization principle.
We write $D(X\|Y)$ for the relative entropy of the law of $X$
with respect to the law of $Y$. For a Gaussian reference law,
\[
 D(X\|G_\Sigma)
 :=\int_{\R^n}\rho_X(x)\log\frac{\rho_X(x)}{\gamma_\Sigma(x)}\,dx.
\]
Substituting the expression for the Gaussian density gives
\begin{equation}\label{e:Shannon-Relative}
 D(X\|G_\Sigma)
 =-h(X)+\frac n2\log(2\pi)+\frac12\log\det\Sigma
   +\frac12\mathbb E\langle X,\Sigma^{-1}X\rangle.
\end{equation}
If $X$ is centered, that is, $\mathbb E X=0$, then
\[
 D(X\|G_{{\rm Cov}(X)})=h(G_{{\rm Cov}(X)})-h(X)\ge0,
\]
with equality if and only if {$X \overset{d}{=} G_{{\rm Cov}(X)}$.}
Thus, the relative entropy of $X$ with respect to the centered Gaussian with the same covariance measures the deficit in the entropy maximization principle and hence quantifies how far $X$ is from being Gaussians.
This is one reason why entropy has such
a wide range of applications in the natural sciences.
Throughout this paper, we call $D(X \| G_\Sigma)$ the Gaussian relative entropy for brevity. 

\medskip
\noindent\textbf{The entropy power inequality.}
The Gaussian entropy maximization principle is one of the most
fundamental examples in the broader theory of entropic inequalities.
Among these inequalities, we are particularly interested in the
entropy power inequality of Shannon and Stam.
Let $X_0,X_1$ be independent random vectors in $\R^n$ with densities
and finite second moments, and let $\lambda\in[0,1]$.
In the form used by Lieb~\cite[Theorem~6]{Lieb}, the Shannon--Stam inequality 
reads
\begin{equation}\label{e:ShannonStamClassic}
 h\bigl(\sqrt{1-\lambda}\,X_0+\sqrt{\lambda}\,X_1\bigr)
 \ge (1-\lambda)h(X_0)+\lambda h(X_1).
\end{equation}
The random vector $\sqrt{1-\lambda}\,X_0+\sqrt{\lambda}\,X_1$ provides a covariance-preserving average of $X_0$ and $X_1$. The inequality~\eqref{e:ShannonStamClassic}
expresses the concavity of Shannon entropy with respect to this
averaging operation (see also \cite[Theorem~7]{Dembo_Cover_Thomas}).
In fact, Shannon entropy satisfies a stronger, dimension-dependent
form of exponential concavity, by the so-called entropy power $e^{\frac2n h(\cdot)}$: 
\begin{equation}\label{e:EPIClassic}
 e^{\frac2n h(\sqrt{1-\lambda}\,X_0+\sqrt{\lambda}\,X_1)}
 \ge (1-\lambda)e^{\frac2n h(X_0)}+\lambda e^{\frac2n h(X_1)}.
\end{equation}
We call this inequality the entropy power inequality (the EPI for brevity). 
Shannon~\cite[Theorem~15]{Shannon} stated \eqref{e:EPIClassic},
and Stam~\cite{Stam} proved it.
For fixed inputs, \eqref{e:EPIClassic} gives a stronger bound than
\eqref{e:ShannonStamClassic} by the arithmetic--geometric mean inequality.
Conversely, as Lieb~\cite{Lieb} observed, rescaling the inputs in
\eqref{e:ShannonStamClassic} yields \eqref{e:EPIClassic}. Thus the
two formulations involving the Shannon entropies 
are equivalent.
For further background on the EPI in information theory, see the
survey by Dembo, Cover and Thomas~\cite{Dembo_Cover_Thomas}.

One application of the Shannon--Stam inequality is a short proof that entropy is
nondecreasing along the dyadic subsequence in the central limit
theorem. Let $X_1,X_2,\ldots$ be independent copies of $X$ and
suppose that $h(X)$ is finite.
Applying \eqref{e:ShannonStamClassic} with $\lambda=1/2$ to the
normalized sums of two independent blocks of equal size shows that
doubling the number of summands cannot decrease the entropy of the
normalized sum.
As recounted in the introduction to~\cite{ABBN}, Lieb~\cite{Lieb}
conjectured that Shannon entropy is nondecreasing at every step,
as the number of summands increases by one.
Artstein, Ball, Barthe and Naor~\cite[Theorem~1]{ABBN} proved this
long-standing conjecture, establishing the inequality in the following display.
\begin{equation}\label{e:ABBN}
 h\left(\frac1{\sqrt N}\sum_{i=1}^N X_i\right)
 \le h\left(\frac1{\sqrt{N+1}}\sum_{i=1}^{N+1}X_i\right)
 \longrightarrow h(G_{{\rm Cov}(X)})\qquad (N\to\infty).
\end{equation}
The convergence follows from Barron's entropic central limit
theorem~\cite{Barron}. For the multivariate version, see
Bobkov, Chistyakov and G\"otze~\cite[Theorem~6.1]{BCG}.
For generalizations and simpler proofs, see also Barron~\cite{Barron},
Madiman and Barron~\cite{Madiman_Barron}, Tulino and
Verd\'u~\cite{Tulino_Verdu}, Shlyakhtenko~\cite{Shlyakhtenko}, Courtade~\cite{Courtade_Monotonicity} and Bobkov~\cite{Bobkov19}.
Entropy jumps and quantitative stability estimates are closely
related topics. For results in this direction, see
Ball, Barthe and Naor~\cite{BBN}, Ball and Nguyen~\cite{Ball_Nguyen},
Courtade, Fathi and Pananjady~\cite{CFP}, Eldan and Mikulincer~\cite{EM}
and Bizeul~\cite{Bizeul}.

{
On the one hand, as we have seen, the Shannon entropy satisfies the fundamental concavity inequality~\eqref{e:ShannonStamClassic}, 
which can be strengthened to~\eqref{e:EPIClassic} by introducing the entropy power. 
On the other hand, the Gaussian relative entropy also plays a fundamental role in quantifying the discrepancy between random vectors and Gaussian random vectors. 
Motivated by these observations, in this paper, we establish general inequalities involving an entropy power associated with Gaussian relative entropy. We now present two examples of inequalities that follow from our main theorems. Further examples are given in Section~\ref{sec:Applications}.
}

\medskip
\noindent\textbf{Entropy power relative to a Gaussian.}

Our first example concerns an analogue of the EPI for the Gaussian relative entropy. 
The EPI in the form \eqref{e:ShannonStamClassic} admits an equivalent
formulation in terms of the Gaussian relative entropy.
Recall that $G=G_{{\rm id}_n}$ is a standard Gaussian random vector.
If $X_0$ and $X_1$ are independent and centered, then
\eqref{e:Shannon-Relative} allows us to rewrite
\eqref{e:ShannonStamClassic} as
\begin{equation}\label{e:Gauss-ShannonStamClassic}
 D\bigl(\sqrt{1-\lambda}\,X_0+\sqrt{\lambda}\,X_1\big\|G\bigr)
 \le (1-\lambda)D(X_0\|G)+\lambda D(X_1\|G).
\end{equation}
The equivalence of \eqref{e:ShannonStamClassic}, \eqref{e:EPIClassic}
and \eqref{e:Gauss-ShannonStamClassic} leads us to ask whether
Gaussian relative entropy power satisfies a concavity inequality
analogous to \eqref{e:EPIClassic}.
More precisely, does the following inequality hold for all independent
centered random vectors $X_0,X_1$?
\begin{equation}\label{e:Gauss-EPINaive}
 (1-\lambda)e^{-\frac2n D(X_0\|G)}
 +\lambda e^{-\frac2n D(X_1\|G)}
 \le e^{-\frac2n D(\sqrt{1-\lambda}\,X_0+\sqrt{\lambda}\,X_1\|G)}.
\end{equation}
By the arithmetic--geometric mean inequality, this would give a
stronger form of concavity for $-D(\cdot \mid G)$ than
\eqref{e:Gauss-ShannonStamClassic}.
If $X_0$ and $X_1$ are identically distributed, the proposed
inequality~\eqref{e:Gauss-EPINaive} is equivalent to
\eqref{e:Gauss-ShannonStamClassic}.
Similarly, if $X_0$ and $X_1$ have the same variance in the sense that
$\mathbb E|X_0|^2=\mathbb E|X_1|^2$, then \eqref{e:Gauss-EPINaive}
follows from \eqref{e:EPIClassic}. 
The question is therefore whether \eqref{e:Gauss-EPINaive} remains
valid when the laws of $X_0$ and $X_1$ are ``far apart.''
For this purpose, one cannot appeal to the classical rescaling argument
to deduce the proposed inequality~\eqref{e:Gauss-EPINaive}
from \eqref{e:Gauss-ShannonStamClassic}.
The difficulty is that the classical argument relies on the identity
\[
 h(AX)=h(X)+\log|\det A|,
\]
which holds for every invertible linear map $A$.
For a fixed Gaussian reference measure, \eqref{e:Shannon-Relative}
shows that $D(AX\|G)$ also depends on the change in the second moment.
Thus the same argument does not yield \eqref{e:Gauss-EPINaive}.
Indeed, the proposed inequality can fail even when both inputs
are log-concave. For example, if
$X_i\sim\mathcal N(0,\omega_i{\rm id}_n)$ with $2\le\omega_0<\omega_1$,
then \eqref{e:Gauss-EPINaive} fails for every $0<\lambda<1$.
This counterexample suggests that we need to impose a
``concentration'' condition on $X_0,X_1$.
We use log-concavity to quantify this concentration.
Our first result gives a sharp sufficient condition for
\eqref{e:Gauss-EPINaive} in terms of log-concavity.
For a symmetric positive definite matrix $B$, write
$g_B(x)=\exp(-\tfrac12\langle Bx,x\rangle)$. We say that $X$ is
\textit{more log-concave than $g_B$} if $\rho_X/g_B$ is log-concave.

\begin{theorem}\label{t:SimpleVersion}
Let $X_0,X_1$ be independent centered random vectors in $\R^n$ such that $X_0$ and $X_1$ are more log-concave than $g_{\frac12{\rm id}_n}$. Then, for every
$\lambda\in[0,1]$, the inequality~\eqref{e:Gauss-EPINaive} holds, that is,
\[
 (1-\lambda)e^{-\frac2n D(X_0\|G)}
 +\lambda e^{-\frac2n D(X_1\|G)}
 \le e^{-\frac2n D(\sqrt{1-\lambda}\,X_0+\sqrt{\lambda}\,X_1\|G)}.
\]
\end{theorem}

The Gaussian example above shows that the factor $1/2$ in the
log-concavity assumption cannot be decreased. 
This also raises the question of whether \eqref{e:Gauss-EPINaive}
holds under a weaker notion of ``concentration.''
For example, one might ask whether the covariance bound
${\rm Cov}(X_i)\le 2{\rm id}_n$ alone suffices.
A counterexample with one discrete input rules this out in general.
Our argument leaves open whether \eqref{e:Gauss-EPINaive} holds for
independent centered inputs whose densities are log-concave and
whose covariances satisfy this bound.
Throughout this paper, we call $e^{-\frac2n D(X \| G_\Sigma)}$ the Gaussian relative entropy power in contrast to the usual entropy power.

\medskip
\noindent\textbf{The symmetric Talagrand inequality.}
Our second example concerns the cost of coupling two random vectors. 
If at least one of the random vectors $X_0,X_1$ is centered, the
symmetric Talagrand inequality states that
\begin{equation}\label{e:SymTal-Classic}
 \frac12 W_2^2(X_0,X_1)\le D(X_0\|G)+D(X_1\|G).
\end{equation}
Here $\Pi(X_0,X_1)$ denotes the set of all couplings of the laws of
$X_0$ and $X_1$, and
\[
 W_2(X_0,X_1)
 :=\inf_{\overline X\in\Pi(X_0,X_1)}
   \left( {\mathbb E}|\overline X_0-\overline X_1|^2 \right)^{1/2}
\]
is the quadratic Wasserstein distance. Taking $X_1=G$
recovers Talagrand's Gaussian transport inequality~\cite{Talagrand}.

Fathi~\cite[Theorem~1.1]{Fathi_1} first gave the symmetric Talagrand inequality.  
For a direct stochastic proof, see Courtade, Fathi and
Mikulincer~\cite{CFM}.
One reason for the importance of this inequality is the direct link
it provides between entropic inequalities and convex geometry.
By duality, \eqref{e:SymTal-Classic} is equivalent to the functional
form of the Blaschke--Santal\'o inequality~\cite[Proposition~1.3]{Fathi_1}.
For background and related results in this direction, see
\cite{AKM,BallPhD,CFM,FraMey,Lehec09,Lehec09-2,Lehec25,Kol26,KLR25,NT25,NT_AJM}.

Under a stronger log-concavity assumption than that of
Theorem~\ref{t:SimpleVersion}, we obtain the following strengthening
of \eqref{e:SymTal-Classic} in terms of the Gaussian relative entropy power.

\begin{theorem}\label{t:EntPowerSymTal}
Let $X_0,X_1$ be independent centered random vectors in $\R^n$
such that $X_0, X_1$ are more log-concave than $g_{{\rm id}_n}$. Then
\begin{equation}\label{e:EntPowerSymTal}
 \frac12 e^{-\frac2n D(X_0\|G)}
 +\frac12 e^{-\frac2n D(X_1\|G)}
 \le e^{-\frac1{2n} W_2^2(X_0,X_1)}.
\end{equation}
\end{theorem}

Applying the arithmetic--geometric mean inequality to the left-hand
side recovers \eqref{e:SymTal-Classic}.
As in the case of the Gaussian relative entropy power inequality,
centering $X_0,X_1$ alone does not suffice for \eqref{e:EntPowerSymTal}.
For instance, the inequality fails for
$X_i\sim\mathcal N(0,\omega_i{\rm id}_n)$ with
$(\omega_0,\omega_1)=(1,10)$.

In fact, we will prove the slightly sharper inequality
\[
 (1-\lambda)e^{-\frac2n D(X_0\|G)}
 +\lambda e^{-\frac2n D(X_1\|G)}
 \le e^{-\frac{c_\lambda}n W_2^2(X_0,X_1)}
\]
for every $\lambda\in[0,1]$, where $c_\lambda=-\log\max\{1-\lambda,\lambda\}$
(see Theorem~\ref{t:ConsequencesTalagrand}).
In particular, $c_{1/2}=\log 2>1/2$, which gives \eqref{e:EntPowerSymTal}.

Both examples are special cases of the general inequality involving a generalized entropy
power that we introduce and develop in this paper.
Theorems~\ref{t:MainEPIIndep} and~\ref{t:MainEPICoupling} below
place both inequalities in a common framework inspired by
Brascamp--Lieb theory. As we show in Section~2, this framework also
gives a unified entropic formulation of several inequalities in
convex geometry, including the Gaussian correlation inequality,
the Gaussian conjugate Milman--Pajor inequality, the Gaussian
Brunn--Minkowski inequality and the Gaussian $(B)$-theorem.

\subsection{Recent developments in Brascamp--Lieb theory}
Our main contribution in this paper is to introduce, formulate and study a
Brascamp--Lieb inequality for Gaussian relative entropy power.
We begin with a brief overview of recent developments in the functional
theory of Brascamp--Lieb inequalities. We then review the entropic
formulation. Finally, we combine these two approaches with the notion
of entropy power to formulate and state our main result.

\subsubsection{Functional Brascamp--Lieb theory}
Let $E$ and $V_j$ be finite-dimensional Euclidean spaces, and let $L_j:E\to V_j$ be surjective linear
maps for $1\le j\le J$.
Fix weights $d_1,\ldots,d_J>0$.
We are interested in the multilinear functional
$$
\int_E \prod_{j=1}^J h_j(L_jx)^{d_j}\, dx, 
$$
which measures the correlations among the integrable functions $h_j\ge 0$
on their respective spaces $V_j$.
Suppose that $E= \oplus_{j=1}^J V_j$ and that the functions $h_j(L_jx)$
are independent in the sense that $h_j(L_jx) = h_j(x_j)$ for
$x= (x_1,\ldots, x_J)$. In this case there is no correlation.
Indeed, when $d_1=\cdots= d_J=1$, Fubini's theorem gives
$$
\int_E \prod_{j=1}^J h_j(L_jx)\, dx = \prod_{j=1}^J \int_{V_j} h_j\, dx_j. 
$$
In general, we consider an inequality of the form
$$
\int_E \prod_{j=1}^J h_j(L_jx)^{d_j}\, dx 
\le C \prod_{j=1}^J\left( \int_{V_j} h_j \right)^{d_j}, 
$$
and study the optimal constant $C$ as a measure of the strength of the
correlations determined by the maps $L_j$ and the weights $d_j$.
This is one way to view Brascamp--Lieb theory.
Typical examples include H\"{o}lder's inequality, the Loomis--Whitney
inequality~\cite{Loomis_Whitney} and the sharp form of Young's
convolution inequality~\cite{Beckner,Brascamp_Lieb}.
Brascamp and Lieb~\cite{Brascamp_Lieb} introduced the general inequality.
It has since revealed surprising connections between different areas
of mathematics and found applications in many of them.
See \cite{BallPhD,BeCaTa,BeCaChTa,Lieb_Gaussian,Zhang22} and the
references therein.

More recently, Milman, Nakamura and Tsuji~\cite{MNT_GCMPI} found
another application to convex geometry.
To describe it, we need a substantial generalization of the classical
inequality. We begin with the forward--reverse Brascamp--Lieb
inequality introduced by Courtade and Liu~\cite{Courtade_Liu} and
then consider the further generalization due to Milman, Nakamura and Tsuji~\cite{MNT_GCMPI}.
Suppose that $E$ admits an orthogonal decomposition into subspaces $E_i$, that is $E = \bigoplus_{i=1}^I E_i$, 
and assign a weight $c_i>0$ to each subspace for $1\le i\le I$.
Let $\mathcal{Q} \in {\rm Sym}(E)$, $\Sigma_i \in {\rm Sym}_{>0}(E_i)$ and $\Gamma_j \in {\rm Sym}_{\ge0}(V_j)$. Here ${\rm Sym}(E)$ denotes the set of symmetric matrices on $E$, ${\rm Sym}_{\ge0}(E)$ the set of symmetric positive semidefinite matrices on $E$, and ${\rm Sym}_{>0}(E)$ the set of symmetric positive definite matrices on $E$. When $\Gamma_j$ is degenerate, that is, when it has a zero eigenvalue, we interpret $d\gamma_{\Gamma_j}$ as a singular measure supported on the sum of the eigenspaces corresponding to its positive eigenvalues.
Suppose that nonnegative integrable functions $f_i$ on $E_i$ and $h_j$ on $V_j$ satisfy the pointwise inequality
\begin{equation}\label{e:PW-FRBL}
 \prod_{i=1}^I f_i(x_i)^{c_i}
 \le e^{-\frac12 \langle x, \mathcal{Q}x\rangle} \prod_{j=1}^J h_j(L_jx)^{d_j}
 \qquad\text{for every }x=(x_1,\ldots,x_I)\in E.
\end{equation}
We write $C_{\rm FR}$ for the smallest constant for which this
pointwise bound implies
\begin{equation}\label{e:Conc-FRBL}
 \prod_{i=1}^I\left(\int_{E_i} f_i\,d\gamma_{\Sigma_i}\right)^{c_i}
 \le C_{\rm FR}
 \prod_{j=1}^J\left(\int_{V_j} h_j\,d\gamma_{\Gamma_j}\right)^{d_j}.
\end{equation}
Milman, Nakamura and Tsuji~\cite{MNT_GCMPI} developed this
generalization to study a strengthening of the Gaussian correlation inequality. 
Setting $\mathcal{Q} = 0$ and replacing $d\gamma_{\Sigma_i}$ and
$d\gamma_{\Gamma_j}$ by Lebesgue measure recovers the forward--reverse
Brascamp--Lieb inequality of Courtade and Liu~\cite{Courtade_Liu}
(see also \cite{Liu_Courtade_Cuff_Verdu}). {We call the collection of $E$, $(E_i)_{i=1}^I$, $(V_j)_{j=1}^J$, $(L_i)_{i=1}^I$, $(c_i)_{i=1}^I$, $(d_j)_{j=1}^J$, $\mathcal{Q}$, $(\Sigma_i)_{i=1}^I$ and $(\Gamma_j)_{j=1}^J$ the Brascamp--Lieb datum}. 

In this setting, taking $I=1$ and $c_1=1$ recovers the classical
Brascamp--Lieb inequality described above.
Taking $J=1$ and $d_1=1$ gives Barthe's reverse Brascamp--Lieb
inequality~\cite{Barthe}, which substantially generalizes the
Pr\'{e}kopa--Leindler inequality~\cite{Prekopa,Leindler}.

The Gaussian correlation inequality illustrates this general framework.
Let $f_1,f_2$ be even log-concave functions on $\R^n$ and set
$h(x_1,x_2):= f_1(x_1)f_2(x_2)$. Then \eqref{e:PW-FRBL} holds
with $c_1=c_2=d_1=1$ and $L_1(x_1,x_2)= (x_1,x_2)$.
We take $\mathcal{Q}=0$ and choose the Gaussian measures so that
$$
\gamma_{\Sigma_1} = \gamma_{\Sigma_2} = \gamma \quad \text{and} \quad \gamma_{\Gamma_1} \sim \mathcal{N}\left( 0, \begin{pmatrix} {\rm id}_n & {\rm id}_n\\ {\rm id}_n & {\rm id}_n  \end{pmatrix} \right). 
$$
The key point is that $\Gamma_1$ is degenerate and that
$d\gamma_{\Gamma_1}$ is supported on the diagonal subspace
$\{(x_1,x_2): x_1=x_2 \}$. Thus \eqref{e:Conc-FRBL} takes the form
\begin{equation}\label{e:GCI}
\begin{aligned}
 \int_{\R^{2n}} f_1(x_1)f_2(x_2)\, d\gamma_{\Gamma_1}(x_1,x_2)&= \int_{\R^n} f_1(x)f_2(x)\, d\gamma(x) \\ &\ge C_{\rm FR}^{-1} \int_{\R^n} f_1\, d\gamma \int_{\R^n} f_2\, d\gamma,\end{aligned}
\end{equation}
which is the functional form of Royen's Gaussian correlation inequality~\cite{Royen}.
To deduce the Gaussian correlation inequality, it remains to verify
that $C_{\rm FR}$ has the required value in this special case.
To this end, Milman, Nakamura and Tsuji~\cite[Theorem~1.10]{MNT_GCMPI} (and more originally, Milman \cite{Milman} and Nakamura and Tsuji \cite{NT_GCI}) 
established the following general principle. When the functions
$f_i,h_j$ are restricted to be even and log-concave,\footnote{More
precisely, they proved their result under the weaker assumption that
each $f_i$ is centered with respect to $d\gamma_{\Sigma_i}$ and each
$h_j$ is log-concave.} one can determine the optimal constant
$C_{\rm FR}$ by testing only on centered Gaussian functions.
This principle generalizes Lieb's fundamental theorem~\cite{Lieb_Gaussian}.

\subsubsection{Entropic Brascamp--Lieb theory}
Carlen, Lieb and Loss~\cite{Carlen_Lieb_Loss} and Carlen and
Cordero-Erausquin~\cite{Carlen_Cordero} developed the entropic
formulation of the classical Brascamp--Lieb inequality.
Building on this work and motivated by applications to information
theory, Liu, Courtade, Cuff and Verd\'u~\cite{Liu_Courtade_Cuff_Verdu}
formulated and studied an entropic version of the forward--reverse
inequality for Lebesgue measure (see also \cite{Courtade_Liu}).
Let each $X_i$ be a random vector in $E_i$ with a density, finite
entropy and a finite second moment. Write $\Pi(X_1,\ldots,X_I)$ for
the set of all random vectors $\overline X$ in $E$ with the prescribed
marginal laws.
In this notation, the entropic form of the forward--reverse inequality
reads~\cite[Theorems~7 and~22]{Aras_Courtade}
\[
 \sum_{i=1}^I c_i h(X_i)
 \le \log C_{\rm FR}
 +\sup_{\overline X\in\Pi(X_1,\ldots,X_I)}
   \sum_{j=1}^J d_j h(L_j\overline X),
\]
where we set $h(Y)=-\infty$ {whenever $h(Y)$ is not well-defined}.  
When $I=1$ and $c_1=1$, this is the entropic form of the forward
Brascamp--Lieb inequality due to Carlen and
Cordero-Erausquin~\cite[Theorem~2.1]{Carlen_Cordero}. 

If we take the inputs to be independent and omit the supremum over
couplings, we obtain
\begin{equation}\label{e:AJN}
 \sum_{i=1}^I c_i h(X_i)
 \le \log C^{\indep}+\sum_{j=1}^J d_j h(L_jX),
 \qquad c_i=\lambda_i p_i.
\end{equation}
Anantharam, Jog and Nair~\cite[Theorem~3]{Anantharam_Jog_Nair} introduced and studied this inequality.
For independent inputs, the Gaussian comparison theorem of Aras
and Courtade~\cite[Theorem~1]{Aras_Courtade} yields the following
inequality for weighted power means.

\begin{theorem}[Consequence of the Aras--Courtade comparison]\label{t:ArasCourtade}
Let $L_j:E\to V_j$ be surjective linear maps and let $d_j>0$.
Suppose that $\lambda_i\ge0$, $\sum_{i=1}^I\lambda_i=1$, $p_i\ge0$ and $p\ge0$.
Let $X=(X_1,\ldots,X_I)$, where the $X_i$ are independent random
vectors taking values in the respective spaces $E_i$, each with
a density, finite entropy and a finite second moment. Then
\begin{equation}\label{e:ArasCourtade}
 \left(\sum_{i=1}^I \lambda_i e^{p p_i h(X_i)}\right)^{1/p}
 \le C^{(\mathcal{G})}\exp\!\left(\sum_{j=1}^J d_j h(L_jX)\right).
\end{equation}
Here the Gaussian constant is defined by
\[
C^{(\mathcal{G})}:= 
\sup_{\Omega_i \in {\rm Sym}_{>0}(E_i)} \frac{\left(\sum_{i=1}^I\lambda_i e^{p p_i h(G_{\Omega_i})}\right)^{1/p}}
 {\exp\!\left(\sum_{j=1}^J d_j h(L_j G_{\Omega^\otimes})\right)}, 
\]
where $G_{\Omega^\otimes}=(G_{\Omega_1},\ldots,G_{\Omega_I})$ is the independent
coupling of $G_{\Omega_1},\ldots, G_{\Omega_I}$.
At $p=0$, we define the left-hand side by continuity to be
$\exp\!\left(\sum_{i=1}^I \lambda_i p_i h(X_i)\right)$.
\end{theorem}

For $p=0$, taking logarithms in \eqref{e:ArasCourtade} gives \eqref{e:AJN} as $c_i=\lambda_i p_i$.
In particular, both the classical Shannon--Stam inequality
\eqref{e:ShannonStamClassic} and the entropy power inequality
\eqref{e:EPIClassic} follow from \eqref{e:ArasCourtade} with the same
Brascamp--Lieb datum. Set $p_1=p_2=d_1=2/n$ and take
\[
 L_1(x_1,x_2)=\sqrt{1-\lambda}\,x_1+\sqrt{\lambda}\,x_2,\qquad
 (\lambda_1,\lambda_2)=(1-\lambda,\lambda).
\]
For $p=1$, \eqref{e:ArasCourtade} agrees with the EPI
\eqref{e:EPIClassic} up to a multiplicative constant $C$.
Theorem~\ref{t:ArasCourtade} allows us to compute this constant
explicitly and verify that $C=1$, thereby recovering \eqref{e:EPIClassic}.
The same choice of $p=1$ in \eqref{e:ArasCourtade} also yields the
Shannon--Stam inequality \eqref{e:ShannonStamClassic}.

\subsection{A Brascamp--Lieb inequality for entropy power}
We now combine these two developments, the functional Brascamp--Lieb inequality developed by Milman, Nakamura and Tsuji \cite{MNT_GCMPI} and the entropic Brascamp--Lieb inequality by Aras--Courtade \cite{Aras_Courtade}, in Brascamp--Lieb theory to
seek an analogue of \eqref{e:ArasCourtade} for Gaussian relative entropy.

\subsubsection{Regularized relative entropy}
A natural way to formulate an analogue of \eqref{e:ArasCourtade} for
Gaussian relative entropy is to replace $h$ in \eqref{e:ArasCourtade}
by $-D(\cdot \| G_{\Sigma})$ for a suitable Gaussian reference measure.
This approach, however, encounters an obstacle.
To see why, recall that in the Gaussian correlation inequality
\eqref{e:GCI}, the output measure $\gamma_{\Gamma_1}$ is a degenerate
Gaussian measure supported on the diagonal subspace.
Thus $D(X\|G_{\Gamma_1})=\infty$ whenever $X$ has positive probability
of lying off the diagonal.
To obtain a useful entropy inequality in this setting, we introduce
a new entropic functional.
We begin by recalling the Donsker–Varadhan formula~\cite[Section~2.1]{Gozlan}, 
\[
 D(X\|Y)=\sup_f
 \left\{\mathbb E[\log f(X)]-\log\mathbb E[f(Y)]\right\}.
\]
Here the supremum runs over nonnegative measurable functions $f$
such that $0<\mathbb E[f(Y)]<\infty$ and $\mathbb E[\log f(X)]$
is defined, possibly as an extended real number. We retain these
conditions throughout.

Restricting the supremum to log-concave functions leads to the
following definition.
\begin{definition}[Regularized relative entropy]
Let $X,Y$ be random vectors in $\R^n$ with finite second moments.
We define
\[
 D_{\rm LC}(X\|Y):=\sup_{f:\ \text{log-concave}}
 \left\{\mathbb E[\log f(X)]-\log\mathbb E[f(Y)]\right\}.
\]
When the reference law is Gaussian with covariance $\Gamma\ge0$,
we also consider the supremum over centered Gaussian test functions,
\[
 D_{\rm LC}^{(\mathcal G)}(X\|G_\Gamma)
 :=\sup_{B\in{\rm Sym}_{>0}(n)}
 \left\{\mathbb E[\log g_B(X)]-\log\mathbb E[g_B(G_\Gamma)]\right\}.
\]
Here recall that $g_B(x):= e^{-\frac12 \langle x, Bx\rangle}$.
\end{definition}

The definition applies even when $G_\Gamma$ is degenerate.
{Since $f \equiv 1$ is log-concave and it is approximated by nondegenerate Gaussians, we may confirm $D_{\rm LC}(X \| Y) \ge 0$ and $D_{\rm LC}^{(\mathcal{G})}(X \| G_\Gamma) \ge 0$ for any random vectors $X,Y$ in $\R^n$ with finite second moment and covariance $\Gamma \ge 0$. 
Similarly,} the regularized relative entropy shares several properties with
classical relative entropy.

\begin{proposition}[Basic properties of regularized relative entropy]
\begin{enumerate}
\item Let $\Gamma\in{\rm Sym}_{>0}(n)$. If $X$ is more log-concave
than $g_{\Gamma^{-1}}$, then
\begin{equation}\label{e:RegEnt=Ent}
 D_{\rm LC}(X\|G_\Gamma)=D(X\|G_\Gamma).
\end{equation}
\item Let $\Sigma\in{\rm Sym}_{>0}(n)$ and
$\Gamma\in{\rm Sym}_{\ge0}(n)$. Then
\begin{equation}\label{e:RegEnt(Gauss)}
\begin{aligned}
 D_{\rm LC}(G_\Sigma\|G_\Gamma)
 &=-\frac12\log\det\!\left(
   \bigl({}^\vee[\Gamma^{1/2}\Sigma^{-1}\Gamma^{1/2}]\bigr)^{-1}
   \right)-\frac n2\\
 &\quad+\frac12{\rm Tr}\!\left(
   \bigl({}^\vee[\Gamma^{1/2}\Sigma^{-1}\Gamma^{1/2}]\bigr)^{-1}
   \right).
\end{aligned}
\end{equation}
The operator ${}^\vee$ replaces each eigenvalue below $1$ by $1$.
More precisely, given a spectral decomposition
{
\[
 \Lambda=\sum_{j=1}^n\lambda_j u_j\otimes u_j,\qquad 
 \lambda_j \ge 0,
\]
set
\[
 {}^\vee\Lambda
  := \sum_{j=1}^n \max(\lambda_j,1) u_j\otimes u_j.
\]}
In particular, $D_{\rm LC}(G_\Sigma\|G_\Gamma)$ is finite even
when $\Gamma$ is singular.
\item If $K\subset \R^n$ is convex with $\gamma_\Gamma(K)>0$ and $X\sim\gamma_\Gamma(\cdot\mid K)$, then
$$
 D_{\rm LC}(X\|G_\Gamma)=D(X\|G_\Gamma)
 =-\log\mathbb P(G_\Gamma\in K).
$$
Here $\gamma_\Gamma(\cdot\mid K)$ is a probability measure on $\R^n$ given by $\gamma_\Gamma(A\mid K) := \gamma_\Gamma(A \cap K) / \gamma_\Gamma(K)$ for any Borel $A \subset \R^n$.   
\end{enumerate}
\end{proposition}

In Section~3 we prove this proposition and establish further properties
of regularized relative entropy.
We give an interpretation of \eqref{e:RegEnt(Gauss)} in the special
case of a standard Gaussian reference. 
Take $\Gamma={\rm id}_n$ and write
{
\[
 \Sigma=\sum_{i=1}^n\sigma_i u_i\otimes u_i,\qquad
 \sigma_i>0
\]
Then 
\[
 \bigl({}^\vee[\Sigma^{-1}]\bigr)^{-1}=\widehat\Sigma,
 \qquad
 \widehat\Sigma
    := \sum_{i=1}^n \min(\sigma_i,1) u_i\otimes u_i. 
\]}
Thus regularization replaces each eigenvalue of $\Sigma$ above $1$
by $1$ and leaves the others unchanged. In particular,
\[
 D_{\rm LC}(G_\Sigma\|G)=D(G_{\widehat\Sigma}\|G).
\]

We now use regularized relative entropy to formulate an inequality for a generalized entropy power involving a regularized relative entropy. 

\subsection{Main results on the Brascamp--Lieb inequality for entropy power}
We now present our main results. We give applications of these general
results in Section~2.

\subsubsection{Independent inputs}

We first extend the general entropy power inequality
\eqref{e:ArasCourtade} of Aras and Courtade to Gaussian relative
entropy for independent inputs. We use ordinary relative entropy
for the inputs and regularized relative entropy for the outputs.
Recall that $X$ is more log-concave than $g_A$ if $\rho_X/g_A$ is log-concave.

\begin{theorem}\label{t:MainEPIIndep}
Let $E=\bigoplus_{i=1}^I E_i$ and let $L_j:E\to V_j$ be surjective
linear maps. Fix $p_i,q_j>0$, $p\ge0$ and weights $\lambda_i\ge0$
with $\sum_{i=1}^I\lambda_i=1$. Let
\[
 \mathcal Q\in{\rm Sym}(E),\qquad
 \Sigma_i\in{\rm Sym}_{>0}(E_i),\qquad
 A_i^\flat\in{\rm Sym}_{\ge0}(E_i),\qquad
 \Gamma_j\in{\rm Sym}_{\ge0}(V_j).
\]
Let $X_1,\ldots,X_I$ be independent centered random vectors taking
values in $E_1,\ldots,E_I$, respectively. Suppose that each $X_i$
is more log-concave than $g_{A_i^\flat}$. Then, for
$X=(X_1,\ldots,X_I)$,
\begin{equation}\label{e:MainEPIIndep}
\begin{aligned}
 &\left(\sum_{i=1}^I\lambda_i
     \left[e^{-p_iD(X_i\|G_{\Sigma_i})}\right]^p\right)^{1/p}\\
 &\quad\le e^{{\rm D}_{{\rm LC},\indep}^{(\mathcal G)}} 
     \exp \left[ \frac12\mathbb E\langle X,\mathcal Q X\rangle - \sum_{j=1}^J q_jD_{\rm LC}(L_jX\|G_{\Gamma_j})  \right].
\end{aligned}
\end{equation}
Here the Gaussian constant is given by
\[
\begin{aligned}
 &e^{{\rm D}_{{\rm LC},\indep}^{(\mathcal G)}}
 \quad:=\sup_{\substack{\Omega_i\in{\rm Sym}_{>0}(E_i)\\
                          \Omega_i^{-1}\ge A_i^\flat}} \Lambda_{\indep}( G_{\Omega_1},\ldots, G_{\Omega_I} ), 
\end{aligned}
\]
where $\Lambda_{\indep}( X_1,\ldots,X_I )$ is defined by 
\[
\left(\sum_{i=1}^I\lambda_i
     \left[e^{-p_iD(X_i\|G_{\Sigma_i})}\right]^p\right)^{1/p}
     \Big{/} 
     \exp \left[ \frac12\mathbb E\langle X,\mathcal Q X\rangle - \sum_{j=1}^J q_jD_{\rm LC}(L_jX\|G_{\Gamma_j})  \right].
\]
\end{theorem}
When $J=0$, \eqref{e:MainEPIIndep} takes the form
\[
\begin{aligned}
 &\left(\sum_{i=1}^I\lambda_i
     \left[e^{-p_iD(X_i\|G_{\Sigma_i})}\right]^p\right)^{1/p}
\le e^{{\rm D}_{{\rm LC},\indep}^{(\mathcal G)}} 
     \exp \left[ \frac12\mathbb E\langle X,\mathcal Q X\rangle  \right]. 
\end{aligned}
\]

\subsubsection{Arbitrary couplings}

We now consider $X = (X_1,\ldots,X_I)$ without assuming that the
$X_i$ are independent.
In the definition of the Gaussian constant,
$\Pi^{(\mathcal G)}(\Omega_1,\ldots,\Omega_I)$ denotes the set of
positive definite covariance matrices on $E$ with diagonal blocks
$\Omega_1,\ldots,\Omega_I$.

\begin{theorem}\label{t:MainEPICoupling}
Under the hypotheses of Theorem~\ref{t:MainEPIIndep}, we have
\begin{equation}\label{e:MainEPICoupling}
\begin{aligned}
 &\left(\sum_{i=1}^I\lambda_i
     \left[e^{-p_iD(X_i\|G_{\Sigma_i})}\right]^p\right)^{1/p}\\
 &\quad\le e^{{\rm D}_{{\rm LC}}^{(\mathcal G)}} 
     \sup_{ \overline{X} \in \Pi(X_1,\ldots, X_I) }\exp \left[ \frac12\mathbb E\langle \overline{X},\mathcal Q \overline{X}\rangle - \sum_{j=1}^J q_jD_{\rm LC}(L_j\overline{X}\|G_{\Gamma_j})  \right].
\end{aligned}
\end{equation}
Here the Gaussian constant is given by
\[
\begin{aligned}
 &e^{{\rm D}_{{\rm LC}}^{(\mathcal G)}}
 \quad:=\sup_{\substack{\Omega_i\in{\rm Sym}_{>0}(E_i)\\
                          \Omega_i^{-1}\ge A_i^\flat}} \Lambda( G_{\Omega_1},\ldots, G_{\Omega_I} ), 
\end{aligned}
\]
where $\Lambda( X_1,\ldots,X_I )$ is defined by 
\[
\left(\sum_{i=1}^I\lambda_i
     \left[e^{-p_iD(X_i\|G_{\Sigma_i})}\right]^p\right)^{1/p} 
 \Big{/} 
     \sup_{ \overline{X} \in \Pi(X_1,\ldots, X_I) }\exp \left[ \frac12\mathbb E\langle \overline{X},\mathcal Q \overline{X}\rangle - \sum_{j=1}^J q_jD_{\rm LC}(L_j\overline{X}\|G_{\Gamma_j})  \right].
\]
\end{theorem}
When $J=0$, \eqref{e:MainEPICoupling} takes the form
\[
\begin{aligned}
 &\left(\sum_{i=1}^I\lambda_i
     \left[e^{-p_iD(X_i\|G_{\Sigma_i})}\right]^p\right)^{1/p}
 \le e^{{\rm D}_{{\rm LC}}^{(\mathcal G)}} 
     \sup_{ \overline{X} \in \Pi(X_1,\ldots, X_I) }\exp \left[ \frac12\mathbb E\langle \overline{X},\mathcal Q \overline{X}\rangle \right].
\end{aligned}
\]

Section~2 presents applications of both theorems. In Section~3
we study regularized relative entropy. In Section~4 we prove
Gaussian comparison inequalities for weighted sums of relative
entropies. In Section~\ref{sec:proofs-epi} we use these inequalities
to prove Theorems~\ref{t:MainEPIIndep} and~\ref{t:MainEPICoupling}.

\section{{Applications of Theorems \ref{t:MainEPIIndep} and \ref{t:MainEPICoupling}}}\label{sec:Applications}

We present several applications of our general inequalities for a generalized entropy power.
Unless otherwise indicated, $\Sigma_i={\rm id}_n$ and $\mathcal Q=0$.
For $p=0$, we use the geometric mean, so the input term is
$\exp(-\sum_{i=1}^I\lambda_i p_i D(X_i\|G_{\Sigma_i}))$.

\subsection{Gaussian entropy power inequalities}

We first give a more general version of Theorem~\ref{t:SimpleVersion}.
\begin{theorem}\label{t:Carlen_Soffer_EPI}
Let $u:=(u_1, \dots, u_I)\in\mathbb S^{I-1}$. Suppose that $X_1,\ldots,X_I$ are independent,
centered and more log-concave than $g_{\frac12{\rm id}_n}$. Then, for
$X=(X_1,\ldots,X_I)$,
\begin{equation}\label{e:ConsequencesIndependent}
 \sum_{i=1}^I u_i^2 e^{-\frac2n D(X_i\|G)}
 \le e^{-\frac2n D(\langle u,X\rangle\|G)} .
\end{equation}
\end{theorem}
When $I=2$, {as $u_1=\sqrt{1-\lambda}$ and $u_2 = \sqrt{\lambda}$ for $\lambda \in [0,1]$,} we recover Theorem~\ref{t:SimpleVersion}.

The result follows from Theorem~\ref{t:MainEPIIndep} with the
following Brascamp--Lieb datum.
We take $J=1$, $E_i=V_1=\R^n$ and
\[
\begin{gathered}
 p=1,\qquad \lambda_i=u_i^2,\qquad p_i=q_1=\frac2n,\qquad
 \mathcal{A}_i^\flat=\tfrac12 {\rm id}_n,\\
 L_1x=\langle u, x \rangle,\qquad \Gamma_1=2{\rm id}_n,\qquad
 \mathcal Q=-\frac1n L_1^*L_1 = - \frac1n u \otimes u.
\end{gathered}
\]
Theorem~\ref{t:MainEPIIndep} then gives
\[
 \sum_{i=1}^I u_i^2 e^{-\frac2n D(X_i\|G)}
 \le e^{ {\rm D}_{LC,\indep}^{(\mathcal{G})} } e^{-\frac1{2n} \mathbb{E}| \langle u,X\rangle |^2} e^{-\frac2n D_{\rm LC}(\langle u,X\rangle\|G_{2{\rm id}_n})} .
\]
On the right-hand side, we can replace $D_{\rm LC}$ by ordinary
relative entropy as follows. Since $L_1L_1^*={\rm id}_n$,
Pr\'ekopa's theorem~\cite{Prekopa} implies that
$L_1X=\langle u,X\rangle$ is more log-concave than $g_{1/2{\rm id}_n}$.
Thus \eqref{e:RegEnt=Ent} gives
\[
 D_{\rm LC}(L_1X\|G_{2{\rm id}_n})=D(L_1X\|G_{2{\rm id}_n})
 =D(L_1X\|G)-\tfrac14\mathbb E|L_1X|^2+\tfrac n2\log 2 .
\]
We substitute this identity and evaluate the Gaussian constant
explicitly to obtain \eqref{e:ConsequencesIndependent}.

We next consider the corresponding inequality for arbitrary couplings.
\begin{theorem}\label{t:Carlen_Soffer_EPI(Coupling)}
Let $u=(u_1, \dots, u_I)\in\mathbb S^{I-1}$ and $u^2:=(u_1^2,\ldots,u_I^2)$.
Suppose that $X_1,\ldots,X_I$ are centered and more log-concave than
$g_{\frac12{\rm id}_n}$. Then
\begin{equation}\label{e:HanZhou}
 \sum_{i=1}^I u_i^2 e^{-\frac1n D(X_i\|G)}
 \le
 \sup_{\overline X\in\Pi(X_1,\ldots,X_I)}
 e^{-\frac1n D_{\rm LC}(\langle u^2,\overline X\rangle\|G)} .
\end{equation}
\end{theorem}

To prove this inequality for the regularized relative entropy, we apply
Theorem~\ref{t:MainEPICoupling} with $E_i=V_1=\R^n$, $J=1$ and
\[
\begin{gathered}
 p=1,\qquad \lambda_i=u_i^2,\qquad p_i=q_1=\frac1n,\qquad
 \mathcal{A}_i^\flat=\tfrac12{\rm id}_n,\\
 L_1x=\langle u^2, x \rangle,\qquad
 \Gamma_1={\rm id}_n,\qquad \mathcal Q=0 .
\end{gathered}
\]
Theorem~\ref{t:MainEPICoupling} then gives
\[
 \sum_{i=1}^I u_i^2e^{-\frac1n D(X_i\|G)}
 \le e^{{\rm D}_{\rm LC}^{(\mathcal G)}}
 \sup_{\overline X\in\Pi(X_1,\ldots,X_I)}
 e^{-\frac1n D_{\rm LC}(\langle u^2,\overline X\rangle\|G)} .
\]
An explicit evaluation of the Gaussian constant yields \eqref{e:HanZhou}.

For two inputs more log-concave than $g_{{\rm id}_n}$,
Aishwarya and Li~\cite[Theorem~1.5 and Remark~1]{Aishwarya_Li}
obtained a stronger estimate than \eqref{e:HanZhou} for even
$X_1,X_2$ by coupling them via Brenier maps from the same standard
Gaussian.
Under the same curvature assumption, Han and Zhu~\cite[Theorem~1.6]{Han_Zhu}
obtained a stronger estimate for centered $X_1,X_2$ along the
quadratic Wasserstein geodesic.
The inequality~\eqref{e:HanZhou} allows any finite number of inputs
and requires only a weaker lower bound on the curvature.
Although the numerical value of this lower bound can be improved,
we do not pursue this refinement here.
One can replace $D_{\rm LC}$ on the right-hand side by ordinary
relative entropy, but this requires an additional argument.

The connection with the Gaussian Brunn--Minkowski inequality
originally motivated Aishwarya and Li~\cite[Theorem~1.5 and Remark~1]{Aishwarya_Li}
and Aishwarya and Rotem~\cite{Aishwarya_Rotem} to study entropy
power inequalities for arbitrary couplings.
The Gaussian Brunn--Minkowski inequality states that for any
symmetric convex bodies $K_1,K_2 \subset \R^n$,
\[
\gamma(K_1)^{1-\lambda} \gamma(K_2)^\lambda \le \gamma( (1-\lambda) K_1+ \lambda K_2 ).
\]
Gardner and Zvavitch~\cite{Gardner_Zvavitch} originally conjectured this
inequality for convex sets containing the origin in its interiors. Later, although Nayar--Tkocz \cite{NT} produced a counterexample for Gardner--Zvavitch's conjecture, Eskenazis and Moschidis~\cite{Eskenazis_Moschidis}
established the inequality for symmetric convex sets.
We may recover the Gaussian Brunn--Minkowski inequality from
\eqref{e:HanZhou} by taking $X_i \sim \gamma(\cdot \mid K_i)$.

\subsection{The entropic Gaussian (B)-theorem}

As another application of Theorem \ref{t:MainEPICoupling}, we can also derive an entropic form of the bilinear Gaussian $(B)$-theorem of Milman, Nakamura and Tsuji~\cite[Corollary~1.10]{MNT_Heterovariant}.
{The bilinear Gaussian $(B)$-theorem in \cite{MNT_Heterovariant} states that for any convex sets $K_1, K_2 \subset \R^n$ and $r_1, r_2>0$ satisfying $\int_{r_i K_i}x\,d\gamma(x)=0$ for $i=1,2$, it holds that 
\begin{equation}\label{e:ConsequencesBsets}
 \gamma(r_1K_1)^{1-\lambda}\gamma(r_2K_2)^\lambda
 \le \gamma\!\left(r_1^{1-\lambda}r_2^\lambda
             \big((1-\lambda)K_1+\lambda K_2\big)\right).
\end{equation}
In particular, when $K=K_1=K_2$ are symmetric, this inequality implies 
$$
\gamma(r_1K)^{1-\lambda}\gamma(r_2K)^\lambda
 \le \gamma\!\left(r_1^{1-\lambda}r_2^\lambda K \right), 
$$
which is the well-known Gaussian $(B)$-theorem of Cordero-Erausquin, Fradelizi and
Maurey~\cite{Cordero_Fradelizi_Maurey}. 
The following theorem provides an entropy form of the bilinear $(B)$-theorem. 
}

\begin{theorem}\label{t:ConsequencesB}
Let $r_1,r_2>0$ and $\lambda\in[0,1]$. If $X_1,X_2$ are centered
random vectors in $\R^n$ with log-concave densities, then
\begin{equation}\label{e:ConsequencesB}
\begin{aligned}
 &e^{-(1-\lambda)D(r_1 X_1\|G)}\cdot e^{-\lambda D(r_2 X_2\|G)}\\
 &\quad\le
 \sup_{\overline X\in\Pi(X_1,X_2)}
 \exp\!\left[-D_{\rm LC}\!\left(
 r_1^{1-\lambda}r_2^\lambda
 \big((1-\lambda)\overline X_1+\lambda\overline X_2\big)
 \,\middle\|\,G\right)\right].
\end{aligned}
\end{equation}
\end{theorem}

We apply Theorem~\ref{t:MainEPICoupling} with $I=2$, $J=1$,
$E_1=E_2=V_1=\R^n$ and
\[
\begin{gathered}
 p=0,\qquad (\lambda_1,\lambda_2)=(1-\lambda,\lambda),\qquad
 p_1=p_2=q_1=1,\\
 \mathcal{A}_i^\flat=0,\qquad \Sigma_i=r_i^{-2}{\rm id}_n,\qquad
 \Gamma_1={\rm id}_n,\qquad \mathcal Q=0,\\
 L_1(x_1,x_2)=r_1^{1-\lambda}r_2^\lambda
              \big((1-\lambda)x_1+\lambda x_2\big).
\end{gathered}
\]
Since $p=0$, the input term is a weighted geometric mean.
Theorem~\ref{t:MainEPICoupling} gives
\[
\begin{aligned}
 &e^{-(1-\lambda)D(X_1\|G_{\Sigma_1})}
  \cdot e^{-\lambda D(X_2\|G_{\Sigma_2})}\\
 &\quad\le e^{{\rm D}_{\rm LC}^{(\mathcal G)}}
 \sup_{\overline X\in\Pi(X_1,X_2)}
 e^{-D_{\rm LC}(L_1\overline X\|G)} .
\end{aligned}
\]
By the invariance of relative entropy under a common dilation of
both arguments, we have
\[
 D(X_i\|G_{\Sigma_i})
 =D(r_iX_i\|r_iG_{\Sigma_i})=D(r_iX_i\|G).
\]
Evaluating the Gaussian constant gives
$e^{{\rm D}_{\rm LC}^{(\mathcal G)}}=1$. Substituting the expression
for $L_1\overline X$ now yields \eqref{e:ConsequencesB}.

Let $K_1,K_2\subset\R^n$ {be convex sets satisfying} $\int_{r_i K_i}x\,d\gamma(x)=0$
for $i=1,2$. Applying \eqref{e:ConsequencesB} with
$r_iX_i\sim\gamma(\cdot\mid r_iK_i)$ gives \eqref{e:ConsequencesBsets}. 

\subsection{The symmetric Talagrand inequality for entropy power}

In this subsection, we return to the entropy power inequality involving the quadratic Wasserstein distance \eqref{e:EntPowerSymTal}.
This inequality also follows from Theorem \ref{t:MainEPICoupling}. In fact, we may obtain a stronger inequality than \eqref{e:EntPowerSymTal} as follows. 

\begin{theorem}\label{t:ConsequencesTalagrand}
Let $X_0,X_1$ be centered random vectors in $\R^n$ such that $X_0$ and $X_1$ are more log-concave than $g_{{\rm id}_n}$. For every $\lambda\in[0,1]$,
\begin{equation}\label{e:ConsequencesTalagrand}
 (1-\lambda)e^{-\frac2n D(X_0\|G)}
 +\lambda e^{-\frac2n D(X_1\|G)}
 \le e^{-\frac{c_\lambda}{n}W_2^2(X_0,X_1)},
\end{equation}
where $c_\lambda=-\log\max\{1-\lambda,\lambda\}$. For every $\lambda$,
the coefficient $c_\lambda$ is sharp.
\end{theorem}

We apply Theorem~\ref{t:MainEPICoupling} to two inputs indexed by
$0,1$, with $I=2$ and $E_0=E_1=\R^n$. We take
\[
\begin{gathered}
 p=1,\qquad (\lambda_0,\lambda_1)=(1-\lambda,\lambda),\qquad
 p_0=p_1=\frac2n,\qquad \mathcal{A}_0^\flat=\mathcal{A}_1^\flat={\rm id}_n,\\
 J=1,\qquad V_1=\R^n,\qquad L_1(x_0,x_1)=x_0,\qquad
 q_1=1,\qquad \Gamma_1=0,\\
 \mathcal Q=-\frac{2c_\lambda}{n} \begin{pmatrix}
 {\rm id}_n & - {\rm id}_n \\
 - {\rm id}_n & {\rm id}_n 
 \end{pmatrix}.
\end{gathered}
\]
With this choice, Theorem~\ref{t:MainEPICoupling} gives
\[
\begin{aligned}
 (1-\lambda)e^{-\frac2n D(X_0\|G)}
   +\lambda e^{-\frac2n D(X_1\|G)}
 &\le e^{{\rm D}_{\rm LC}^{(\mathcal G)}}
 \sup_{\overline X\in\Pi(X_0,X_1)}
 \exp\!\left(-\frac{c_\lambda}{n}
       \mathbb E|\overline X_0-\overline X_1|^2\right)\\
 &\quad= e^{{\rm D}_{\rm LC}^{(\mathcal G)}}
 e^{-\frac{c_\lambda}{n}W_2^2(X_0,X_1)}.
\end{aligned}
\]
{Here we used $D_{LC}(X \| \delta_0) =0$ for a centered random vector $X$ with finite second moment and the Dirac measure $\delta_0=G_0$. In fact, Jensen's inequality and centering of $X$ imply $D_{LC}(X \| \delta_0) \le 0$, and thus the non-negativity of $D_{LC}(X \| \delta_0)$ yields $D_{LC}(X \| \delta_0)=0$.}
Moreover, the last equality follows from the definition of $W_2$.
Evaluating the Gaussian constant gives
$e^{{\rm D}_{\rm LC}^{(\mathcal G)}}=1$, proving
\eqref{e:ConsequencesTalagrand}.

To see that the coefficient is sharp, assign the law of $G$ to an
input of maximal weight and the law of $\varepsilon G$ to the other,
where $0<\varepsilon<1$. As $\varepsilon\downarrow0$, the left-hand side of
\eqref{e:ConsequencesTalagrand} tends to $\max\{1-\lambda,\lambda\}$,
while $W_2^2(X_0,X_1)=n(1-\varepsilon)^2$ tends to $n$.
Thus the coefficient cannot exceed $-\log\max\{1-\lambda,\lambda\}$.

In particular, at $\lambda=1/2$ we can replace the coefficient $1/2$
in \eqref{e:EntPowerSymTal} by $\log 2$.


\subsection{The entropic Gaussian correlation inequality and the GCRSI}

{
In this subsection, we concerns entropy forms of Royen's Gaussian correlation inequality (GCI) and the Gaussian conjugate Rogers--Shephard inequality (GCRSI) of Milman, Nakamura and Tsuji \cite{MNT_GCMPI}. 
Royen's celebrated GCI states that for symmetric convex sets $K_1, K_2 \subset \R^n$, it holds that 
\begin{equation}\label{e:RoyenGCI}
\gamma(K_1) \gamma (K_2) \le \gamma(K_1 \cap K_2). 
\end{equation}
After Royen established this inequality (see also Lata\l a--Matlak \cite{LM}), Milman \cite{Milman} also gave a simple proof via the inverse Brascamp--Lieb inequality. Nakamura and Tsuji \cite{NT_GCI} extended it to Gaussian centered convex sets. Furthermore, Milman, Nakamura and Tsuji \cite{MNT_GCMPI} provided the strengthen of the GCI, so-called the GCRSI: for convex sets with $\int_{K_1}x \, d\gamma(x)=\int_{K_2}x \, d\gamma(x)=0$, it holds that 
\begin{equation}\label{e:ConsequencesGCMPIsets}
 \gamma(K_1)\gamma(K_2)
 \le \gamma(K_1\cap K_2)\,\gamma(K_1+K_2). 
\end{equation}
The inequality \eqref{e:ConsequencesGCMPIsets} for symmetric convex sets has been originally conjectured by Tehranchi \cite{Tehranchi}, and one easily confirms that \eqref{e:ConsequencesGCMPIsets} implies \eqref{e:RoyenGCI} since $\gamma(K_1+K_2) \le 1$. 
}

Let $\Gamma$ denote the covariance matrix $\Gamma_1$ in
\eqref{e:GCI}, so that
\[
 \Gamma=\begin{pmatrix}
 {\rm id}_n & {\rm id}_n\\
 {\rm id}_n & {\rm id}_n
 \end{pmatrix},
 \qquad G_\Gamma\ \text{has the law of }(G,G).
\]

\begin{theorem}\label{t:ConsequencesGCMPI}
Let $X_1,X_2$ be centered random vectors in $\R^n$ with log-concave
densities. Then
\begin{equation}\label{e:ConsequencesGCMPI}
\begin{aligned}
 &e^{-D(X_1\|G)}e^{-D(X_2\|G)}\\
 &\quad\le \sup_{\overline X\in\Pi(X_1,X_2)}
 \exp\!\left[
 -D_{\rm LC}(\overline X\|G_\Gamma)
 -D_{\rm LC}(\overline X_1+\overline X_2\|G)
 \right].
\end{aligned}
\end{equation}
\end{theorem}

We take $I=J=2$, $E_1=E_2=\R^n$ and
\[
\begin{gathered}
 p=0,\qquad \lambda_1=\lambda_2=\tfrac12,\qquad
 p_1=p_2=2,\qquad \mathcal{A}_1^\flat=\mathcal{A}_2^\flat=0,\\
 q_1=q_2=1,\qquad \mathcal Q=0,\\
 V_1=\R^{2n},\qquad \Gamma_1=\Gamma,\qquad
 L_1(x_1,x_2)=(x_1,x_2),\\
 V_2=\R^n,\qquad \Gamma_2={\rm id}_n,\qquad
 L_2(x_1,x_2)=x_1+x_2 .
\end{gathered}
\]
Theorem~\ref{t:MainEPICoupling} then gives
\[
\begin{aligned}
 &e^{-D(X_1\|G)}\cdot e^{-D(X_2\|G)}\\
 &\quad\le e^{{\rm D}_{\rm LC}^{(\mathcal G)}}
 \sup_{\overline X\in\Pi(X_1,X_2)}
 \left\{e^{-D_{\rm LC}(\overline X\|G_\Gamma)}
 \cdot e^{-D_{\rm LC}(\overline X_1+\overline X_2\|G)}\right\}.
\end{aligned}
\]
For this datum, evaluating the Gaussian constant again gives $e^{{\rm D}_{\rm LC}^{(\mathcal G)}}=1$.
{
As a geometric consequence of this inequality, the GCRSI \eqref{e:ConsequencesGCMPIsets} follows as $X_i \sim \gamma(\cdot \mid K_i)$. 
Moreover, the inequality \eqref{e:ConsequencesGCMPI} implies the following entropic Gaussian correlation inequality as \eqref{e:ConsequencesGCMPIsets} implies \eqref{e:RoyenGCI}. }

\begin{theorem}[Entropic Gaussian correlation inequality]\label{t:ConsequencesGCI}
Let $X_1,X_2$ be centered random vectors in $\R^n$ with log-concave
densities. Then
\begin{equation}\label{e:ConsequencesGCI}
 e^{-D(X_1\|G)}\cdot e^{-D(X_2\|G)}
 \le \sup_{\overline X\in\Pi(X_1,X_2)}
 e^{-D_{\rm LC}(\overline X\|G_\Gamma)} .
\end{equation}
\end{theorem}

\begin{remark}
In the setting of this theorem, the inequality is equivalent to
Courtade's entropic Gaussian correlation inequality~\cite[Theorem~1]{Courtade_GCI}.
His preprint appeared shortly before ours, and independently of our work. 
Courtade's proof differs from ours in that it uses stochastic tools
such as the F\"ollmer drift.
See also the discussion of \eqref{e:Equiv_Courtade_GCI} below. 
\end{remark}

\ifshortpreview\else
\section{Basic properties of the regularized relative entropy}
In this section we develop basic properties of the regularized relative entropy. 
Indeed, we work on more general setup as it will be needed later. 

\subsection{A more general reguralized relative entropy}
Let us correct the definition of more log-concave and log-convex. 
    \begin{definition}[More log-concave / log-convex]
    We say that a function $f : \R^n \rightarrow \R_+$ is  log-concave (respectively, log-convex) if $\log f : \R^n \rightarrow \R \cup \{-\infty\}$ is concave (respectively, convex). For $A \in \mathrm{Sym}_{\geq 0}(n)$, we say that $f$ is more log-concave (respectively, more log-convex) than $g_{A}$ if $f / g_{A} $ is log-concave (respectively, log-convex). Here, 
    $$
    g_A(x):= e^{-\frac12 \langle x, Ax\rangle},\quad x\in \R^n. 
    $$
    \end{definition}
    
    When $A = 0$, note that $f$ is more log-concave than $g_A$ if and only if $f$ is log-concave. When $f$ is $C^2$-smooth and given $0\le A^\flat\le A^\sharp < \infty$, it is easy to see that $f$ is more log-concave than $g_{A^\flat}$ and more log-convex than $g_{A^\sharp}$ if and only if
    \[
    A^\flat \leq \nabla^2 ( -\log\, f )(x) \leq A^\sharp,  \;\;\; \forall x \in \R^n . 
    \]
    We then introduce a class of regularized functions. 
    \begin{definition}[Classes of log-concave functions $\mathcal F$]
    Let $\mu$ be a measure on $\R^n$. Fix regularization parameters
    $A^\flat\in\mathrm{Sym}_{\ge 0}(n)$ and
    $A^\sharp\in\mathrm{Sym}_{\ge 0}(n)\cup\{\infty\}$
    with $A^\flat\le A^\sharp$.
    For $A^\sharp<\infty$, the class $\mathcal F_{A^\flat,A^\sharp}(\mu)$ consists of the
    nonnegative $\mu$-integrable functions that are more log-concave
    than $g_{A^\flat}$ and more log-convex than $g_{A^\sharp}$.
    For $A^\sharp=\infty$, we define
    \[
     \mathcal F_{A^\flat,\infty}(\mu)
     :=\{f\in L^1_+(\mu): f/g_{A^\flat}\ \text{is log-concave}\}, 
    \]
    where $L^1_+(\mu) := \{ f \in L^1(\mu)\, :\, f \ge0, \; \int_{\R^n}f\, d\mu>0\}$. 
            The subclass of $\mu$-centered functions, namely $f\in \mathcal{F}_{A^\flat,A^\sharp}(\mu)$ with $\int_{\R^n} x f(x) \, d\mu(x) = 0$, is denoted by $\mathcal F^{(o)}_{A^\flat,A^\sharp}(\mu)$. The subclass of even functions is denoted by $\mathcal F^{(e)}_{A^\flat,A^\sharp}(\mu)$.     
    \end{definition}
    
    \begin{example}
Let $-\infty\le B^\flat\le B^\sharp\le\infty$ and
$\Gamma\in{\rm Sym}_{>0}(n)$. For $B\in{\rm Sym}(n)$,
\[
 g_B\in\mathcal F_{B^\flat,B^\sharp}(d\gamma_\Gamma)
 \quad\Longleftrightarrow\quad
 B^\flat\le B\le B^\sharp\quad\text{and}\quad B>-\Gamma^{-1}.
\]
\end{example}

For a random vector $X$ with the density $\rho_X$, the notation
$X\in\mathcal F_{A^\flat,A^\sharp}(\R^n)$ means that
$\rho_X\in\mathcal F_{A^\flat,A^\sharp}(dx)$. 
We define the regularized relative entropy associated with the class $\mathcal{F}_{B^\flat, B^\sharp}$. 
\begin{definition}[Regularized relative and differential entropies]\label{def:RegEntropies}
Let $\Gamma \in {\rm Sym}_{\ge0}(\R^n)$ and $0\le B^\flat \le B^\sharp \le \infty$. 
For a random vector $X$ in $\R^n$ with finite second moment, the regularized relative entropy is
\[
 D_{B^\flat,B^\sharp}(X\|G_\Gamma)
 :=\sup_{f\in\mathcal F_{B^\flat,B^\sharp}(d\gamma_{\Gamma})}
 \left\{\mathbb E[\log f(X)]-\log \mathbb{E} [ f(G_\Gamma) ] \right\}.
\]
We define the regularized differential entropy by
\[
\begin{aligned}
 h_{B^\flat,B^\sharp}(X)
 &=\inf_{f\in\mathcal F_{B^\flat,B^\sharp}(dx)}
 \left\{\log\int_{\R^n} f(x)\,dx-\mathbb E[\log f(X)]\right\}.
\end{aligned}
\]
For both regularized entropies, the superscripts $(o)$, $(e)$ and
$(\mathcal G)$ restrict the tests to functions centered with respect
to the reference measure, even functions and centered Gaussian
functions $g_A$, respectively.
\end{definition}

{
Remark that since $f \in F_{B^\flat,B^\sharp}(d\gamma_\Gamma)$ satisfies $f \in L_+^1(\gamma_\Gamma)$ and is log-concave, it holds that $0< \mathbb{E}[f(G_\Gamma)]<\infty$ and $f \gamma_\Gamma$ has Gaussian decay at infinity on the support of $\gamma_\Gamma$. In particular, one has $\mathbb E[\max(\log f(X), 0)] <\infty$. Hence $D_{B^\flat,B^\sharp}(X\|G_\Gamma)$ is well-defined. Similarly, we see that $h_{B^\flat,B^\sharp}(X)$ is also well-defined since $f \in \mathcal F_{B^\flat,B^\sharp}(dx)$ has a exponential decay at infinity. 
}

\subsection{Basic properties of the regularized relative entropy}

We first show that Gaussian tests suffice to compute
$h_{B^\flat,B^\sharp}(G_\Sigma)$. We then pass to the relative entropy
$D_{B^\flat,B^\sharp}(G_\Sigma\|G_\Gamma)$ by changing the reference measure.
For $f>0$ recall that
\[
 \|f(G_\Sigma)\|_0
 :=\lim_{p\downarrow0}\|f(G_\Sigma)\|_p
 =\exp\bigl(\mathbb E[\log f(G_\Sigma)]\bigr),
\]
where $\|f(G_\Sigma)\|_p=\bigl(\mathbb E[f(G_\Sigma)^p]\bigr)^{1/p}$.

\begin{lemma}\label{l:Gaussian_Fil_Ent}
Let $0\le B^\flat\le B^\sharp$  and
$\Sigma\in{\rm Sym}_{>0}(n)$. Then
\begin{align}\label{e:ClosedFormGaussStep1}
 h_{B^\flat,B^\sharp}(G_\Sigma)
 &=\inf_{B^\flat\le A\le B^\sharp}
 \left\{\log\int_{\R^n}g_A\,dx-\mathbb E[\log g_A(G_\Sigma)]\right\}\\
 &=h_{B^\flat,B^\sharp}^{(\mathcal G)}(G_\Sigma)\notag\\
 &=\inf_{B^\flat\le A\le B^\sharp}
 \frac12\bigl({\rm Tr}(A\Sigma)-\log\det A\bigr)
 +\frac n2\log(2\pi).
\end{align}
\end{lemma}

\begin{proof}
By the variational definition,
\begin{align*}
 h_{B^\flat,B^\sharp}(G_\Sigma)
 &=\inf_{f\in\mathcal F_{B^\flat,B^\sharp}(dx)}
 \left\{\log\int f\,dx-\mathbb E[\log f(G_\Sigma)]\right\}\\
 &=\log\inf_{f\in\mathcal F_{B^\flat,B^\sharp}(dx)}
 \frac{\|f\|_{L^1(dx)}}{\|f(G_\Sigma)\|_0}.
\end{align*}
For such an $f$, set $F(x)=f(x)^p\rho_{G_\Sigma}(x)$, where
$\rho_{G_\Sigma}$ is the density of $G_\Sigma$. Then
\begin{align*}
 \frac{\|f\|_{L^1(dx)}}{\|f(G_\Sigma)\|_0}
 &=\lim_{p\downarrow0}\frac{\|f\|_{L^1(dx)}}{\|f(G_\Sigma)\|_p}\\
 &=\lim_{p\downarrow0}
 \frac{\int_{\R^n}F^{1/p}\rho_{G_\Sigma}^{-1/p}\,dx}
 {(\int_{\R^n}F\,dx)^{1/p}},
\end{align*}
and $F\in\mathcal F_{pB^\flat+\Sigma^{-1},pB^\sharp+\Sigma^{-1}}(dx)$.
Writing
\[
 \int_{\R^n}F^{1/p}\rho_{G_\Sigma}^{-1/p}\,dx
 =C_\Sigma\int_{\R^n}e^{\frac12\langle x,\mathcal Qx\rangle}F(x)^c\,dx
\]
with $\mathcal Q=\Sigma^{-1}/p>0$ and $c=1/p>0$, we obtain an inverse
Brascamp--Lieb problem. The positivity of $c$ and $\mathcal Q$ ensures
the non-degeneracy condition of Barthe and Wolff~\cite{Barthe_Wolff}.
The regularized inverse Brascamp--Lieb inequality
of Ammari~\cite[Theorem~2.7]{Ammari} therefore gives
\begin{align*}
 \frac{\|f\|_{L^1(dx)}}{\|f(G_\Sigma)\|_0}
 &\ge\lim_{p\downarrow0}
 \inf_{\substack{pB^\flat+\Sigma^{-1}\le\mathcal A\\
                   \mathcal A\le pB^\sharp+\Sigma^{-1}}}
 \frac{\int_{\R^n}g_{\mathcal A}^{1/p}\rho_{G_\Sigma}^{-1/p}\,dx}
 {(\int_{\R^n}g_{\mathcal A}\,dx)^{1/p}}\\
 &=\lim_{p\downarrow0}\inf_{B^\flat\le A\le B^\sharp}
 \frac{\int_{\R^n}g_A\,dx}{(\mathbb E[g_A(G_\Sigma)^p])^{1/p}}.
\end{align*}
By 
    \begin{equation}\label{e:Technical4Nov}
        \lim_{p\downarrow 0} \inf_{ B^\flat \le A \le B^\sharp } \frac{ \| g_A \|_{L^1(dx)} }{\|g_A(G_\Sigma)\|_p}
        = 
        \inf_{ B^\flat \le A \le B^\sharp }\lim_{p\downarrow 0} \frac{ \| g_A \|_{L^1(dx)} }{\|g_A(G_\Sigma)\|_p}, 
    \end{equation}
    we see that 
\begin{align*}
 \frac{\|f\|_{L^1(dx)}}{\|f(G_\Sigma)\|_0}
 &\ge\inf_{B^\flat\le A\le B^\sharp}\lim_{p\downarrow0}
 \frac{\int_{\R^n}g_A\,dx}{(\mathbb E[g_A(G_\Sigma)^p])^{1/p}}\\
 &=\inf_{B^\flat\le A\le B^\sharp}
 \frac{\|g_A\|_{L^1(dx)}}{\|g_A(G_\Sigma)\|_0}.
\end{align*}
It follows that
\begin{align*}
 h_{B^\flat,B^\sharp}(G_\Sigma)
 &\ge\log\inf_{B^\flat\le A\le B^\sharp}
 \frac{\|g_A\|_{L^1(dx)}}{\|g_A(G_\Sigma)\|_0}\\
 &=\inf_{B^\flat\le A\le B^\sharp}
 \left\{\log\int_{\R^n}g_A\,dx-\mathbb E[\log g_A(G_\Sigma)]\right\}.
\end{align*}
The reverse inequality follows by testing with $g_A$.
\end{proof}

As for ordinary relative entropy, changing the reference from Lebesgue
measure to a non-degenerate Gaussian introduces a normalization constant
and a quadratic moment of $X$. The next identities transfer properties
of the regularized relative entropy to the Gaussian setting.

\begin{proposition}
Let $\Gamma\in{\rm Sym}_{>0}(n)$ and let $X$ be a random vector in $\R^n$.
Then
\begin{equation}\label{e:EntGauss<->Leb}
 D(X\|G_\Gamma)=\frac12\log\det(2\pi\Gamma)
 +\frac12\mathbb E\langle X,\Gamma^{-1}X\rangle-h(X).
\end{equation}
For $*\in\{\mathcal G,e,\emptyset\}$, with
$\mathcal F^{(\emptyset)}_{B^\flat,B^\sharp}=\mathcal F_{B^\flat,B^\sharp}$,
we also have
\begin{equation}\label{e:FilEntGauss<->Leb}
\begin{aligned}
 D^{(*)}_{B^\flat,B^\sharp}(X\|G_\Gamma)
 &=\frac12\log\det(2\pi\Gamma)
 +\frac12\mathbb E\langle X,\Gamma^{-1}X\rangle\\
 &\quad-h^{(*)}_{B^\flat+\Gamma^{-1},B^\sharp+\Gamma^{-1}}(X).
\end{aligned}
\end{equation}
\end{proposition}

\begin{proof}
First, writing $\rho_X$ for the density of $X$, we have
\begin{align*}
 D(X\|G_\Gamma)
 &=\mathbb E\!\left[\log\left(
 \det(2\pi\Gamma)^{1/2}e^{\frac12\langle X,\Gamma^{-1}X\rangle}
 \rho_X(X)\right)\right]\\
 &=\frac12\log\det(2\pi\Gamma)
 +\frac12\mathbb E\langle X,\Gamma^{-1}X\rangle-h(X).
\end{align*}
For the regularized identity, write
$k(x)=h(x)e^{-\frac12\langle x,\Gamma^{-1}x\rangle}$.
Then $h\in\mathcal F^{(*)}_{B^\flat,B^\sharp}(d\gamma_\Gamma)$ if and
only if $k\in\mathcal F^{(*)}_{B^\flat+\Gamma^{-1},B^\sharp+\Gamma^{-1}}(dx)$.
Thus
\begin{align*}
 &D^{(*)}_{B^\flat,B^\sharp}(X\|G_\Gamma)\\
 &=\sup_{h\in\mathcal F^{(*)}_{B^\flat,B^\sharp}(d\gamma_\Gamma)}
 \left\{\mathbb E[\log h(X)]-\log\mathbb E[h(G_\Gamma)]\right\}\\
 &=\frac12\log\det(2\pi\Gamma)
 +\frac12\mathbb E\langle X,\Gamma^{-1}X\rangle\\
 &\quad+\sup_{k\in\mathcal F^{(*)}_{B^\flat+\Gamma^{-1},B^\sharp+\Gamma^{-1}}(dx)}
 \left\{\mathbb E[\log k(X)]-\log\int_{\R^n}k\,dx\right\}\\
 &=\frac12\log\det(2\pi\Gamma)
 +\frac12\mathbb E\langle X,\Gamma^{-1}X\rangle
 -h^{(*)}_{B^\flat+\Gamma^{-1},B^\sharp+\Gamma^{-1}}(X).
\end{align*}
\end{proof}

\begin{remark}
Taking $X=G_\Sigma$ in \eqref{e:FilEntGauss<->Leb} and applying
Lemma~\ref{l:Gaussian_Fil_Ent} gives
\begin{equation}\label{ClosedForm2}
\begin{aligned}
 &D_{B^\flat,B^\sharp}(G_\Sigma\|G_\Gamma)\\
 &=\frac12\log\det(2\pi\Gamma)
 +\frac12\mathbb E\langle G_\Sigma,\Gamma^{-1}G_\Sigma\rangle
 -h_{B^\flat+\Gamma^{-1},B^\sharp+\Gamma^{-1}}(G_\Sigma)\\
 &=\frac12\log\det(2\pi\Gamma)
 +\frac12\mathbb E\langle G_\Sigma,\Gamma^{-1}G_\Sigma\rangle
 -h^{(\mathcal G)}_{B^\flat+\Gamma^{-1},B^\sharp+\Gamma^{-1}}(G_\Sigma)\\
 &=D^{(\mathcal G)}_{B^\flat,B^\sharp}(G_\Sigma\|G_\Gamma).
\end{aligned}
\end{equation}
In particular, for $\Gamma\in{\rm Sym}_{>0}(n)$,
\begin{equation}\label{ClosedForm3}
 D_{B^\flat,B^\sharp}(G_\Sigma\|G_\Gamma)
 =\sup_{B^\flat\le A\le B^\sharp}
 \left\{\frac12\log\det({\rm id}_n+\Gamma A)
 -\frac12{\rm Tr}(A\Sigma)\right\}.
\end{equation}
\end{remark}

We next show that even test functions suffice when $X$ has an even law.

\begin{lemma}\label{l:RemoveEven(Ent)}
Let $-\infty\le B^\flat\le B^\sharp\le\infty$ and let $\Gamma\in{\rm Sym}_{\ge 0}(n)$.
If $X$ has a density, $\mathbb E|X|^2<\infty$ and $X$ and $-X$ have
the same law, then
\[
 D_{B^\flat,B^\sharp}(X\|G_\Gamma)
 =D^{(e)}_{B^\flat,B^\sharp}(X\|G_\Gamma).
\]
\end{lemma}

\begin{proof}
For $h\in\mathcal F_{B^\flat,B^\sharp}(d\gamma_\Gamma)$, put
$h^{(e)}(x)=h(x)^{1/2}h(-x)^{1/2}$.
Then $h^{(e)}\in\mathcal F^{(e)}_{B^\flat,B^\sharp}(d\gamma_\Gamma)$.
By Cauchy--Schwarz and the symmetry of $X$ and $\gamma_\Gamma$,
\begin{align*}
 &\mathbb E[\log h^{(e)}(X)]-\log\int h^{(e)}\,d\gamma_\Gamma\\
 &=\tfrac12\mathbb E[\log h(X)]+\tfrac12\mathbb E[\log h(-X)]
   -\log\int h(x)^{1/2}h(-x)^{1/2}\,d\gamma_\Gamma(x)\\
 &\ge \tfrac12\mathbb E[\log h(X)]+\tfrac12\mathbb E[\log h(-X)]\\
 &\qquad -\tfrac12\log\int h(x)\,d\gamma_\Gamma(x)
          -\tfrac12\log\int h(-x)\,d\gamma_\Gamma(x)\\
 &=\mathbb E[\log h(X)]-\log\int h\,d\gamma_\Gamma .
\end{align*}
Taking the supremum over $h$ gives
\[
 D^{(e)}_{B^\flat,B^\sharp}(X\|G_\Gamma)
 \ge \sup_{h\in\mathcal F_{B^\flat,B^\sharp}(d\gamma_\Gamma)}
 \left\{\mathbb E[\log h(X)]-\log\int h\,d\gamma_\Gamma\right\}.
\]
The reverse inequality follows by inclusion of the test classes.
\end{proof}

For a centered random vector, we can likewise restrict the supremum
to centered test functions.

\begin{lemma}\label{l:FilEnt_Centered}
Let $0\le B^\flat\le B^\sharp\le+\infty$ and
$\Gamma\in{\rm Sym}_{\ge 0}(n)$. If $X$ is centered, has a density
and satisfies $\mathbb E|X|^2<\infty$, then
\begin{align*}
 D_{B^\flat,B^\sharp}(X\|G_\Gamma)
 &=\sup_{h\in\mathcal F^{(o)}_{B^\flat,B^\sharp}(d\gamma_\Gamma)}
 \left\{\mathbb E[\log h(X)]-\log\mathbb E[h(G_\Gamma)]\right\}\\
 &=: D^{(o)}_{B^\flat,B^\sharp}(X\|G_\Gamma).
\end{align*}
\end{lemma}

\begin{proof}
For $h\in\mathcal F^{(o)}_{B^\flat,B^\sharp}(d\gamma_\Gamma)$ and
$b\in\R^n$, set $h_b(x)=h(x)e^{\langle b,x\rangle}$.
Since $\Gamma$ is finite, $h_b\in\mathcal F_{B^\flat,B^\sharp}(d\gamma_\Gamma)$
for each $b$. Writing the supremum in terms of these exponential tilts gives
\[
 D_{B^\flat,B^\sharp}(X\|G_\Gamma)
 =\sup_{\substack{h\in\mathcal F^{(o)}_{B^\flat,B^\sharp}(d\gamma_\Gamma)\\ b\in\R^n}}
 \left\{\mathbb E[\log h_b(X)]-\log\mathbb E[h_b(G_\Gamma)]\right\}.
\]
Since $\mathbb E X=0$,
\[
 \mathbb E[\log h_b(X)]
 =\mathbb E[\log h(X)]+\langle b,\mathbb E X\rangle
 =\mathbb E[\log h(X)].
\]
A critical point of $b\mapsto\log\mathbb E[h_b(G_\Gamma)]$ satisfies
\[
 \mathbb E[G_\Gamma e^{\langle b,G_\Gamma\rangle}h(G_\Gamma)]
 =\mathbb E[G_\Gamma h_b(G_\Gamma)]=0.
\]
This is precisely the centering condition for $h_b$ with respect to
$\gamma_\Gamma$, which holds at $b=0$. For $\lambda\in(0,1)$ and
$a\ne b$ in $\R^n$, H\"older's inequality and the fact that $h_a$
and $h_b$ cannot be proportional give
\[
 \log\mathbb E[h_{\lambda a+(1-\lambda)b}(G_\Gamma)]
 <\lambda\log\mathbb E[h_a(G_\Gamma)]
 +(1-\lambda)\log\mathbb E[h_b(G_\Gamma)].
\]
The critical point of a strictly convex function is unique and is
a global minimum. Consequently, for every $b$,
\[
 \log\mathbb E[h_b(G_\Gamma)]\ge\log\mathbb E[h(G_\Gamma)],
\]
or equivalently,
\[
 \mathbb E[\log h_b(X)]-\log\mathbb E[h_b(G_\Gamma)]
 \le\mathbb E[\log h(X)]-\log\mathbb E[h(G_\Gamma)].
\]
This proves the inequality $\le$ in the lemma. The reverse inequality
follows by taking $b=0$. 
\end{proof}

We collect the preceding lemmas in the following statement.

\begin{proposition}\label{t:Saturation+Finiteness}
\begin{itemize}
\item[(i)] Let $*\in\{\mathcal G,e,o\}$, let $0\le B^\flat\le B^\sharp$
and let $X\in\mathcal F^{(*)}_{-\infty,\infty}(\R^n)$ have a density and finite second moment.
For $\Gamma\in{\rm Sym}_{\ge 0}(n)$ we have
\[
 D_{B^\flat,B^\sharp}(X\|G_\Gamma)
 =D_{B^\flat,B^\sharp}^{(*)}(X\|G_\Gamma).
\]
For Lebesgue reference ($\Gamma=\infty$) this reads
$h_{B^\flat,B^\sharp}(X)=h_{B^\flat,B^\sharp}^{(*)}(X)$.
\item[(ii)] Let $B^\sharp<+\infty$ and
$\Gamma\in{\rm Sym}_{\ge 0}(n)$. For every
$X\in\mathcal F^{(o)}_{-\infty,\infty}(\R^n)$ with a density and finite second moment,
\begin{align*}
 D_{0,B^\sharp}^{(\mathcal G)}(X\|G_\Gamma)
 &\le D_{0,B^\sharp}^{(e)}(X\|G_\Gamma)
 \le D_{0,B^\sharp}^{(o)}(X\|G_\Gamma)\\
 &=D_{0,B^\sharp}(X\|G_\Gamma)\le C_n(B^\sharp,\Gamma).
\end{align*}
For $\Gamma=\infty$ and any $X$ with a density and finite second moment,
\[
 h^{(\mathcal G)}_{0,B^\sharp}(X)\ge h^{(e)}_{0,B^\sharp}(X)
 \ge h_{0,B^\sharp}(X)\ge -C_n(B^\sharp).
\]
\end{itemize}
\end{proposition}

\begin{proof}
Part (i) follows from Lemma~\ref{l:Gaussian_Fil_Ent} with a limiting
argument for possibly degenerate $\Gamma$, together with
Lemmas~\ref{l:RemoveEven(Ent)} and~\ref{l:FilEnt_Centered}.

For (ii), first take $\Gamma\in{\rm Sym}_{\ge 0}(n)$ and
$h\in\mathcal F_{0,B^\sharp}^{(o)}(d\gamma_\Gamma)$.
By log-concavity and \cite[proof of Lemma~3.2]{MNT_GCMPI}, there
exists $a\in\R^n$ such that
\[
 h(x)\le h(0)e^{\langle a,x\rangle}.
\]
Since $X$ is centered, this gives
\[
 \mathbb E[\log h(X)]\le \log h(0)+\langle a,\mathbb E X\rangle=\log h(0).
\]
On the other hand, $\mathbb E[G_\Gamma h(G_\Gamma)]=0$.
Since $h$ is more log-convex than $g_{B^\sharp}$,
$h\gamma_\Gamma$ is more log-convex than $g_\Lambda$ on
$\operatorname{supp}(\gamma_\Gamma)$ for $\Lambda>0$ sufficiently
large, depending only on $B^\sharp$ and $\Gamma$. In particular,
\[
 c_n e^{-\Lambda|x|^2}h(0)\le h(x)\gamma_\Gamma(x)
 \qquad (x\in\operatorname{supp}(\gamma_\Gamma)),
\]
where the Gaussian density is taken on its support. It follows that
\[
 \log\mathbb E[h(G_\Gamma)]\ge\log c_n+\log h(0)
 +\log\mathbb E[e^{-\Lambda|G_\Gamma|^2}].
\]
Hence
\begin{align*}
 \mathbb E[\log h(X)]-\log\mathbb E[h(G_\Gamma)]
 &\le -\log c_n-\mathbb E[\log e^{-\Lambda|G_\Gamma|^2}]\\
 &=C_n(B^\sharp,\Gamma).
\end{align*}

For $\Gamma=\infty$ we cannot restrict the test functions to be centered.
Take $h\in\mathcal F_{0,B^\sharp}(dx)$ and let $b$ be the mean of a
random vector with density $h/\int h\,dx$. By
\cite[Lemma~3.1 and proof of Lemma~3.2]{NT_GCI}, for $\Lambda>0$ sufficiently large,
\[
 c_n e^{-\Lambda|x-b|^2}h(b)\le h(x)\le C_n h(b).
\]
Thus
\begin{align*}
 \mathbb E[\log h(X)]&\le\log C_n+\log h(b),\\
 \log\int h\,dx&\ge\log c_n+\log h(b)+\log\int e^{-\Lambda|x|^2}\,dx.
\end{align*}
Subtracting and taking the infimum over $h$ gives
\[
 h_{0,B^\sharp}(X)
 \ge \log(c_n/C_n)+\log\int e^{-\Lambda|x|^2}\,dx
 =-C_n(B^\sharp).
\]
\end{proof}

If $X$ has enough log-concavity and log-convexity then the regularized relative entropy is same as the classical relative entropy. 
\begin{lemma}\label{l:FilEnt=Ent}
Let $B^\flat,B^\sharp\in{\rm Sym}(n)$ with $B^\flat\le B^\sharp$.
Then
\begin{equation}\label{e:FilEnt=Ent}
 h_{B^\flat,B^\sharp}(X)=h(X)
 \qquad\text{for all }X\in\mathcal F_{B^\flat,B^\sharp}(\R^n).
\end{equation}
In particular, for Gaussian random vectors,
\begin{equation}\label{e:FilEnt=Ent(Gaussian)}
 h_{B^\flat,B^\sharp}(G_\Sigma)=h(G_\Sigma)
 \qquad\text{if }B^\flat\le\Sigma^{-1}\le B^\sharp .
\end{equation}
More generally, if $\Gamma\in{\rm Sym}_{>0}(n)$, then
\[
 D_{B^\flat,B^\sharp}(X\|G_\Gamma)=D(X\|G_\Gamma)
 \quad\text{for }X\in\mathcal F_{B^\flat+\Gamma^{-1},B^\sharp+\Gamma^{-1}}(\R^n).
\]
In particular,
\begin{equation}\label{e:FilEnt=Ent(Reloaded)}
\begin{aligned}
 D_{B^\flat,B^\sharp}(G_\Sigma\|G_\Gamma)&=D(G_\Sigma\|G_\Gamma)\\
 &\text{if }B^\flat+\Gamma^{-1}\le\Sigma^{-1}\le B^\sharp+\Gamma^{-1}.
\end{aligned}
\end{equation}
\end{lemma}

\begin{proof}
By the variational definition,
\[
 h_{B^\flat,B^\sharp}(X)
 =\inf_{f\in\mathcal F_{B^\flat,B^\sharp}(dx)}
 \left\{\log\int f\,dx-\mathbb E[\log f(X)]\right\}\ge h(X).
\]
If $X\in\mathcal F_{B^\flat,B^\sharp}(\R^n)$, the test $f=\rho_X$
is admissible and gives
\[
 h_{B^\flat,B^\sharp}(X)\le -\mathbb E[\log\rho_X(X)]=h(X).
\]
For the Gaussian reference, we can either use (\ref{e:FilEntGauss<->Leb})
or repeat this argument with
$f=\rho_X/\gamma_\Gamma\in\mathcal F_{B^\flat,B^\sharp}(d\gamma_\Gamma)$
when $X\in\mathcal F_{B^\flat+\Gamma^{-1},B^\sharp+\Gamma^{-1}}(\R^n)$.
\end{proof}

When we derive a geometric inequality from entropic inequality, the following lemma is useful. 
\begin{lemma}\label{l:H^0ConvexSet}
Let $K\subset\R^n$ be convex.
\begin{enumerate}
\item If $X$ has a density, $\mathbb E|X|^2<\infty$ and
$\operatorname{supp}P_X\subset K$, then
\begin{equation}\label{e:SuppX<K}
 D_{0,\infty}(X\|G_\Gamma)\ge -\log\mathbb P(G_\Gamma\in K).
\end{equation}
\item If $X\sim\gamma_\Gamma(\cdot\mid K)$, then
\begin{equation}\label{e:H^0-ConvexSet}
 D_{0,\infty}(X\|G_\Gamma)=D(X\|G_\Gamma)
 =-\log\mathbb P(G_\Gamma\in K).
\end{equation}
\end{enumerate}
\end{lemma}

\begin{proof}
If $\operatorname{supp}P_X\subset K$, then $X\in K$ almost surely.
Since $K$ is convex, $h=\mathbf{1}_K$ is a log-concave test function.
It follows that
\begin{align*}
 D_{0,\infty}(X\|G_\Gamma)
 &=\sup_{\substack{h\in L^1_+(d\gamma_\Gamma)\\ h\ \text{log-concave}}}
 \left\{\mathbb E[\log h(X)]-\log\mathbb E[h(G_\Gamma)]\right\}\\
 &\ge \mathbb E[\log\mathbf{1}_K(X)]-\log\mathbb E[\mathbf{1}_K(G_\Gamma)]\\
 &=-\log\mathbb P(G_\Gamma\in K).
\end{align*}
The second assertion follows from Lemma~\ref{l:FilEnt=Ent} and the
identity
\[
 D(X\|G_\Gamma)
 =\mathbb E\left[\log\frac{\mathbf{1}_K(X)}{\mathbb P(G_\Gamma\in K)}\right]
 =-\log\mathbb P(G_\Gamma\in K)
\]
for $X\sim\gamma_\Gamma(\cdot\mid K)$.
\end{proof}

We next consider rotations of $X$ and the Gaussian reference vector.

\begin{lemma}\label{l:Rotation}
Let $B^\flat\le B^\sharp$ be symmetric matrices on $\R^n$,
$\Gamma\in\mathrm{Sym}_{\ge 0}(n)$ and $U$ a rotation. Then
\begin{equation}\label{e:RotationRegEnt}
 D_{B^\flat,B^\sharp}(UX\|G_\Gamma)
 = D_{U^*B^\flat U,U^*B^\sharp U}(X\|G_{U^*\Gamma U}).
\end{equation}
For the regularized differential entropy we have
\[
 h_{B^\flat,B^\sharp}(UX)
 =h_{U^*B^\flat U,U^*B^\sharp U}(X).
\]
\end{lemma}

\begin{proof}
For any Borel set $A$, $\mathbb P(UX\in A)=\mathbb P(X\in U^*A)$.
In particular, $U^*G_\Gamma$ has the law of $G_{U^*\Gamma U}$.
Hence for each test function $h$,
\begin{align*}
 &\mathbb E[\log h(UX)]-\log\mathbb E[h(G_\Gamma)]\\
 &\qquad=\mathbb E[\log (h\circ U)(X)]
          -\log\mathbb E[(h\circ U)(G_{U^*\Gamma U})].
\end{align*}
If $h=g_{B^\flat}f=g_{B^\sharp}g$, with $f$ log-concave and $g$
log-convex, then
\[
 (h\circ U)(x)=g_{U^*B^\flat U}(x) f(Ux)
              =g_{U^*B^\sharp U}(x) g(Ux).
\]
Composition with $U$ preserves both properties. Applying the same
argument to $U^*$ gives the reverse correspondence of test functions.
Taking the supremum over $h$ gives \eqref{e:RotationRegEnt}.
For the second identity, use the invariance of Lebesgue measure under
$U$ and take the infimum in Definition~\ref{def:RegEntropies}.
\end{proof}

We next introduce conditioning. For random vectors $Y,Z$, write
$P_{Y\mid Z}(\cdot\mid z)$ for the conditional law of $Y$ given $Z=z$.
It is determined for $P_Z$-almost every $z$ by the identities
\[
 \mathbb E\!\left[\mathbf 1_B(Z)P_{Y\mid Z}(A\mid Z)\right]
 =\mathbb P(Y\in A,\,Z\in B)
\]
for all Borel sets $A,B$ in the respective spaces. When this law has
a density, we denote it by
\[
 \rho_{Y\mid Z}(y\mid z)
 =\frac{dP_{Y\mid Z}(\cdot\mid z)}{dy}(y).
\]
If $(Y,Z)$ has joint density $\rho_{Y,Z}$, then for $\rho_Z(z)>0$,
\[
 \rho_{Y\mid Z}(y\mid z)=\frac{\rho_{Y,Z}(y,z)}{\rho_Z(z)},
 \qquad \rho_Z(z)=\int \rho_{Y,Z}(y,z)\,dy.
\]
Equivalently, for every test function $\varphi$,
\[
 \mathbb E[\varphi(Y)\mid Z]
 =\int\varphi(y)\,dP_{Y\mid Z}(y\mid Z)
 \quad\text{almost surely}.
\]
Both sides are functions of $Z$. In particular, one can write
$\mathbb E[\varphi(Y)\mid Z]=h_{\varphi,Y}(Z)$, where
$h_{\varphi,Y}(z)=\int\varphi(y)\,dP_{Y\mid Z}(y\mid z)$.

\begin{definition}
We use $\mid$ for conditioning and $\|$ for the reference measure.
For fixed $z$, $h_{B^\flat,B^\sharp}(Y\mid Z=z)$ denotes the
regularized differential entropy of a random vector with law
$P_{Y\mid Z}(\cdot\mid z)$. We average these values over $Z$ to define
\[
 h_{B^\flat,B^\sharp}(Y\mid Z)
 :=\int h_{B^\flat,B^\sharp}(Y\mid Z=z)\,dP_Z(z).
\]
For the relative entropy we keep the reference measure fixed and set
\[
 D_{B^\flat,B^\sharp}((Y\mid Z)\|d\mathfrak m)
 :=\int D_{B^\flat,B^\sharp}((Y\mid Z=z)\|d\mathfrak m)\,dP_Z(z).
\]
\end{definition}

Unlike the classical entropy, the chain rule for the regularized relative entropy is not true in general. 
However, the following inequality provides a chain rule inequality. This suffices for our later purposes. Write
$B^\flat\oplus B^\flat=\mathrm{diag}(B^\flat,B^\flat)$ and similarly
for $B^\sharp$. For $\Gamma,\Gamma'\in\mathrm{Sym}_{\ge 0}(n)$,
let $G_\Gamma$ and $G'_{\Gamma'}$ be independent centered Gaussian
vectors with covariances $\Gamma$ and $\Gamma'$, respectively.
Their pair has the law of $G_{\Gamma\oplus\Gamma'}$.

\begin{lemma}\label{l:ChainRegEnt}
Let $0\le B^\flat\le B^\sharp$ and let $X,X'$ be random vectors in $\R^n$.
Then
\begin{equation}\label{e:ChainRegEnt}
 h_{B^\flat\oplus B^\flat,B^\sharp\oplus B^\sharp}(X,X')
 \ge h_{B^\flat,B^\sharp}(X')+h_{B^\flat,B^\sharp}(X\mid X').
\end{equation}
For the Gaussian reference measures,
\[
\begin{aligned}
 &D_{B^\flat\oplus B^\flat,B^\sharp\oplus B^\sharp}
   ((X,X')\|G_{\Gamma\oplus\Gamma'})\\
 &\qquad\le D_{B^\flat,B^\sharp}(X'\|G'_{\Gamma'})
     +D_{B^\flat,B^\sharp}((X\mid X')\|G_\Gamma).
\end{aligned}
\]
\end{lemma}

\begin{proof}
The left-hand side of \eqref{e:ChainRegEnt} is the infimum of
\[
 \log\int_{\R^{2n}}h(x,x')\,dx\,dx'-\mathbb E[\log h(X,X')]
\]
over $h\in\mathcal F_{B^\flat\oplus B^\flat,B^\sharp\oplus B^\sharp}(dx\,dx')$.
Set $\tilde h(x')=\int_{\R^n}h(x,x')\,dx$. Adding and subtracting
$\mathbb E[\log\tilde h(X')]$ gives
\begin{align*}
 &\log\int_{\R^{2n}}h(x,x')\,dx\,dx'-\mathbb E[\log h(X,X')]\\
 &=\log\int_{\R^n}\tilde h(x')\,dx'-\mathbb E[\log\tilde h(X')]\\
 &\quad+\mathbb E[\log\tilde h(X')]-\mathbb E[\log h(X,X')].
\end{align*}
Conditioning on $X'$ rewrites the last difference as
\[
 \int\left\{\log\int_{\R^n}h(x,x')\,dx
    -\mathbb E[\log h(X,x')\mid X'=x']\right\}\,dP_{X'}(x').
\]
To bound the two contributions we need the following properties of
$\tilde h$ and $h(\cdot,x')$.

\begin{lemma}\label{l:PreserveConvConc}
With the above notation, if $B^\flat\ge 0$, then
\[
 h\in\mathcal F_{B^\flat\oplus B^\flat,B^\sharp\oplus B^\sharp}(dx\,dx')
 \quad\Longrightarrow\quad
 \tilde h,\ h(\cdot,x')\in\mathcal F_{B^\flat,B^\sharp}(dx).
\]
\end{lemma}

The first contribution is thus bounded below by $h_{B^\flat,B^\sharp}(X')$.
For the second, apply the variational definition at each fixed $x'$
and average over $X'$. This gives the lower bound
\[
\begin{aligned}
 &h_{B^\flat,B^\sharp}(X')
 +\int h_{B^\flat,B^\sharp}(X\mid X'=x')\,dP_{X'}(x')\\
 &\qquad= h_{B^\flat,B^\sharp}(X')+h_{B^\flat,B^\sharp}(X\mid X').
\end{aligned}
\]
Taking the infimum proves \eqref{e:ChainRegEnt}. For Gaussian references,
use $\tilde h(x')=\mathbb E[h(G_\Gamma,x')]$ and
$\mathbb E[\tilde h(G'_{\Gamma'})]$ as the normalizing integral.
The relative entropy uses the negative of the above expression.
Taking its supremum therefore gives the reverse inequality for $D$.
\end{proof}

\begin{proof}[Proof of Lemma~\ref{l:PreserveConvConc}]
By the assumptions on $h$ we have
\[
\begin{aligned}
 h(x,x')&=g_{B^\flat}(x)g_{B^\flat}(x')h_1(x,x')\\
        &=g_{B^\sharp}(x)g_{B^\sharp}(x')h_2(x,x'),
\end{aligned}
\]
where $h_1$ is log-concave and $h_2$ is log-convex. Fixing $x'$ gives
the two required factorizations of $h(\cdot,x')$. Integrating in $x$ gives
\[
\begin{aligned}
 \tilde h(x')&=g_{B^\flat}(x')\int g_{B^\flat}(x)h_1(x,x')\,dx\\
             &=g_{B^\sharp}(x')\int g_{B^\sharp}(x)h_2(x,x')\,dx .
\end{aligned}
\]
Since $B^\flat\ge0$, the function $(x,x')\mapsto g_{B^\flat}(x)h_1(x,x')$
is log-concave. The first integral is therefore log-concave in $x'$ by
Pr\'ekopa--Leindler~\cite{Prekopa}. For the second, log-convexity and H\"older's
inequality give, for $0\le t\le1$,
\begin{align*}
 &\int g_{B^\sharp}(x)h_2(x,(1-t)x_1'+tx_2')\,dx\\
 &\le\int g_{B^\sharp}(x)h_2(x,x_1')^{1-t}h_2(x,x_2')^t\,dx\\
 &\le\left(\int g_{B^\sharp}(x)h_2(x,x_1')\,dx\right)^{1-t}
      \left(\int g_{B^\sharp}(x)h_2(x,x_2')\,dx\right)^t .
\end{align*}
This proves the required log-convexity and hence the claim for $\tilde h$.
\end{proof}

We also have subadditivity property for the regularized entropy. 

\begin{lemma}\label{l:SubaddRegEnt}
Let $B^\flat\le B^\sharp$ be symmetric matrices on $\R^n$ and let
$X,X'$ be random vectors in $\R^n$. Then
\begin{equation}\label{e:SubaddRegEnt}
\begin{aligned}
 &D_{B^\flat\oplus B^\flat,B^\sharp\oplus B^\sharp}
   ((X,X')\|G_{\Gamma\oplus\Gamma'})\\
 &\qquad\ge D_{B^\flat,B^\sharp}(X\|G_\Gamma)
          +D_{B^\flat,B^\sharp}(X'\|G'_{\Gamma'}).
\end{aligned}
\end{equation}
\end{lemma}

\begin{proof}
The left-hand side is the supremum over admissible $h$ of
\[
 \mathbb E[\log h(X,X')]-\log\mathbb E[h(G_\Gamma,G'_{\Gamma'})].
\]
For $h_1\in\mathcal F_{B^\flat,B^\sharp}(d\gamma_\Gamma)$ and
$h_2\in\mathcal F_{B^\flat,B^\sharp}(d\gamma_{\Gamma'})$, the product
$h(x,x')=h_1(x)h_2(x')$ belongs to
$\mathcal F_{B^\flat\oplus B^\flat,B^\sharp\oplus B^\sharp}
(d\gamma_{\Gamma\oplus\Gamma'})$.
Independence of the two Gaussian reference vectors gives
\begin{align*}
 &\mathbb E[\log h(X,X')]-\log\mathbb E[h(G_\Gamma,G'_{\Gamma'})]\\
 &=\mathbb E[\log h_1(X)]-\log\mathbb E[h_1(G_\Gamma)]\\
 &\quad+\mathbb E[\log h_2(X')]-\log\mathbb E[h_2(G'_{\Gamma'})].
\end{align*}
Taking the two suprema separately proves \eqref{e:SubaddRegEnt}.
\end{proof}

\begin{remark}
For Lebesgue measure the same product tests give subadditivity of
the regularized differential entropy,
\[
 h_{B^\flat\oplus B^\flat,B^\sharp\oplus B^\sharp}(X,X')
 \le h_{B^\flat,B^\sharp}(X)+h_{B^\flat,B^\sharp}(X').
\]
Indeed, separate minimization over the two factors gives an upper
bound on the infimum over all joint tests.
\end{remark}

Lemmas~\ref{l:ChainRegEnt} and~\ref{l:SubaddRegEnt} imply the following
monotonicity under conditioning.

\begin{corollary}\label{cor:ConditioningReduce}
Let $0\le B^\flat\le B^\sharp$ and let $X,X'$ be random vectors in $\R^n$.
Then
\begin{equation}\label{e:ConditioningReduce}
 h_{B^\flat,B^\sharp}(X)\ge h_{B^\flat,B^\sharp}(X\mid X').
\end{equation}
\end{corollary}

\begin{proof}
Apply \eqref{e:SubaddRegEnt} and then \eqref{e:ChainRegEnt} with
Lebesgue reference measures to obtain
\begin{align*}
 h_{B^\flat,B^\sharp}(X)+h_{B^\flat,B^\sharp}(X')
 &\ge h_{B^\flat\oplus B^\flat,B^\sharp\oplus B^\sharp}(X,X')\\
 &\ge h_{B^\flat,B^\sharp}(X')+h_{B^\flat,B^\sharp}(X\mid X').
\end{align*}
This proves the claim when $h_{B^\flat,B^\sharp}(X')$ is finite.
In general, conditioning on $X'$ gives, for every admissible $f$,
\[
 \log\int f\,dx-\mathbb E[\log f(X)]
 \ge \int h_{B^\flat,B^\sharp}(X\mid X'=x')\,dP_{X'}(x').
\]
Taking the infimum over $f$ proves the assertion directly.
\end{proof}

We may condition on a further random vector.

\begin{lemma}\label{l:Conditioning_3_RV}
Let $0\le B^\flat\le B^\sharp$ and let $X,Y,Z$ be random vectors. Then
\[
 h_{B^\flat,B^\sharp}(Z\mid X,Y)\le h_{B^\flat,B^\sharp}(Z\mid Y).
\]
\end{lemma}

We first establish concavity of the regularized differential entropy under mixtures of laws.

\begin{lemma}
For any probability desities with finite second moment 
$\rho_1,\rho_2$ and any $\lambda\in[0,1]$, we have
\[
 h_{B^\flat,B^\sharp}\bigl((1-\lambda)\rho_1+\lambda\rho_2\bigr)
 \ge (1-\lambda)h_{B^\flat,B^\sharp}(\rho_1)
     +\lambda h_{B^\flat,B^\sharp}(\rho_2).
\]
More generally, for a probability measure $\nu$ and and family of probability densities 
$(\rho_t)_t$ whose mixture has finite second moment, 
\begin{equation}\label{e:convex-mixture}
 h_{B^\flat,B^\sharp}\left(\int \rho_t\,d\nu(t)\right)
 \ge \int h_{B^\flat,B^\sharp}(\rho_t)\,d\nu(t).
\end{equation}
\end{lemma}

\begin{proof}
All infima below are taken over test functions in
$\mathcal F_{B^\flat,B^\sharp}(dx)$. By definition,
\begin{align*}
 &h_{B^\flat,B^\sharp}\bigl((1-\lambda)\rho_1+\lambda\rho_2\bigr)\\
 &=\inf_f\left\{\log\int f\,dx
   -\int\log f(x)\bigl((1-\lambda)\rho_1(x)+\lambda\rho_2(x)\bigr)\,dx\right\}\\
 &=\inf_f\Bigg\{
   (1-\lambda)\left(\log\int f\,dx-\int\log f(x)\rho_1(x)\,dx\right)\\
 &\hspace{5em}+\lambda\left(\log\int f\,dx-\int\log f(x)\rho_2(x)\,dx\right)
   \Bigg\}\\
 &\ge (1-\lambda)\inf_f\left\{\log\int f\,dx-\int\log f(x)\rho_1(x)\,dx\right\}\\
 &\quad+\lambda\inf_{\tilde f}\left\{\log\int\tilde f\,dx
                   -\int\log\tilde f(x)\rho_2(x)\,dx\right\}\\
 &=(1-\lambda)h_{B^\flat,B^\sharp}(\rho_1)
   +\lambda h_{B^\flat,B^\sharp}(\rho_2).
\end{align*}
For a general mixture, the same argument gives
\begin{align}
 &h_{B^\flat,B^\sharp}\left(\int\rho_t\,d\nu(t)\right)\nonumber\\
 &=\inf_f\left\{\log\int f\,dx
   -\int\log f(x)\left(\int\rho_t(x)\,d\nu(t)\right)dx\right\}\nonumber\\
 &=\inf_f\int\left\{\log\int f\,dx
   -\int\log f(x)\rho_t(x)\,dx\right\}d\nu(t)\nonumber\\
 &\ge\int\inf_f\left\{\log\int f\,dx
   -\int\log f(x)\rho_t(x)\,dx\right\}d\nu(t)\\
 &=\int h_{B^\flat,B^\sharp}(\rho_t)\,d\nu(t).\nonumber
\end{align}
\end{proof}

\begin{proof}[Proof of Lemma~\ref{l:Conditioning_3_RV}]
The desired inequality reads
\begin{align}
 &\int h_{B^\flat,B^\sharp}(Z\mid X=x,Y=y)\,dP_{X,Y}(x,y)
 \nonumber\\
 &\qquad\le\int h_{B^\flat,B^\sharp}(Z\mid Y=y)\,dP_Y(y).
\end{align}
Conditioning first on $Y$, we write the left-hand side as
\[
 \int\left(\int h_{B^\flat,B^\sharp}(Z\mid X=x,Y=y)\,
                 dP_{X\mid Y}(x\mid y)\right)dP_Y(y).
\]
For $P_Y$-almost every $y$, the law of $Z$ given $Y=y$ is the
mixture of the laws of $Z$ given $X=x,Y=y$ with mixing law
$P_{X\mid Y}(\cdot\mid y)$. Thus \eqref{e:convex-mixture} gives
\[
 \int h_{B^\flat,B^\sharp}(Z\mid X=x,Y=y)\,dP_{X\mid Y}(x\mid y)
 \le h_{B^\flat,B^\sharp}(Z\mid Y=y).
\]
Averaging over $Y$ proves the claim.

To see the mixture identity, take Borel sets $A,B,C$ in the respective
spaces of $X,Y,Z$. By the defining property of conditional expectation,
\begin{align*}
 &\mathbb P(X\in A,Y\in B,Z\in C)\\
 &=\mathbb E[\mathbf 1_A(X)\mathbf 1_B(Y)\mathbb P(Z\in C\mid X,Y)]\\
 &=\int_B\int_A \mathbb P(Z\in C\mid X=x,Y=y)\,
                      dP_{X\mid Y}(x\mid y)\,dP_Y(y).
\end{align*}
Taking $A$ to be the whole space gives, for every $B,C$,
\begin{align*}
 &\int_B\int \mathbb P(Z\in C\mid X=x,Y=y)\,dP_{X\mid Y}(x\mid y)\,dP_Y(y)\\
 &=\mathbb P(Y\in B,Z\in C)
 =\int_B\mathbb P(Z\in C\mid Y=y)\,dP_Y(y),
\end{align*}
as required.
\end{proof}

We will need the following comparison between conditioning before and
after applying a linear map.

\begin{lemma}\label{Exchange_Ent}
Let $L:E\to V$ map $E$ onto a subspace $V\subset E$, let
$0\le B^\flat\le B^\sharp$, and let $X_1,X_2$ be random vectors in $E$.
Then
\[
 h_{B^\flat,B^\sharp}(LX_1\mid LX_2)
 \ge h_{B^\flat,B^\sharp}(LX_1\mid X_2).
\]
\end{lemma}

\begin{proof}
Set $Z=LX_1$ and $W=(X_2,LX_2)$. Recall that
\begin{equation}\label{e:Density-RCP}
 \mathbb E[\varphi(Z)\mid W](\omega)
 =\int\varphi(z)\,dP_{Z\mid W}(z\mid W(\omega)).
\end{equation}
Since $LX_2$ is a function of $X_2$,
\[
 \mathbb E[\varphi(LX_1)\mid X_2,LX_2]
 =\mathbb E[\varphi(LX_1)\mid X_2].
\]
Thus the two conditional laws agree almost surely. In particular,
$P_{X_2,LX_2}$ is concentrated on $y_2=Lx_2$, and
\begin{align*}
 &h_{B^\flat,B^\sharp}(LX_1\mid X_2,LX_2)\\
 &=\int_{E\times V}h_{B^\flat,B^\sharp}(LX_1\mid X_2=x_2,LX_2=y_2)
                      \,dP_{X_2,LX_2}(x_2,y_2)\\
 &=\int_E h_{B^\flat,B^\sharp}(LX_1\mid X_2=x_2)\,dP_{X_2}(x_2)
 =h_{B^\flat,B^\sharp}(LX_1\mid X_2).
\end{align*}
The conclusion follows from Lemma~\ref{l:Conditioning_3_RV}.
\end{proof}

Finally, we establish a quantitative $W_2$ continuity estimate for
the regularized relative and differential entropies.

\begin{lemma}\label{l:W2_RegRelEnt}
Let $0\le B^\flat\le B^\sharp<\infty$ and
$\Gamma\in\mathrm{Sym}_{\ge0}(n)$. For any centered random vectors
$Y,Z$ in $\R^n$ with finite second moments, we have
\[
\begin{aligned}
 &\left|D_{B^\flat,B^\sharp}(Y\|G_\Gamma)
       -D_{B^\flat,B^\sharp}(Z\|G_\Gamma)\right|\\
 &\qquad\le \frac{\|B^\sharp\|_{\rm op}}{2}
 \left((\mathbb E|Y|^2)^{1/2}+(\mathbb E|Z|^2)^{1/2}\right)W_2(Y,Z).
\end{aligned}
\]
\end{lemma}

\begin{proof}
We first remark a general fact that 
$$
\left| \sup_f \Phi(f) - \sup_f \Psi(f)  \right| \le \sup_f \left| \Phi(f) - \Psi(f) \right|, 
$$
for any functionals $\Phi,\Psi$. Thus, 
\begin{align*}
&\left|D_{B^\flat,B^\sharp}(Y\|G_\Gamma)
       -D_{B^\flat,B^\sharp}(Z\|G_\Gamma)\right|\\
&\le 
\sup_{f \in \mathcal{F}_{B^\flat,B^\sharp}} 
\left| \mathbb{E}[\log f(Y)] - \mathbb{E}[\log\, f(Z)] \right|.        
\end{align*}
Take any test function $f$. 
Since $f/g_{B^\sharp}$ is log-convex on $\R^n$, $f$ is positive
everywhere. The two curvature bounds give
\[
 -B^\sharp\le\nabla^2\log f\le-B^\flat\le0. 
\]
Thus, $\log f$ has a
$\|B^\sharp\|_{\rm op}$-Lipschitz gradient and hence grows at most
quadratically in absolute value. Thus, $\sup_{f \in \mathcal{F}_{B^\flat,B^\sharp}} 
\left| \mathbb{E}[\log f(Y)] - \mathbb{E}[\log\, f(Z)] \right|$ is finite. 


For any coupling of $Y$ and $Z$, centering gives
$\mathbb E\langle\nabla\log f(0),Y-Z\rangle=0$. Integrating along the
segment from $Z$ to $Y$, we obtain
\begin{align*}
 &\left|\mathbb E[\log f(Y)]-\mathbb E[\log f(Z)]\right|\\
 &\quad\le \int_0^1\mathbb E\left[
 \left|\nabla\log f((1-t)Z+tY)-\nabla\log f(0)\right|\,|Y-Z|\right]dt\\
 &\quad\le\frac{\|B^\sharp\|_{\rm op}}2
       \mathbb E\left[(|Y|+|Z|)|Y-Z|\right].
\end{align*}
Applying the Cauchy--Schwarz inequality and the triangle inequality
in $L^2$, then taking the infimum over all couplings, gives the
stated bound uniformly in $f$. 
\end{proof}

\subsection{Computing regularized relative entropy for Gaussian inputs}

\hfill \\

For the following symmetric matrix form of von Neumann's trace
inequality, see Theobald~\cite{Theobald}.

\begin{theorem} \label{t:Von_Neu_Trace}
    Let $A,B \in \mathrm{Sym}_{\ge 0}(n).$ Write the eigenvalues of $A$ (resp. of $B$) listed in a decreasing order, $a_1 \ge \cdots \ge a_n \ge 0$ (resp. $b_1 \ge \cdots \ge b_n \ge 0)$. Then, $$\sum_{i=1}^n a_ib_{n+1-i} \le \mathrm{Tr}(AB) \le \sum_{i=1}^n a_ib_i.$$ 
\end{theorem}

For a centered Gaussian random vector $G_\Lambda$,
$\mathbb E\langle A G_\Lambda,G_\Lambda\rangle=\mathrm{Tr}(A\Lambda)$.
The trace inequality reduces the evaluation of
$D_{0,\infty}(G_\Lambda\|G)$ to a one-dimensional minimization for
each eigenvalue of $\Lambda$.

\begin{lemma}
    Let $\Lambda \in \mathrm{Sym}_{> 0}(n), c>0.$ Set $$\Phi_{\Lambda,c}(A)=\mathrm{Tr}(A\Lambda)-\log \det(A+c\mathrm{Id}_n) \quad \forall A \in \mathrm{Sym}_{\ge 0}(n).$$ Let $0 \le \lambda_1 \le \cdots \le \lambda_n$ the eigenvalues of $\Lambda$ listed in an increasing order and define $i_0=i_0(\Lambda) \in \{0,\cdots,n\}$ such that $$0 \le \lambda_1 \le \cdots \le \lambda_{i_0} \le \frac1c <\lambda_{i_0+1} \le \cdots \le \lambda_n.$$ Then, $$\inf_{A \in \mathrm{Sym}_{\ge 0}(n)}\Phi_{\Lambda,c}(A)=\sum_{i=1}^{i_0}\Bigl[ 1-\lambda_i c+\log \lambda_i \Bigl]-(n-i_0)\log c.$$
\end{lemma}

\begin{remark}
    This also makes sense when $c=0.$ Indeed, in this case, $i_0=n$ and so, with the convention $0 \times \infty=0$, $$\inf_{A \in \mathrm{Sym}_{\ge 0}(n)}\Phi_{\Lambda,0}(A)=\sum_{i=1}^n (1+\log \lambda_i)=n+\log \det \Lambda.$$
\end{remark}

\begin{proof}
    Since $A \in \mathrm{Sym}_{\ge 0}(n)$, one has that $$\begin{array}{lll}
    \displaystyle \inf_{A \in \mathrm{Sym}_{\ge 0}(n)}\Phi_{\Lambda,c}(A) \\
    \displaystyle = \inf_{a_1 \ge \cdots \ge a_n \ge 0} \inf_{U \in O(n)} \mathrm{Tr}(U^T \mathrm{diag}(a_1,\cdots,a_n)U \Lambda) \\
    \qquad -\log \det(U^T \mathrm{diag}(a_1,\cdots,a_n)U+c\mathrm{Id}_n) \\ 
    \displaystyle = \inf_{a_1 \ge \cdots \ge a_n \ge 0} \Biggl[\inf_{U \in O(n)} \mathrm{Tr}(\mathrm{diag}(a_1,\cdots,a_n)U\Lambda U^T) \Biggl] \\
    \qquad -\log \det(\mathrm{diag}(a_1,\cdots,a_n)+c\mathrm{Id}_n) ) \\ \\
    \displaystyle = \inf_{a_1 \ge \cdots \ge a_n \ge 0} \sum_{i=1}^n \Bigl( a_i \lambda_i - \log(a_i+c) \Bigl) 
    \end{array}$$ where we used Theorem \ref{t:Von_Neu_Trace} since $U\Lambda U^T$ has eigenvalues listed in increasing order $0 \le \lambda_1 \le \cdots \le \lambda_n$ which implies that $$\mathrm{Tr}\Bigl(\mathrm{diag}(a_1,\cdots,a_n) U\Lambda U^T \Bigl) \ge \sum_{i=1}^n a_i \lambda_i$$ with equality for $U_{\mathrm{spec}} \in O(n)$ such that $U_{\mathrm{spec}} \Lambda U_{\mathrm{spec}}^T=\mathrm{diag}(\lambda_1,\cdots,\lambda_n).$
    
Now, let us study the function $f(a)=\lambda a-\log(a+c)$ for $a \ge 0.$ Then, computing its first and second derivatives, it is easily seen to be convex with only critical point $$a_*=\frac1\lambda-c.$$ Hence, 
\begin{align*}
    \min_{a \ge 0}\bigl(\lambda a-\log(a+c) \bigl)
    &=
    \begin{cases}
    \lambda a_* -\log(a_*+c) & \text{ if } 0 \le \lambda<\frac1c \\
    -\log c & \text{ if } \lambda >\frac1c 
\end{cases}
\\
&=\begin{cases}
   1-\lambda c+\log \lambda & \text{ if } 0 \le \lambda<\frac1c \\
   -\log c & \text{ if } \lambda>\frac1c 
\end{cases}.
\end{align*}

As $\lambda_n \ge \cdots \ge \lambda_{i_0+1}>\frac1c$, we will take $a_{i_0+1}=\cdots=a_n=0$ and so $$\begin{array}{lll}
\displaystyle \inf_{A \in \mathrm{Sym}_{\ge 0}(n)}\Phi_{\Lambda,c}(A) &=& \displaystyle \inf_{a_1 \ge \cdots \ge a_{i_0} \ge 0} \sum_{i=1}^{i_0}\Bigl( a_i\lambda_i-\log(a_i+c) \Bigl)-(n-i_0)\log c \\
&=& \displaystyle \sum_{i=1}^{i_0}\Bigl[1-\lambda_i c+\log \lambda_i \Bigl]-(n-i_0)\log c
\end{array}$$ by taking $a_i=\frac1{\lambda_i}-c \ge 0$ for any $1 \le i \le i_0$. Moreover, note that $\lambda_1 \le \cdots \le \lambda_{i_0} \le c$ ensures that $a_1 \ge \cdots \ge a_{i_0} \ge 0.$
\end{proof}


\begin{corollary}
Let $G_\Lambda$ be a centered Gaussian random vector in $\R^n$ with
covariance $\Lambda\in\mathrm{Sym}_{>0}(n)$. Write
\[
 \Lambda=\sum_{i=1}^n\lambda_i u_i\otimes u_i,\qquad
 0<\lambda_1\le\cdots\le\lambda_n,
\]
where $u_1,\ldots,u_n$ form an orthonormal eigenbasis. Let $i_0$ be
the number of eigenvalues at most $1$ and set
\[
 \widehat\Lambda
 =\sum_{i=1}^{i_0}\lambda_i u_i\otimes u_i+
   \sum_{i=i_0+1}^n u_i\otimes u_i.
\]
For a standard Gaussian random vector $G$ in $\R^n$, we have
\[
 -2D_{0,\infty}(G_\Lambda\|G)
 =\inf_{A\in\mathrm{Sym}_{\ge0}(n)}\Phi_{\Lambda,1}(A)
 =-2D(G_{\widehat\Lambda}\|G).
\]
\end{corollary}

\begin{proof}
By \eqref{ClosedForm3},
\[
 -2D_{0,\infty}(G_\Lambda\|G)
 =\inf_{A\in\mathrm{Sym}_{\ge0}(n)}
 \bigl(\mathrm{Tr}(A\Lambda)-\log\det(A+\mathrm{Id}_n)\bigr),
\]
which proves the first equality. For the second, the preceding lemma gives
\[
\begin{aligned}
 \inf_{A\in\mathrm{Sym}_{\ge0}(n)}\Phi_{\Lambda,1}(A)
 &=\sum_{i=1}^{i_0}(1-\lambda_i+\log\lambda_i)\\
 &=\log\det\widehat\Lambda+n-\mathrm{Tr}(\widehat\Lambda)\\
 &=-2D(G_{\widehat\Lambda}\|G).
\end{aligned}
\]
\end{proof}

\begin{remark}
Let $G_\Sigma$ and $G_\Gamma$ be centered Gaussian random vectors
with $\Sigma,\Gamma\in\mathrm{Sym}_{>0}(n)$. By \eqref{ClosedForm3},
\[
 D_{0,\infty}(G_\Sigma\|G_\Gamma)
 =\sup_{A\in\mathrm{Sym}_{>0}(n)}
 \left(\tfrac12\log\det(A\Gamma+\mathrm{Id}_n)
       -\tfrac12\mathrm{Tr}(A\Sigma)\right).
\]
The right-hand side still makes sense formally if either or both
Gaussian random vectors are degenerate.

Set $\Lambda=\Gamma^{-1/2}\Sigma\Gamma^{-1/2}$, the covariance of
$\Gamma^{-1/2}G_\Sigma$. With $\widehat\Lambda$ as in the preceding
corollary, we have
\begin{equation}
\begin{aligned}
 D_{0,\infty}(G_\Sigma\|G_\Gamma)
 &=D(G_{\widehat\Lambda}\|G)\\
 &=D(G_{\Gamma^{1/2}\widehat\Lambda\Gamma^{1/2}}\|G_\Gamma).
\end{aligned}
\end{equation}
Indeed, changing variables in the supremum gives
\[
\begin{aligned}
 &D_{0,\infty}(G_\Sigma\|G_\Gamma)\\
 &\quad=\sup_{A\in\mathrm{Sym}_{>0}(n)}
 \left(\tfrac12\log\det(\Gamma^{1/2}A\Gamma^{1/2}+\mathrm{Id}_n)
       -\tfrac12\mathrm{Tr}(A\Sigma)\right)\\
 &\quad=\sup_{A\in\mathrm{Sym}_{>0}(n)}
 \left(\tfrac12\log\det(A+\mathrm{Id}_n)
       -\tfrac12\mathrm{Tr}(\Gamma^{-1/2}A\Gamma^{-1/2}\Sigma)\right)\\
 &\quad=D_{0,\infty}(G_{\Gamma^{-1/2}\Sigma\Gamma^{-1/2}}\|G).
\end{aligned}
\]
Now apply the preceding corollary and use invariance of relative
entropy under the invertible map $\Gamma^{1/2}$. In particular,
\begin{equation}\label{e:FiltRelaEnt3}
 -2D_{0,\infty}(G_\Sigma\|G_\Gamma)
 =\log\det\widehat\Lambda+n-\mathrm{Tr}(\widehat\Lambda).
\end{equation}
\end{remark}

To compute $D_{0,\infty}(G_\Sigma\|G_\Gamma)$ when $G_\Gamma$ is
degenerate, we need an expression that does not involve
$\Gamma^{-1/2}$. We use the operator $ {}^\vee$ introduced in Section~1.

\begin{definition}
    Let $A \in {\rm Sym}_{\ge 0}(n)$ be decomposed into eigenvectors as $$A = \sum_{j=1}^n a_j u_j \otimes u_j,$$ where $a_1\ge \ldots \ge a_n\ge0$.
    Let $j_0 \in \{0, 1, \ldots, n\}$ such that $a_1 \ge \ldots \ge a_{j_0} \ge 1 > a_{j_0+1} \ge \ldots \ge a_n$,
    $$
    {}^\vee A := \sum_{j=1}^{j_0} a_j u_j \otimes u_j + \sum_{j=j_0+1}^n u_j \otimes u_j.
    $$
   
\end{definition}

\begin{proposition}
Let $G_\Sigma$ and $G_\Gamma$ be centered Gaussian random vectors
with $\Sigma,\Gamma\in\mathrm{Sym}_{>0}(n)$, and let
$\Lambda=\Gamma^{-1/2}\Sigma\Gamma^{-1/2}$.
\begin{enumerate}
\item The covariance $\widehat\Lambda$ has the representation
\begin{equation}\label{e:Key17Nov}
 \widehat\Lambda
 =\bigl({}^\vee[\Lambda^{-1}]\bigr)^{-1}
 =\bigl({}^\vee[\Gamma^{1/2}\Sigma^{-1}\Gamma^{1/2}]\bigr)^{-1}.
\end{equation}
\item Consequently,
\begin{equation}\label{e:FiltRelaEnt4}
\begin{aligned}
 -2D_{0,\infty}(G_\Sigma\|G_\Gamma)
 &=\log\det\!\left(\bigl({}^\vee[\Gamma^{1/2}\Sigma^{-1}
                    \Gamma^{1/2}]\bigr)^{-1}\right)+n\\
 &\quad-\mathrm{Tr}\!\left(\bigl({}^\vee[\Gamma^{1/2}\Sigma^{-1}
                    \Gamma^{1/2}]\bigr)^{-1}\right).
\end{aligned}
\end{equation}
This formula remains valid for $G_\Gamma$ with
$\Gamma\in\mathrm{Sym}_{\ge0}(n)$.
\end{enumerate}
\end{proposition}

\begin{proof}
    We write $$\Lambda = \sum_{i=1}^n \lambda_i u_i \otimes u_i$$ where $0\le \lambda_1\le \ldots \le \lambda_{i_0} \le 1 < \lambda_{i_0+1} \le \ldots \le \lambda_n$ are its eigenvalues listed in increasing order.
    
    Hence, $$\Lambda^{-1} = \sum_{i=1}^n \lambda_i^{-1} u_i \otimes u_i$$ with $\lambda_1^{-1}\ge \ldots \ge \lambda_{i_0}^{-1} \ge 1 > \lambda_{i_0+1}^{-1}\ge \ldots \ge \lambda_n^{-1}$. 
    This implies that
    $$
    {}^\vee (\Lambda^{-1})
    = \sum_{i=1}^{i_0} \lambda_i^{-1} u_i \otimes u_i + \sum_{i=i_0+1}^n u_i \otimes u_i
    $$
    Therefore,
    $$
    \big({}^\vee [\Lambda^{-1}]\big)^{-1}
    = \sum_{i=1}^{i_0} \lambda_i u_i \otimes u_i + \sum_{i=i_0+1}^n u_i \otimes u_i 
    = 
    \widehat{\Lambda}
    $$
Consequently, \eqref{e:Key17Nov} is proven and \eqref{e:FiltRelaEnt4} follows by substituting \eqref{e:Key17Nov} into \eqref{e:FiltRelaEnt3}.
\end{proof}

\subsection{Equivalent representation of the regularized entropy} 

Let $\mathcal P_2(\mathbb R^n)$ denote the set of Borel probability measures on $\mathbb R^n$ with finite second moments.

\begin{definition}
    For $\nu,\mu \in \mathcal P_2(\R^n)$, $$\nu \preceq_{cx} \mu \iff \int \varphi \, d\nu \le \int \varphi \, d\mu,$$ for every convex function $\varphi: \R^n \rightarrow \R$, with at most quadratic growth. 
\end{definition}

\begin{remark}
    It is well-known that every finite convex function on $\mathbb{R}^n$ can be approximated pointwise from below by an increasing sequence of finite maxima of affine functions. In particular, subtracting a common affine minorant and applying the monotone convergence theorem, it suffices to test the convex order on finite maxima of affine functions. 
\end{remark}

\begin{theorem} \label{t:Cvx_Order_Reg_Entropy}
    Let $\rho$ be any Borel probability measure on $\mathbb{R}^n$ and $\mu \in \mathcal P_2(\mathbb{R}^n).$ Then, $$\begin{array}{lll}
    D_{\rm LC}(\mu \, \|\, \rho) 
    &=& \min_{\nu \preceq_{cx}
\mu} D(\nu \, \|\, \rho).
\end{array}$$ The minimizer is unique whenever the regularized entropy is finite. 
\end{theorem}

\begin{proof}
    We first justify the minimax identity using finite convex functions of at most quadratic growth. For this purpose, set for $k \ge 1$, $$\mathcal C_k=\{ \varphi: \R^n \rightarrow \R \text{ convex } : |\varphi(x)| \le k(1+|x|^2) \quad \forall x \},\quad \mathcal C=\bigcup_{k \ge 1} \mathcal C_k.$$ Let $\mathcal D=\{ \nu \in \mathcal P_2(\mathbb{R}^n): D(\nu \, \|\, \rho)<+\infty\}.$ This convex set is non-empty since we may for example condition $\rho$ on a bounded ball of positive measure. For each $\varphi \in \mathcal C$, the Gibbs variational formula (see \cite[Section~2.1]{Gozlan}) yields \begin{equation} \label{e:Gibbs_for_Regularized} \inf_{\nu \in \mathcal D}\Big(D(\nu\, \|\, \rho)+\int \varphi \, d\nu-\int \varphi \, d\mu \Big)=-\int \varphi \, d\mu-\log \int e^{-\varphi}\, d\rho.\end{equation} To justify the restriction to $\mathcal D$, consider, for $R>0$ sufficiently large, $$d\nu_R=\frac{\mathbf 1_{B_R}e^{-\varphi}}{\int_{B_R}e^{-\varphi}\, d\rho}d\rho.$$ Since $\varphi$ is continuous and hence bounded on compact sets, $\nu_R \in \mathcal D.$ Moreover, $$D(\nu_R\, \|\, \rho)+\int \varphi \, d\nu_R=-\log \int_{B_R}e^{-\varphi}\, d\rho.$$ Letting $R \rightarrow +\infty$ gives the claimed identity, including the case $\int e^{-\varphi}\, d\rho=+\infty.$
    For fixed $\nu \in \mathcal D$, \begin{equation} \label{e:Char_Cvx_Order} \sup_{\varphi \in \mathcal C} \Big(\int \varphi \, d\nu-\int \varphi \, d\mu \Big)=\begin{cases}
        0 & \text{ if } \nu \preceq_{cx} \mu \\
        +\infty & \text{otherwise,}
    \end{cases}\end{equation} by definition of convex order.
    \hfill \\
    We now want to interchange the infimum and the supremum in \eqref{e:Gibbs_for_Regularized}. On the one hand, let us equip $\mathcal C_k$ with the topology of locally uniform convergence. It is convex and compact by Arzel\`a-Ascoli and a diagonal argument. 
    Indeed, for every $\varphi \in \mathcal C_k, x \in B_R$ and $0 \ne p \in \partial \varphi(x)$, the subgradient inequality gives $$|p| \le \varphi\Big(x+\frac{p}{|p|}\Big)-\varphi(x) \le 2k(1+(R+1)^2),$$ so that $$\sup_{\varphi \in \mathcal C_k}\sup_{x \in B_R}\sup_{p \in \partial \varphi(x)}|p| \le 2k(1+(R+1)^2).$$  Consequently, $\mathcal C_k$ is uniformly Lipschitz on $B_R$, which proves equicontinuity.  As the family is also uniformly bounded on every $\overline B_R$, a standard diagonal extraction over $R \in \mathbb{N}$ yields a locally uniformly convergent subsequence of every sequence in $\mathcal C_k$. Finally, convexity and growth conditions clearly pass to the limit, which implies closedness. For fixed $\nu \in \mathcal D$, $\varphi \mapsto D(\nu \, \|\, \rho)+\int \varphi \, d\nu-\int \varphi \, d\mu$ is affine and continuous on $\mathcal C_k$ by dominated convergence.
    
\smallskip
    On the other hand, equip $\mathcal D$ with the topology induced by integration against continuous functions of at most quadratic growth on the space of signed measures with finite absolute second moment. Then, $\nu \mapsto D(\nu \, \|\, \rho)+\int \varphi \, d\nu-\int \varphi \, d\mu$ is convex and lower semi-continuous by weak lower semi-continuity of relative entropy~\cite[Lemma~1.4.3]{DE1997}. By Sion's minimax theorem~\cite[Corollary~3.3]{S1958}, $$a_k:=\sup_{\varphi \in \mathcal C_k}\inf_{\nu\in \mathcal D}\Big( D(\nu \, \|\, \rho)+\int \varphi \, d\nu-\int \varphi \, d\mu\Big)=\inf_{\nu \in \mathcal D}\sup_{\varphi \in \mathcal C_k}\Big(D(\nu \, \|\, \rho)+\int \varphi \, d\nu-\int \varphi \, d\mu\Big).$$ Hence, $(a_k)_{k \ge 1}$ is an increasing sequence such that $0 \le a_k<+\infty$ and write $a:=\lim_{k \rightarrow +\infty}a_k.$ Clearly, $$a \le \inf_{\nu \in \mathcal D}\sup_{\varphi \in \mathcal C}\Big(D(\nu \, \|\, \rho)+\int \varphi \, d\nu-\int \varphi \, d\mu\Big).$$ For the reverse inequality, we may assume $a<+\infty.$ Choose $\nu_k \in \mathcal D$ with $$D(\nu_k \, \|\, \rho)+\sup_{\varphi \in \mathcal C_k}\Big(\int \varphi \, d\nu_k-\int \varphi \, d\mu\Big) \le a_k+\frac1k.$$ Considering $\varphi=0$ and $\varphi=k|\cdot|^2$, respectively, yields $$D(\nu_k \, \|\, \rho) \le a+\frac1k, \quad \int |x|^2\, d\nu_k \le \int |x|^2 \, d\mu+\frac{a+\frac1k}{k}.$$ Thus, a subsequence converges weakly to some $\nu \in \mathcal P_2(\mathbb{R}^n)$ and its first moments are uniformly integrable. For any finite maximum $\psi$ of affine functions and any $t>0$, $t \psi \in \mathcal C_k$ for $k$ large enough. Passing to the limit along this subsequence yields $$t\Big(\int \psi \, d\nu-\int \psi \, d\mu\Big) \le a.$$ Letting $t \rightarrow +\infty$ proves that $\nu \preceq_{cx}\mu.$ Lower semi-continuity shows that $$D(\nu\, \|\, \rho) \le a.$$ Consequently, this proves both the exchange and attainment. 
    \hfill \\
    Combining \eqref{e:Gibbs_for_Regularized} and \eqref{e:Char_Cvx_Order} and recalling that every finite convex function on $\mathbb{R}^n$ is continuous, we obtain $$\begin{array}{lll}
    \displaystyle \min_{\nu \preceq_{cx}\mu}D(\nu \, \|\, \rho) &=& \displaystyle \sup_{\varphi \in \mathcal C}\Big\{-\int \varphi \, d\mu-\log \int e^{-\varphi}\, d\rho \Big\} \\
    &\le& \displaystyle \sup_{\substack{f>0 \text{ continuous, log-concave on } \R^n, \\ 0<\int f\, d\rho<+\infty }}\Big\{ \int \log f \, d\mu-\log \int f\, d\rho\Big\} \\
    &\le& D_{\rm LC}(\mu \, \|\, \rho).
    \end{array}$$ If $a=+\infty$, every feasible law has infinite entropy and $\mu$ itself can be considered. 
    
    \hfill \\
    Conversely, let $\nu \preceq_{cx}\mu$ and let $f$ be an admissible log-concave function.  Since $\log f$ admits an affine upper bound, we may assume without loss of generality that $\log f \in L^1(\mu)$, the desired inequality being trivial otherwise. By Strassen's theorem~\cite{S1965}, a classical theorem giving an equivalent characterization of convex domination, there exist $X \sim \mu$ and $Y \sim \nu$ such that $\mathbb E[X\mid Y]=Y.$ Hence, by conditional Jensen's inequality applied to the proper convex function $-\log f$ and Gibbs variational formula (\cite[Section~2.1]{Gozlan}), we have $$\begin{array}{lll}
    \displaystyle \int \log f\, d\mu=\mathbb{E}[\log f(X)] &\le& \displaystyle  \mathbb{E}\big[\log f(\mathbb E[X\mid Y])\big]=\int \log f\, d\nu \\
    &\le& \displaystyle D(\nu \, \|\, \rho)+\log \int f\, d\rho.
    \end{array}$$ Taking the supremum over $f$, followed by the infimum over $\nu \preceq_{cx}\mu$ yields $$D_{\rm LC}(\mu\, \|\, \rho) \le \inf_{\nu \preceq_{cx} \mu}D(\nu \, \|\, \rho).$$ Strict convexity of entropy on its finite domain and convexity of the convex-order constraint gives uniqueness in the finite case. This concludes the proof. 
\end{proof}

\begin{numberedremark}\label{rk:LSC_Regularized_Entropy}
    From the previous theorem, the functional $D_{\rm LC}(\cdot \, \|\, \rho)$ is decreasing in convex order. In addition, it is lower semi-continuous with respect to the quadratic Wasserstein distance $W_2$ by the supremum formula proved above over $\mathcal C.$ Indeed, convergence in Wasserstein distance implies convergence of integrals of continuous functions of at most quadratic growth. 
\end{numberedremark}

We will denote the minimizer $P_{\rho}\mu$, \textit{i.e.} $$D_{\rm LC}(\mu \, \|\, \rho)=D(P_{\rho}\mu \, \|\, \rho).$$ In fact, let us prove in the case where $\rho$ is Gaussian, that $P_{\rho}\mu$ admits additional log-concavity properties. 

\begin{proposition} \label{p:Log_Concavity_Cvx_Order}
    Let $\Sigma \in \mathrm{Sym}_{>0}(n)$ and let $\mu \in \mathcal P_2(\R^n)$ satisfy $D_{\rm LC}(\mu \, \|\, \gamma_\Sigma)<+\infty.$ Then, the unique minimizer $P_{\gamma_\Sigma}\mu$ is more log-concave than $g_{\Sigma^{-1}}$ and has the same barycenter as $\mu.$ 
\end{proposition}

\begin{proof}
    The barycenters agree since $P_{\gamma_\Sigma} \mu \preceq_{cx} \mu.$ By the previous theorem, we may choose strictly positive continuous log-concave functions $h_k$, normalized by $\int h_k\, d\gamma_\Sigma=1$, such that $$\int \log h_k \, d\mu \rightarrow_{k \rightarrow +\infty} D_{\rm LC}(\mu \, \|\, {\gamma_\Sigma})=D(P_{\gamma_\Sigma} \mu\, \|\, {\gamma_\Sigma}).$$ We may assume that $-\log h_k \in \mathcal C$ by the proof of Theorem~\ref{t:Cvx_Order_Reg_Entropy}. Hence, $$\begin{array}{lll}
    0 &\le& \displaystyle  D(P_{\gamma_\Sigma} \mu \, \|\, h_k {\gamma_\Sigma})=D(P_{\gamma_\Sigma} \mu\, \|\, {\gamma_\Sigma})-\int \log h_k \, dP_{\gamma_\Sigma} \mu \\
    &\le& \displaystyle D(P_{\gamma_\Sigma} \mu\, \|\, {\gamma_\Sigma})-\int \log h_k \, d\mu \rightarrow_{k \rightarrow +\infty}0.
    \end{array}$$ By Pinsker's inequality~\cite{Pinsker}, $h_k \rightarrow d(P_{\gamma_\Sigma}\mu)/d{\gamma_\Sigma}$ in $L^1(\gamma_\Sigma).$ Passing to an almost everywhere convergent subsequence, we set $h=\liminf_{k \rightarrow +\infty}h_k$. The log-concavity inequality passes to the lower limit and note that if $h(x)=+\infty$ for some $x \in \mathbb{R}^n$, then $h=+\infty$ on the set $$\frac{x+\{h>0\}}{2},$$ which has positive Gaussian measure. This would however contradict the fact that $$h=\frac{d(P_{\gamma_\Sigma}\mu)}{d\gamma_\Sigma} \quad \gamma_\Sigma \text{-a.e.} \Longrightarrow \int h\, d\gamma_\Sigma=1.$$  
\end{proof}

This allows to remove the log-concavity assumptions and strengthen the inequalities obtained replacing input entropies by their regularized versions. We illustrate this phenomenon in the context of the entropic Gaussian correlation, to compare our results to that of Courtade~\cite[Theorem~1]{Courtade_GCI}, and of the entropic Gaussian conjugate Milman--Pajor inequality. 

\hfill \\
For this purpose, we first show how one may lift couplings through convex order. 

\begin{lemma}\label{l:Lifting_Cvx_Order}
    Let $\nu_i, \mu_i \in \mathcal P_2(\mathbb{R}^{n_i})$ satisfy $$\nu_i \preceq_{cx}\mu_i, \quad i=1,\cdots,I.$$ Then, for every coupling $\pi \in \Pi(\nu_1,\cdots,\nu_I)$, there exists a coupling $$\tilde \pi \in \Pi(\mu_1,\cdots,\mu_I)$$ such that $$\pi \preceq_{cx} \tilde \pi.$$ More precisely, we may construct $Y \sim \pi$ and $X \sim \tilde \pi$ on a common probability space such that $\mathbb E[X\mid Y]=Y$ and $(X_i)_{1 \le i \le I}$ are conditionally independent given $Y.$ In particular, $$P_{LY} \preceq_{cx} P_{LX} \quad \forall L \text{ linear map on } \bigoplus_{i=1}^I \mathbb{R}^{n_i},$$ and $$\mathbb{E}(X_i \otimes X_k)=\mathbb{E}(Y_i \otimes Y_k) \quad \forall i \ne k.$$ Finally, if $\pi=\otimes_i \nu_i$, one may take $\tilde \pi=\otimes_i \mu_i.$ 
\end{lemma}

\begin{proof}
    Since $\nu_i \preceq_{cx}\mu_i$, Strassen's theorem guarantees the existence of a martingale coupling $$\pi_i \in \Pi(\nu_i,\mu_i).$$ In other words, there exist random vectors $(\tilde Y_i,\tilde X_i)$ such that $$\tilde Y_i \sim \nu_i, \quad \tilde X_i \sim \mu_i, \quad \mathbb E[\tilde X_i\mid \tilde Y_i]=\tilde Y_i.$$ By the disintegration theorem, we may write $$\pi_i(dy_i,dx_i)=\nu_i(dy_i)K_i(y_i,dx_i),$$ where $K_i(y_i,\cdot)$ is the conditional distribution of $\tilde X_i$ given $\tilde Y_i=y_i.$ Thus, for every Borel set $A \subset \mathbb{R}^{n_i}$, $$\int K_i(y_i,A)\, d\nu_i(y_i)=\mu_i(A), \quad \int x_iK_i(y_i,dx_i)=y_i,$$ for $\nu_i$-almost every $y_i.$ Define the joint law of $(Y,X)$ by $$\eta(dy,dx)=\pi(dy)\prod_{i=1}^I K_i(y_i,dx_i).$$ Since the $i$-th marginal of $\pi$ is $\nu_i$, $$\mathbb{E}_\eta(\varphi(Y_i,X_i))=\int_{(\mathbb{R}^{n_i})^2}\varphi \, d\pi_i \quad \forall \varphi: \R^{n_i} \times \R^{n_i} \rightarrow \R \text{ bounded measurable,}$$ and in particular, $X_i \sim \mu_i.$ Moreover, the conditional distribution of $X_i$ given $Y$ is $K_i(Y_i,\cdot)$ so that $\mathbb E[X_i\mid Y]=Y_i.$ By conditional Jensen applied to $$\mathbb E[LX\mid Y]=LY,$$ this proves the convex-order claim. For $i \ne k$, conditional independence gives that $$\mathbb E[X_i \otimes X_k\mid Y]=\mathbb E[X_i\mid Y]\otimes \mathbb E[X_k\mid Y]=Y_i \otimes Y_k,$$ and taking expectations proves the covariance claim. Finally, when $\pi$ is a product, $\eta$ factors into the product of the laws of $(Y_i,X_i)$, so that $(X_i)_{1 \le i \le I}$ are independent. 
\end{proof}

\medskip

\begin{corollary} \label{c:Cvx_Entropic_GCMPI}
    Any two centered probability measures $\mu_1, \mu_2 \in \mathcal P_2(\mathbb{R}^n)$ admit a coupling $(X_1,X_2)$ such that $$D_{\rm LC}((X_1,X_2)\, \|\, G_\Gamma)+D_{\rm LC}(X_1+X_2\, \|\, G) \le D_{\rm LC}(X_1\, \|\, G)+D_{\rm LC}(X_2\, \|\, G).$$  
\end{corollary}

\begin{proof}
    We may assume both terms on the right are finite. By Proposition~\ref{p:Log_Concavity_Cvx_Order}, $P_{\gamma}\nu_i$ are centered and have log-concave Lebesgue densities. By Theorem~\ref{t:ConsequencesGCMPI}, there exists a coupling $Y=(Y_1,Y_2)$ of $P_{\gamma}\mu_1, P_{\gamma}\mu_2$ with $$\begin{array}{lll}
    \displaystyle D_{\rm LC}((Y_1,Y_2)\, \|\, G_\Gamma)+D_{\rm LC}(Y_1+Y_2\, \|\, G) &\le& \displaystyle  D(P_{\gamma}\mu_1\, \|\, \gamma)+D(P_{\gamma}\mu_2 \, \|\, \gamma) \\ \\ 
    &=& \displaystyle D_{\rm LC}(\mu_1\, \|\, \gamma)+D_{\rm LC}(\mu_2\, \|\, \gamma),
    \end{array}$$ using in the second equality, the definition of $P_\gamma \mu.$ The optimum over couplings is attained, since couplings of fixed marginals are weakly compact and their second moments are all equal, which implies that $\Pi(P_{\gamma}\mu_1,P_{\gamma}\mu_2)$ is compact with respect to the Wasserstein distance $W_2.$ Both terms are lower semi-continuous by Remark~\ref{rk:LSC_Regularized_Entropy}.
    Since $P_{\gamma}\mu_i \preceq_{cx}\mu_i$, Lemma~\ref{l:Lifting_Cvx_Order} gives a coupling $X=(X_1,X_2)$ of $\mu_1,\mu_2$ such that $$P_{Y_1,Y_2} \preceq_{cx} P_{X_1,X_2}, \quad P_{Y_1+Y_2} \preceq_{cx} P_{X_1+X_2}.$$ In particular, using again Remark~\ref{rk:LSC_Regularized_Entropy} concludes the proof. 
\end{proof}

\begin{remark}
    We claim that for centered $\mu_1,\mu_2 \in \mathcal P_2(\mathbb{R}^n)$, \begin{equation} \label{e:Equiv_Courtade_GCI} \min_{\pi \in \Pi(\mu_1,\mu_2)}D_{\rm LC}(\pi\, \|\, \gamma_\Gamma)=\min_{\substack{\nu \preceq_{cx}\mu_1 \\ \nu \le_{cx}\mu_2}}D(\nu\, \|\, \gamma).\end{equation} Thanks to Theorem~\ref{t:Cvx_Order_Reg_Entropy}, $D_{\rm LC}(\pi \, \|\, \gamma_\Gamma)$ amounts to minimizing the ordinary entropy relative to $\gamma_\Gamma$ over laws below $\pi$ in convex order. For $D(\omega \, \|\, \gamma_\Gamma)$ to be finite, $\omega$ has to be supported on the diagonal and thus, has the form $$[x \mapsto (x,x)]_{\#}\nu.$$ In this case, $$D(\omega \, \|\, \gamma_\Gamma)=D(\nu\, \|\, \gamma),$$ and $[x \mapsto (x,x)]_{\#}\nu=\omega \preceq_{cx}\pi$ implies by projecting onto each coordinate that $\nu \preceq_{cx}\mu_1$ and $\nu \preceq_{cx} \mu_2,$ which proves $\ge$ of \eqref{e:Equiv_Courtade_GCI}. \hfill \\
    Suppose that $\nu \preceq_{cx}\mu_1$ and $\nu \preceq_{cx}\mu_2$. Applying Lemma~\ref{l:Lifting_Cvx_Order} yields $\pi \in \Pi(\mu_1,\mu_2)$ such that $$[x \mapsto (x,x)]_{\#}\nu \preceq_{cx}\pi.$$ Hence, $$D_{\rm LC}(\pi \, \|\, \gamma_\Gamma) \le D([x \mapsto (x,x)]_{\#}\nu \, \|\, \gamma_\Gamma)=D(\nu\, \|\, \gamma),$$ so that this proves the reverse inequality. 
    
    \medskip
    The minimum on the left of \eqref{e:Equiv_Courtade_GCI} exists by the compactness argument provided in the proof of the previous corollary. If finite, its optimizer yields a minimizing $\nu$ by the proof of the inequality $\ge.$ 
    
    \medskip
    Hence, Theorem~\ref{t:ConsequencesGCI} is equivalent to the fact that there exists $\nu \preceq_{cx}\mu_1, \mu_2$ with $$D(\nu\, \|\, \gamma) \le D(\mu_1\, \|\, \gamma)+D(\mu_2\, \|\, \gamma),$$ which is exactly Courtade's main theorem~\cite[Theorem~1]{Courtade_GCI} restricted to two measures with the standard Gaussian measure.

    \medskip
    If both $\mu_1, \mu_2$ are supported in $B_r(0)$, the centered ball of radius $r$, every coupling satisfies $$D_{\mathrm{LC}}(X_1+X_2\, \|\, G) \ge -\log \gamma(B_{2r})>0,$$ which immediately yields the following strict improvement through Corollary \ref{c:Cvx_Entropic_GCMPI}: there exists $\nu \preceq_{cx}\mu_1, \mu_2$ such that $$D(\nu\, \|\, \gamma) \le D(\mu_1\, \|\, \gamma)+D(\mu_2\, \|\, \gamma)+\log \gamma(B_{2r}).$$ 
\end{remark}

\section{Proofs of Theorems~\ref{t:MainEPIIndep} and~\ref{t:MainEPICoupling} for $p=0$}

In this section, we prove Theorems~\ref{t:MainEPIIndep}
and~\ref{t:MainEPICoupling} for $p=0$.
We first recall our notation. Let $E=\bigoplus_i E_i$, let
$L_j:E\to V_j$ be surjective linear maps, and let $\mathcal Q$ be
symmetric on $E$. Fix $\Sigma_i>0$ and $\Gamma_j\ge0$.
As in Section~1, $X=(X_1,\ldots,X_I)$ denotes the independent
coupling, and $\overline X\in\Pi(X_1,\ldots,X_I)$ denotes an
arbitrary coupling. We write
\[
 \overline\Omega\in\Pi^{(\mathcal G)}(\Omega_1,\ldots,\Omega_I)
 \quad\Longleftrightarrow\quad
 \overline\Omega>0\ \text{ and }\
 G_{\overline\Omega}\in\Pi(G_{\Omega_1},\ldots,G_{\Omega_I}).
\]

When $p=0$, our general entropy power inequalities reduce to
subadditivity inequalities for entropy~\cite{Carlen_Lieb_Loss,Carlen_Cordero,Courtade_Liu,Courtade_Wang,Liu_Courtade_Cuff_Verdu}.
Fix regularization parameters satisfying
$0\le\mathcal{A}_i^\flat\le\mathcal{A}_i^\sharp\le\infty$ and
$0\le B_j^\flat\le B_j^\sharp\le\infty$.
For $X_i\in\mathcal F_{\mathcal{A}_i^\flat,\mathcal{A}_i^\sharp}^{(o)}$,
we consider the following two inequalities.
\begin{equation}\label{e:FullRegEnt_Ind}
\begin{aligned}
 &-\sum_i c_i D(X_i\|G_{\Sigma_i})
 \le \frac12\mathbb E\langle X,\mathcal QX\rangle
 -\sum_j d_j D_{B_j^\flat,B_j^\sharp}(L_jX\|G_{\Gamma_j})
 +{\rm D}_{\indep}^{(o)},
\end{aligned}
\end{equation}
and
\begin{equation}\label{e:FullRegEnt}
\begin{aligned}
 &-\sum_i c_i D(X_i\|G_{\Sigma_i})\\
 &\quad\le
 \sup_{\overline X\in\Pi(X_1,\ldots,X_I)}
 \Bigg\{\frac12\mathbb E\langle\overline X,\mathcal Q\overline X\rangle
 -\sum_j d_j D_{B_j^\flat,B_j^\sharp}(L_j\overline X\|G_{\Gamma_j})
 \Bigg\}+{\rm D}^{(o)}.
\end{aligned}
\end{equation}
Here ${\rm D}_{\indep}^{(o)}$ and ${\rm D}^{(o)}$ denote the best
constants in \eqref{e:FullRegEnt_Ind} and \eqref{e:FullRegEnt},
respectively. These two inequalities are equivalent to
\eqref{e:MainEPIIndep} and \eqref{e:MainEPICoupling}, respectively,
with
\[
 c_i:=\lambda_i p_i,\qquad d_j:=q_j.
\]

Our goal in this section is to prove the following theorem.

\begin{theorem}\label{t:Main(p=0)}
Let $E_i,V_j,L_j,c_i,d_j,\Sigma_i,\Gamma_j$ and $\mathcal Q$ be as
above. Let the regularization parameters be arbitrary subject to
$0\le\mathcal{A}_i^\flat\le\mathcal{A}_i^\sharp\le\infty$ and
$0\le B_j^\flat\le B_j^\sharp\le\infty$.
Then the best constants ${\rm D}_{\indep}^{(o)}$ and ${\rm D}^{(o)}$
in \eqref{e:FullRegEnt_Ind} and \eqref{e:FullRegEnt} are both
saturated by centered Gaussians $X_i=G_{\Omega_i}$ in the class
$\mathcal F_{\mathcal{A}_i^\flat,\mathcal{A}_i^\sharp}$.
\end{theorem}

The case of arbitrary couplings corresponds to an entropic form of
the Gaussian forward--reverse Brascamp--Lieb inequality of Milman,
Nakamura and Tsuji~\cite{MNT_GCMPI}.\footnote{The input regularization
parameters $A_i^\flat$ and $A_i^\sharp$ in \cite{MNT_GCMPI} are
related to ours by $\mathcal{A}_i^\flat=A_i^\flat+\Sigma_i^{-1}$
and $\mathcal{A}_i^\sharp=A_i^\sharp+\Sigma_i^{-1}$.}
Our proof is based on the doubling argument introduced by
Lieb~\cite{Lieb_Gaussian} and developed in its entropic form by
Liu, Courtade, Cuff and Verd\'u~\cite{Liu_Courtade_Cuff_Verdu},
Courtade and Liu~\cite{Courtade_Liu}, and Courtade and
Wang~\cite{Courtade_Wang}.

\subsection{Step 1. The regularized case}
In this step, we prove Theorem~\ref{t:Main(p=0)} under the assumptions
\begin{equation}\label{e:Reg-Step1}
 0<\mathcal{A}_i^\flat\le\mathcal{A}_i^\sharp<\infty,\qquad
 0\le B_j^\flat\le B_j^\sharp<\infty.
\end{equation}

\begin{lemma}\label{l:Reg_Ent_Attained}
Under \eqref{e:Reg-Step1}, the constants ${\rm D}_{\indep}^{(o)}$
and ${\rm D}^{(o)}$ are both finite and attained.
The inner supremum in \eqref{e:FullRegEnt} is a maximum.
\end{lemma}

\begin{proof}
We first prove that the inner supremum in \eqref{e:FullRegEnt}
is attained. Write
\[
\begin{aligned}
 {\rm E}
 &=\sup_{\overline X\in\Pi(X_1,\ldots,X_I)}
 \Biggl(\frac12\mathbb E\langle\overline X,\mathcal Q\overline X\rangle
 -\sum_{j=1}^J d_j D_{B_j^\flat,B_j^\sharp}
     (L_j\overline X\|G_{\Gamma_j})\Biggr).
\end{aligned}
\]
By the definition of ${\rm E}$, there exists a sequence
$\overline X^{(k)}\in\Pi(X_1,\ldots,X_I)$ such that
\begin{equation}\label{e:Max_Seq}
\begin{aligned}
 &\frac12\mathbb E\langle\overline X^{(k)},\mathcal Q\overline X^{(k)}\rangle
 -\sum_{j=1}^J d_j D_{B_j^\flat,B_j^\sharp}
      (L_j\overline X^{(k)}\|G_{\Gamma_j})
 \ge {\rm E}-\frac1k.
\end{aligned}
\end{equation}
Since the family $\{P_{\overline X}:\overline X\in\Pi(X_1,\ldots,X_I)\}$
is tight and weakly closed, there is a subsequence
$(\overline X^{(n_k)})_{k\ge1}$ that converges in law to some
$\overline X^\star\in\Pi(X_1,\ldots,X_I)$. Moreover,
\[
 \mathbb E|\overline X^{(n_k)}|^2
 =\sum_{i=1}^I\mathbb E|X_i|^2
 =\mathbb E|\overline X^\star|^2,
\]
since $\overline X^{(n_k)}$ and $\overline X^\star$ both belong to
$\Pi(X_1,\ldots,X_I)$.

By \cite[Definition~6.8(i), (iv)]{Villani_OT_OldNew}, it follows
that for every continuous function $\varphi$ satisfying
$|\varphi(x)|\le C(1+|x|^2)$, we have
\[
 \mathbb E[\varphi(\overline X^{(n_k)})]
 \longrightarrow \mathbb E[\varphi(\overline X^\star)]
 \qquad\text{as }k\to\infty.
\]

Weak convergence and convergence of the second moments give
$\overline X^{(n_k)}\to\overline X^\star$ in $W_2$. Since each $L_j$
is linear, the outputs are centered and converge in $W_2$ as well.
Lemma~\ref{l:W2_RegRelEnt} therefore gives
\[
 \lim_{k\to\infty}D_{B_j^\flat,B_j^\sharp}(L_j\overline X^{(n_k)}\|G_{\Gamma_j})
 =D_{B_j^\flat,B_j^\sharp}(L_j\overline X^\star\|G_{\Gamma_j}).
\]

Furthermore,
\[
 \lim_{k\to\infty}\frac12\mathbb E
 \langle\overline X^{(n_k)},\mathcal Q\overline X^{(n_k)}\rangle
 =\frac12\mathbb E\langle\overline X^\star,\mathcal Q\overline X^\star\rangle,
\]
since
\[
 |\langle x,\mathcal Qx\rangle|
 \le\bigl(\lambda_{\max}(\mathcal Q^+)+\lambda_{\max}(\mathcal Q^-)\bigr)|x|^2,
\]
where $\mathcal Q^+,\mathcal Q^-\in\mathrm{Sym}_{\ge0}(E)$ are
the positive and negative parts of $\mathcal Q=\mathcal Q^+-\mathcal Q^-$.

Taking the upper limit as $k\to\infty$ in \eqref{e:Max_Seq}, we obtain
\[
 \frac12\mathbb E\langle\overline X^\star,\mathcal Q\overline X^\star\rangle
 -\sum_{j=1}^J d_j D_{B_j^\flat,B_j^\sharp}
     (L_j\overline X^\star\|G_{\Gamma_j})
 \ge {\rm E}.
\]
Since $\overline X^\star\in\Pi(X_1,\ldots,X_I)$, this proves that
the supremum is attained.

The finiteness and attainment of ${\rm D}_{\indep}^{(o)}$ and
${\rm D}^{(o)}$ follow from the compactness provided by
\eqref{e:Reg-Step1} and the centering of the $X_i$.
The argument is similar to those in
\cite[proof of Theorem~2.1]{NT_Legendre},
\cite[Lemma~3.7]{NT_GCI} and \cite[Section~4.1]{MNT_GCMPI},
so we omit the details.

\end{proof}

We now present the main doubling argument.

\begin{proposition}\label{p:CenteredDoubling}
Suppose that the laws of $X_1,\ldots,X_I$ attain
${\rm D}_{\indep}^{(o)}$ in \eqref{e:FullRegEnt_Ind} or
${\rm D}^{(o)}$ in \eqref{e:FullRegEnt}.
For each $i$, let $X_i'$ be an independent copy of $X_i$.
Then the laws of $(X_i+X_i')/\sqrt2$, $1\le i\le I$, attain the
same constant in the corresponding inequality.
\end{proposition}

\begin{remark}
The assumptions in \eqref{e:Reg-Step1} are not necessary for this
proposition.
\end{remark}

\begin{proof}
We follow the strategy of Courtade and Wang~\cite{Courtade_Wang}.
One key difference is that the right-hand side of our inequality
involves the regularized relative entropy $D_{B_j^\flat,B_j^\sharp}$
in place of the usual entropy. The usual chain rule therefore does
not apply to this term. We use the chain-rule inequality in
Lemma~\ref{l:ChainRegEnt}.

Let $X=(X_1,\ldots,X_I)$ be the independent coupling and let $X'$
be an independent copy of $X$. For each input, make the orthogonal
change of variables
\[
 X_i^+=\frac{X_i+X_i'}{\sqrt2},\qquad
 X_i^-=\frac{X_i-X_i'}{\sqrt2}.
\]
The product of two copies of $\gamma_{\Sigma_i}$ is invariant under
this transformation. Independence and the chain rule for ordinary
relative entropy therefore give
\begin{align*}
 2D(X_i\|G_{\Sigma_i})
 &=D((X_i^+,X_i^-)\|G_{\Sigma_i\oplus\Sigma_i})\\
 &=D(X_i^+\|G_{\Sigma_i})
   +D((X_i^-\mid X_i^+)\|G_{\Sigma_i}).
\end{align*}
The joint density of the rotated pair at $(u,v)$ is
\[
 \rho_{X_i}\!\left(\frac{u+v}{\sqrt2}\right)
 \rho_{X_i}\!\left(\frac{u-v}{\sqrt2}\right).
\]
The product Gaussian $\gamma_{\Sigma_i}\otimes\gamma_{\Sigma_i}$
is invariant under this rotation. In particular,
\[
 (\gamma_{\Sigma_i}\otimes\gamma_{\Sigma_i})
 \left(\frac{u+v}{\sqrt2},\frac{u-v}{\sqrt2}\right)
 =(\gamma_{\Sigma_i}\otimes\gamma_{\Sigma_i})(u,v).
\]
Note that the conditional law of $X_i^-$ given $X_i^+=u$ is even
for almost every $u$.

We first consider \eqref{e:FullRegEnt_Ind}.
Each $X_i^+$ is centered and belongs to
$\mathcal F_{\mathcal{A}_i^\flat,\mathcal{A}_i^\sharp}$.
Applying \eqref{e:FullRegEnt_Ind} to the laws of the $X_i^+$ gives
\begin{equation}\label{e:DoublingPlus}
\begin{aligned}
 &-\sum_i c_i D(X_i^+\|G_{\Sigma_i})\\
 &\quad\le \tfrac12\mathbb E\langle X^+,\mathcal QX^+\rangle
       +{\rm D}^{(o)}_{\indep}
       -\sum_j d_j D_{B_j^\flat,B_j^\sharp}(L_jX^+\|G_{\Gamma_j}).
\end{aligned}
\end{equation}
We can write the conditional entropy term explicitly as
\begin{align*}
 &-\sum_i c_i D((X_i^-\mid X_i^+)\|G_{\Sigma_i})\\
 &\quad=-\sum_i c_i\int_{E_i}
   D\bigl(P_{X_i^-\mid X_i^+}(\cdot\mid u_i)\|G_{\Sigma_i}\bigr)
   \,dP_{X_i^+}(u_i)\\
 &\quad=\int_E\biggl(-\sum_i c_i
   D\bigl(P_{X_i^-\mid X_i^+}(\cdot\mid u_i)\|G_{\Sigma_i}\bigr)
   \biggr)\,dP_{X^+}(u).
\end{align*}
Since the pairs $(X_i^+,X_i^-)$ are independent across $i$,
we have
\[
 P_{X^-\mid X^+}(\cdot\mid u)
 =\bigotimes_{i=1}^I
 P_{X_i^-\mid X_i^+}(\cdot\mid u_i)
\]
for $P_{X^+}$-almost every $u$.
Each conditional law $P_{X_i^-\mid X_i^+}(\cdot\mid u_i)$ is even
and hence centered. By Lemma~\ref{l:PreserveConvConc}, it also
belongs to $\mathcal F_{\mathcal{A}_i^\flat,\mathcal{A}_i^\sharp}$.
We may therefore apply \eqref{e:FullRegEnt_Ind} to the integrand
to obtain
\begin{align*}
 &-\sum_i c_iD((X_i^-\mid X_i^+)\|G_{\Sigma_i})\\
 &\quad\le \tfrac12\mathbb E\langle X^-,\mathcal QX^-\rangle
       +{\rm D}^{(o)}_{\indep}
       -\sum_j d_jD_{B_j^\flat,B_j^\sharp}
              ((L_jX^-\mid X^+)\|G_{\Gamma_j}),
\end{align*}
where we have used the tower property of conditional
expectation and the definition of conditional
regularized relative entropy.

Combining these two estimates, we obtain
\begin{align*}
 &-2\sum_i c_i D(X_i\|G_{\Sigma_i})\\
 &\quad\le \tfrac12\mathbb E\langle X^+,\mathcal QX^+\rangle
       +\tfrac12\mathbb E\langle X^-,\mathcal QX^-\rangle
       +2{\rm D}^{(o)}_{\indep}\\
 &\qquad-\sum_j d_j\Bigl(
       D_{B_j^\flat,B_j^\sharp}(L_jX^+\|G_{\Gamma_j})
       +D_{B_j^\flat,B_j^\sharp}((L_jX^-\mid X^+)\|G_{\Gamma_j})
       \Bigr).
\end{align*}

We next combine the two terms involving $L_jX^+$ and
$L_jX^-\mid X^+$. By Lemma~\ref{Exchange_Ent}, conditioning on
$L_jX^+$ in place of $X^+$ can only decrease the conditional
regularized relative entropy for each $j$. Adding the marginal
term and applying the chain-rule inequality in
Lemma~\ref{l:ChainRegEnt} gives
\begin{align*}
 &D_{B_j^\flat,B_j^\sharp}(L_jX^+\|G_{\Gamma_j})
  +D_{B_j^\flat,B_j^\sharp}((L_jX^-\mid X^+)\|G_{\Gamma_j})\\
 &\quad\ge D_{B_j^\flat,B_j^\sharp}(L_jX^+\|G_{\Gamma_j})
  +D_{B_j^\flat,B_j^\sharp}((L_jX^-\mid L_jX^+)\|G_{\Gamma_j})\\
 &\quad\ge D_{B_j^\flat\oplus B_j^\flat,B_j^\sharp\oplus B_j^\sharp}
        ((L_jX^+,L_jX^-)\|G_{\Gamma_j\oplus\Gamma_j}).
\end{align*}

We now undo the rotation. Since
\[
 X=\frac{X^++X^-}{\sqrt2},\qquad
 X'=\frac{X^+-X^-}{\sqrt2},
\]
and the rotation commutes with applying $L_j$ to both coordinates,
Lemma~\ref{l:Rotation} gives
\begin{align*}
 &D_{B_j^\flat\oplus B_j^\flat,B_j^\sharp\oplus B_j^\sharp}
   ((L_jX^+,L_jX^-)\|G_{\Gamma_j\oplus\Gamma_j})\\
 &\quad=D_{B_j^\flat\oplus B_j^\flat,B_j^\sharp\oplus B_j^\sharp}
   ((L_jX,L_jX')\|G_{\Gamma_j\oplus\Gamma_j})\\
 &\quad=2D_{B_j^\flat,B_j^\sharp}(L_jX\|G_{\Gamma_j}).
\end{align*}
The last equality follows from Lemmas~\ref{l:ChainRegEnt}
and~\ref{l:SubaddRegEnt}, since $X$ and $X'$ are independent
and identically distributed. Moreover,
\begin{align*}
 \tfrac12\mathbb E\langle X^+,\mathcal QX^+\rangle
  +\tfrac12\mathbb E\langle X^-,\mathcal QX^-\rangle
 &=\tfrac12\mathbb E\langle X,\mathcal QX\rangle
  +\tfrac12\mathbb E\langle X',\mathcal QX'\rangle\\
 &=\mathbb E\langle X,\mathcal QX\rangle.
\end{align*}
Combining these estimates, we obtain
\begin{align*}
 &-2\sum_i c_i D(X_i\|G_{\Sigma_i})\\
 &\quad\le \mathbb E\langle X,\mathcal QX\rangle
 -2\sum_j d_j D_{B_j^\flat,B_j^\sharp}(L_jX\|G_{\Gamma_j})
 +2{\rm D}^{(o)}_{\indep}.
\end{align*}
Since the original tuple is extremal in \eqref{e:FullRegEnt_Ind},
equality holds throughout. In particular, equality holds in
\eqref{e:DoublingPlus}, so the laws of $X_1^+,\ldots,X_I^+$
are also extremal.

The proof of \eqref{e:FullRegEnt} is almost identical.
The only difference is that we must consider all couplings
$\overline X$. We handle these couplings as in the argument of
Courtade and Wang~\cite{Courtade_Wang}, so we omit the details.

\end{proof}

We now use this proposition to complete the proof of
Theorem~\ref{t:Main(p=0)} under \eqref{e:Reg-Step1}.

\begin{proof}[Proof of Theorem~\ref{t:Main(p=0)} under \eqref{e:Reg-Step1}]
Take an extremizing tuple given by Lemma~\ref{l:Reg_Ent_Attained}.
Set $\Omega_i=\operatorname{Cov}(X_i)$ and take independent copies
$X_{i,1},X_{i,2},\ldots$ of each $X_i$.
By Proposition~\ref{p:CenteredDoubling}, the laws of
\[
 X_i^{(k)}=2^{-k/2}\sum_{\ell=1}^{2^k}X_{i,\ell},
 \qquad 1\le i\le I,
\]
are extremal for every $k$. The central limit theorem and the
preservation of second moments give $X_i^{(k)}\to G_{\Omega_i}$
in $W_2$. Centering and membership in
$\mathcal F_{\mathcal{A}_i^\flat,\mathcal{A}_i^\sharp}$ are
preserved in this process, so the Gaussian limit $G_{\Omega_i}$
is centered and belongs to
$\mathcal F_{\mathcal{A}_i^\flat,\mathcal{A}_i^\sharp}$.
By the entropic central limit theorem,
\[
 -\sum_i c_i D(X_i^{(k)}\|G_{\Sigma_i})
 \longrightarrow -\sum_i c_i D(G_{\Omega_i}\|G_{\Sigma_i}).
\]

We next pass to the limit on the right-hand side.
For \eqref{e:FullRegEnt_Ind}, since $B_j^\sharp<\infty$,
Lemma~\ref{l:W2_RegRelEnt} gives
\[
 -\sum_j d_j D_{B_j^\flat,B_j^\sharp}(L_jX^{(k)}\|G_{\Gamma_j})
 \longrightarrow
 -\sum_j d_j D_{B_j^\flat,B_j^\sharp}
       (L_jG_{\Omega^\otimes}\|G_{\Gamma_j}).
\]
Since
\[
 \mathbb E\langle X^{(k)},\mathcal QX^{(k)}\rangle
 \longrightarrow
 \mathbb E\langle G_{\Omega^\otimes},\mathcal QG_{\Omega^\otimes}\rangle,
\]
we conclude that
${\rm D}^{(o)}_{\indep}={\rm D}^{(\mathcal G)}_{\indep}$.

To complete the proof for \eqref{e:FullRegEnt}, it suffices to show
that
\begin{equation}\label{e:Aim12/20}
\begin{aligned}
 &\sup_{\overline X^{(k)}\in\Pi(X_1^{(k)},\ldots,X_I^{(k)})}
 \Bigg\{\frac12\mathbb E
 \langle\overline X^{(k)},\mathcal Q\overline X^{(k)}\rangle
 -\sum_j d_j D_{B_j^\flat,B_j^\sharp}
      (L_j\overline X^{(k)}\|G_{\Gamma_j})\Bigg\}\\
 &\quad\longrightarrow
 \sup_{\overline X\in\Pi(G_{\Omega_1},\ldots,G_{\Omega_I})}
 \Bigg\{\frac12\mathbb E\langle\overline X,\mathcal Q\overline X\rangle
 -\sum_j d_j D_{B_j^\flat,B_j^\sharp}
      (L_j\overline X\|G_{\Gamma_j})\Bigg\}.
\end{aligned}
\end{equation}

For any $\overline X\in\Pi(G_{\Omega_1},\ldots,G_{\Omega_I})$,
we can construct a coupling
$\overline X^{(k)}\in\Pi(X_1^{(k)},\ldots,X_I^{(k)})$ such that
\[
 W_2^2(\overline X^{(k)},\overline X)
 \le \mathbb E|\overline X^{(k)}-\overline X|^2
 =\sum_{i=1}^I W_2^2(X_i^{(k)},G_{\Omega_i}).
\]
Indeed, for each $i$, we couple the $i$th coordinate of $\overline X$
optimally with $X_i^{(k)}$ in $W_2$, choosing the $X_i^{(k)}$
conditionally independently given $\overline X$. The same argument
applies in the reverse direction, starting from any coupling
$\overline X^{(k)}$.

The right-hand side tends to zero uniformly over the choice of
coupling, and all these couplings have the same second moment.
Hence the Cauchy--Schwarz inequality and
Lemma~\ref{l:W2_RegRelEnt} yield
\[
\begin{aligned}
 &\sup_{\overline X^{(k)}\in\Pi(X_1^{(k)},\ldots,X_I^{(k)})}
 \Bigg\{\frac12\mathbb E
 \langle\overline X^{(k)},\mathcal Q\overline X^{(k)}\rangle
 -\sum_j d_j D_{B_j^\flat,B_j^\sharp}
      (L_j\overline X^{(k)}\|G_{\Gamma_j})\Bigg\}\\
 &\quad\longrightarrow
 \sup_{\overline X\in\Pi(G_{\Omega_1},\ldots,G_{\Omega_I})}
 \Bigg\{\frac12\mathbb E\langle\overline X,\mathcal Q\overline X\rangle 
 -\sum_j d_j D_{B_j^\flat,B_j^\sharp}
      (L_j\overline X\|G_{\Gamma_j})\Bigg\}.
\end{aligned}
\]
\end{proof}

\subsection{Step 2. Removal of the regularization}

We now remove the restrictions in \eqref{e:Reg-Step1}.
In particular, the case needed in Section~\ref{sec:proofs-epi} is
\[
 \mathcal{A}_i^\flat\ge0,\qquad \mathcal{A}_i^\sharp=\infty,\qquad
 B_j^\flat=0,\qquad B_j^\sharp=\infty.
\]
Step~1 already allows $B_j^\flat\ge0$.
\begingroup
\color{black}
We first relax the condition $\mathcal{A}_i^\flat>0$ to
$\mathcal{A}_i^\flat\ge0$ while keeping $\mathcal{A}_i^\sharp$
and $B_j^\sharp$ finite. We then allow $\mathcal{A}_i^\sharp=\infty$
and finally $B_j^\sharp=\infty$.

\smallskip
\noindent\textit{(i) Allowing $\mathcal{A}_i^\flat\ge0$.}
We treat \eqref{e:FullRegEnt_Ind} and \eqref{e:FullRegEnt} together.
Suppose that $\mathcal{A}_i^\sharp<\infty$ and $B_j^\sharp<\infty$
for all $i,j$. Fix centered random vectors
$X_i\in\mathcal F_{\mathcal{A}_i^\flat,\mathcal{A}_i^\sharp}(E_i)$.

For $0<\varepsilon<1$, normalize
\[
 \rho_{X_i}^{\,1-\varepsilon}g_{\mathcal{A}_i^\sharp}^{\,\varepsilon}
\]
to obtain a probability density, then recenter the resulting random
vector to obtain $X_i^{(\varepsilon)}$. Since translation changes
the logarithm of a Gaussian factor by an affine function, we have
\[
 X_i^{(\varepsilon)}\in
 \mathcal F^{(o)}_{(1-\varepsilon)\mathcal{A}_i^\flat
                   +\varepsilon\mathcal{A}_i^\sharp,\,
                   \mathcal{A}_i^\sharp}(E_i).
\]
The new lower bound
$(1-\varepsilon)\mathcal{A}_i^\flat+\varepsilon\mathcal{A}_i^\sharp$
is positive definite and dominates $\mathcal{A}_i^\flat$.
Hence Step~1 applies to the approximating inputs. In each inequality,
the corresponding Gaussian constant is at most the Gaussian constant
for the original bounds. Letting $\varepsilon\downarrow0$ proves
Theorem~\ref{t:Main(p=0)} for
$0\le\mathcal{A}_i^\flat\le\mathcal{A}_i^\sharp<\infty$ and
$0\le B_j^\flat\le B_j^\sharp<\infty$.

\par
\endgroup

\smallskip
\noindent\textit{(ii) Allowing $\mathcal{A}_i^\sharp=\infty$.}
Choose $\beta>0$ such that
$\mathcal{A}_i^\flat\le\beta^{-1}{\rm id}_{E_i}$ for all $i$,
and write $v_t=\beta(1-e^{-2t})$ for $t>0$.
For a nonzero integrable function $f\ge0$ on $\R^n$, set
\[
 f^{(t)}(x)=\frac{1}{(2\pi v_t)^{n/2}}
 \int_{\R^n}\exp\left(-\frac{|x-e^{-t}y|^2}{2v_t}\right)f(y)\,dy.
\]
If $f$ is the density of $Y$, then $f^{(t)}$ is the density of
$e^{-t}Y+\sqrt{v_t}\,G$, where $G$ is a standard Gaussian independent
of $Y$. In particular, the flow preserves mass and centering.

For $0\le A\le\beta^{-1}{\rm id}_n$, the Li--Yau inequality gives
\begin{equation}\label{e:FP-curvature}
 f\in\mathcal F_{A,\infty}(dx)
 \quad\Longrightarrow\quad
 f^{(t)}\in\mathcal F_{A,v_t^{-1}{\rm id}_n}(dx).
\end{equation}

\begingroup
\color{black}
We consider \eqref{e:FullRegEnt_Ind} with $\mathcal{A}_i^\flat\ge0$
for every $i$. We first allow $\mathcal{A}_i^\sharp=\infty$ while
keeping $B_j^\sharp<\infty$ for every $j$.

Let $X_1,\ldots,X_I$ be independent centered random vectors with
$X_i\in\mathcal F_{\mathcal{A}_i^\flat,\infty}(E_i)$. Choose $\beta>0$
so that $\beta^{-1}{\rm id}_{E_i}\ge\mathcal{A}_i^\flat$ for every $i$.
For $t>0$, let $X_1^{(t)},\ldots,X_I^{(t)}$ be independent random
vectors with densities $\rho_{X_i}^{(t)}$ obtained by applying the
$\beta$-Fokker--Planck flow to $\rho_{X_i}$. Write
$X^{(t)}=(X_1^{(t)},\ldots,X_I^{(t)})$. Since the flow preserves
mass and centering, \eqref{e:FP-curvature} gives
\[
 X_i^{(t)}\in
 \mathcal F^{(o)}_{\mathcal{A}_i^\flat,\mathcal{A}_i^\sharp(t)}(E_i),
 \qquad
 \mathcal{A}_i^\sharp(t)=v_t^{-1}{\rm id}_{E_i}.
\]

The Gaussian constant in \eqref{e:FullRegEnt_Ind} with upper bounds
$\mathcal{A}_i^\sharp(t)$ is at most the one with
$\mathcal{A}_i^\sharp=\infty$. By part~(i), it therefore suffices
to show that
\begin{align*}
 &\liminf_{t\downarrow0}\Bigg\{
 -\sum_i c_iD(X_i^{(t)}\|G_{\Sigma_i})
 -\frac12\mathbb E\langle X^{(t)},\mathcal QX^{(t)}\rangle\\
 &\hspace{10em}
 +\sum_j d_jD_{B_j^\flat,B_j^\sharp}(L_jX^{(t)}\|G_{\Gamma_j})
 \Bigg\}\\
 &\quad\ge -\sum_i c_iD(X_i\|G_{\Sigma_i})
 -\frac12\mathbb E\langle X,\mathcal QX\rangle\\
 &\hspace{10em}+\sum_j d_jD_{B_j^\flat,B_j^\sharp}(L_jX\|G_{\Gamma_j}).
\end{align*}
Indeed, for each $i$,
\begin{align*}
 \lim_{t\downarrow0}D(X_i^{(t)}\|G_{\Sigma_i})
 &=\lim_{t\downarrow0}\int_{E_i}
 \log\!\left(\frac{\rho_{X_i}^{(t)}}{\rho_{G_{\Sigma_i}}}\right)
 \rho_{X_i}^{(t)}\,dx_i\\
 &=\int_{E_i}\log\!\left(\frac{\rho_{X_i}}{\rho_{G_{\Sigma_i}}}\right)
 \rho_{X_i}\,dx_i
 =D(X_i\|G_{\Sigma_i}).
\end{align*}
Moreover, $X^{(t)}\to X$ in $W_2$ as $t\downarrow0$.
Hence the quadratic term converges, and Lemma~\ref{l:W2_RegRelEnt}
gives
\[
 \lim_{t\downarrow0}D_{B_j^\flat,B_j^\sharp}
 (L_jX^{(t)}\|G_{\Gamma_j})
 =D_{B_j^\flat,B_j^\sharp}(L_jX\|G_{\Gamma_j})
\]
for each $j$. This proves the desired inequality.

\smallskip
\noindent\textit{(iii) Allowing $B_j^\sharp=\infty$.}
We now allow $B_j^\sharp=\infty$. Choose $\beta>0$ so that
$\beta^{-1}{\rm id}_{V_j}\ge B_j^\flat$ for every $j$ and set
\[
 B_j^\sharp(t)=v_t^{-1}{\rm id}_{V_j}
 =\bigl(\beta(1-e^{-2t})\bigr)^{-1}{\rm id}_{V_j}.
\]
Since $D_{B_j^\flat,B_j^\sharp(t)}\le D_{B_j^\flat,\infty}$,
the Gaussian constant with upper bounds $B_j^\sharp(t)$ is again
at most the one with $B_j^\sharp=\infty$. With the inputs now fixed,
it suffices to show that
\[
 D_{B_j^\flat,\infty}(L_jX\|G_{\Gamma_j})
 \le\liminf_{t\downarrow0}
 D_{B_j^\flat,B_j^\sharp(t)}(L_jX\|G_{\Gamma_j}).
\]
We use the following lemma, which we prove below.

\begin{lemma}\label{l:FP_GaussianTests}
Let $Y$ be a random vector in $\R^n$ with finite second moment.
Let $\Gamma\in{\rm Sym}_{\ge0}(n)$ and
$0\le B^\flat\le\beta^{-1}{\rm id}_n$. Then
\begin{equation}\label{e:lem4.4}
\begin{aligned}
 &D_{B^\flat,\infty}(Y\|G_\Gamma)\\
 &\quad=\sup_{\substack{s>0,\ f\in\mathcal F_{B^\flat,\infty}(dx)\\
                          \int_{\R^n} f\,dx>0}}
 \Bigl\{\mathbb E[\log f^{(s)}(Y)]
       -\log\mathbb E[f^{(s)}(G_\Gamma)]\Bigr\}.
\end{aligned}
\end{equation}
\end{lemma}

Assuming the lemma, we complete the proof for independent inputs.
Fix $s>0$ and $h_j\in\mathcal F_{B_j^\flat,\infty}(dx)$ with
$\int_{V_j}h_j\,dx>0$. For $0<t<s$, \eqref{e:FP-curvature} gives
\[
 h_j^{(s)}\in
 \mathcal F_{B_j^\flat,B_j^\sharp(s)}(d\gamma_{\Gamma_j})
 \subseteq
 \mathcal F_{B_j^\flat,B_j^\sharp(t)}(d\gamma_{\Gamma_j}).
\]
It follows that
\begin{align*}
 &\mathbb E[\log h_j^{(s)}(L_jX)]
 -\log\mathbb E[h_j^{(s)}(G_{\Gamma_j})]\\
 &\qquad\le\liminf_{t\downarrow0}
 D_{B_j^\flat,B_j^\sharp(t)}(L_jX\|G_{\Gamma_j}).
\end{align*}
Taking the supremum over $s$ and $h_j$ and applying
Lemma~\ref{l:FP_GaussianTests} gives the required lower bound.
This completes the proof of \eqref{e:FullRegEnt_Ind} for
$\mathcal{A}_i^\flat\ge0$ and $\mathcal{A}_i^\sharp=B_j^\sharp=\infty$.

It remains to prove \eqref{e:FullRegEnt} for all
$0\le\mathcal{A}_i^\flat\le\mathcal{A}_i^\sharp\le\infty$ and
$0\le B_j^\flat\le B_j^\sharp\le\infty$.
Under $B_j^\sharp<\infty$, the argument for the independent
case extends to arbitrary couplings by the same reasoning as in
the proof of \eqref{e:Aim12/20}.

To remove $B_j^\sharp<\infty$, observe that the set of couplings
is compact in $W_2$. By Lemma~\ref{l:W2_RegRelEnt}, the expression
inside the supremum in \eqref{e:FullRegEnt} is continuous on this set
for each $t>0$. Moreover, by Lemma~\ref{l:FP_GaussianTests} and the
preceding argument, it decreases pointwise to the desired expression
as $t\downarrow0$. Compactness therefore allows us to interchange
the supremum and the limit.
\par
\endgroup

\begingroup
\color{black}
\begin{proof}[Proof of Lemma~\ref{l:FP_GaussianTests}]
For each admissible pair $(s,f)$ in the supremum on the right-hand
side of \eqref{e:lem4.4}, the function $f^{(s)}$ is bounded and
strictly positive. By \eqref{e:FP-curvature}, it belongs to
$\mathcal F_{B^\flat,\infty}(d\gamma_\Gamma)$.
This proves the inequality $\ge$.

For the reverse inequality, fix an admissible test function
$f\in\mathcal F_{B^\flat,\infty}(d\gamma_\Gamma)$ and write
\[
 f(x)=g_{B^\flat}(x)e^{-\varphi(x)},
\]
where $\varphi$ is a proper convex function.
For $0<\varepsilon\le1$, let $\varphi_\varepsilon$ be the Moreau
envelope of $\varphi$ and define $f_\varepsilon$ by
\[
\begin{aligned}
 \varphi_\varepsilon(x)
 &=\inf_{y\in\R^n}\left\{\varphi(y)+\frac{|x-y|^2}{2\varepsilon}\right\},\\
 f_\varepsilon(x)&=g_{B^\flat}(x)e^{-\varphi_\varepsilon(x)}.
\end{aligned}
\]
The function $f_\varepsilon$ is positive, bounded and continuous,
and it belongs to $\mathcal F_{B^\flat,\infty}(dx)$.
Applying monotone convergence to $b-\log f_\varepsilon(Y)$ and
dominated convergence to $f_\varepsilon(G_\Gamma)$, we obtain
\[
\begin{aligned}
 &\mathbb E\log f_\varepsilon(Y)-\log\mathbb E f_\varepsilon(G_\Gamma)\\
 &\quad\longrightarrow
 \mathbb E\log f(Y)-\log\mathbb E f(G_\Gamma)
 \qquad\text{as }\varepsilon\downarrow0.
\end{aligned}
\]

Fix $\varepsilon>0$. Choosing any $y\in\operatorname{dom}\varphi$
in the infimum gives
$f_\varepsilon(x)\ge c_\varepsilon e^{-C_\varepsilon|x|^2}$
for some $c_\varepsilon,C_\varepsilon>0$. A change of variables gives
\[
 f_\varepsilon^{(s)}(x)
 =e^{ns}\mathbb E f_\varepsilon\bigl(e^s(x-\sqrt{v_s}\,G)\bigr)
 \longrightarrow f_\varepsilon(x)
 \qquad\text{as }s\downarrow0.
\]
Estimating the expectation from below by restricting it to $|G|\le1$
and from above by $\|f_\varepsilon\|_\infty$, we obtain
\[
 c'_\varepsilon e^{-C'_\varepsilon|x|^2}
 \le f_\varepsilon^{(s)}(x)\le e^n\|f_\varepsilon\|_\infty
 \qquad(0<s<1).
\]
Since $Y$ has a finite second moment, dominated convergence gives
\[
 \begin{aligned}
 \mathbb E\log f_\varepsilon^{(s)}(Y)
 &\longrightarrow\mathbb E\log f_\varepsilon(Y),\\
 \mathbb E f_\varepsilon^{(s)}(G_\Gamma)
 &\longrightarrow\mathbb E f_\varepsilon(G_\Gamma)
 \end{aligned}
 \qquad\text{as }s\downarrow0.
\]
We test the right-hand side of \eqref{e:lem4.4} with
$f_\varepsilon^{(s)}$ and let $s\downarrow0$ and then
$\varepsilon\downarrow0$. Taking the supremum over $f$ proves
the reverse inequality.

\end{proof}
\endgroup

\section{Proofs of Theorems~\ref{t:MainEPIIndep} and~\ref{t:MainEPICoupling}}
\label{sec:proofs-epi}
To prove Theorems~\ref{t:MainEPIIndep} and~\ref{t:MainEPICoupling},
we optimize the bound in Theorem~\ref{t:Main(p=0)} over the
coefficients $c_i$. This approach is inspired by the work of
Aras and Courtade~\cite{Aras_Courtade}.

Fix the exponents $p,p_i,q_j$, the spaces $E_i,V_j$, the operator
$\mathcal{Q}$ and the covariance matrices $\Sigma_i,\Gamma_j$.
Let $X_i \in \mathcal{F}_{A_i^{\flat},\infty}(E_i)$ be independent
random vectors.

\begin{lemma}\label{cl:UpgradeEPI}
With the notation above, set
\[
 c_i=\frac{\lambda_i p_i e^{-p p_i D(X_i\|G_{\Sigma_i})}}
             {\sum_{k=1}^I\lambda_k e^{-p p_k D(X_k\|G_{\Sigma_k})}} .
\]
Then, for all $\Omega_i>0$, we have
\begin{equation}\label{e:GeneEPI}
\begin{aligned}
 &\frac1p\log\left(\sum_i\lambda_i e^{-p p_iD(X_i\|G_{\Sigma_i})}\right)
       +\sum_i c_i D(X_i\|G_{\Sigma_i})\\
 &\quad\le
 \frac1p\log\left(\sum_i\lambda_i e^{-p p_iD(G_{\Omega_i}\|G_{\Sigma_i})}\right)
       +\sum_i c_i D(G_{\Omega_i}\|G_{\Sigma_i}).
\end{aligned}
\end{equation}
\end{lemma}

\begin{proof}
Since $\sum_i c_i/p_i=1$, the concavity of the logarithm gives
\begin{align*}
 &\frac1p\log
 \frac{\sum_i\lambda_i e^{-p p_iD(G_{\Omega_i}\|G_{\Sigma_i})}}
      {\sum_i\lambda_i e^{-p p_iD(X_i\|G_{\Sigma_i})}}\\
 &=\frac1p\log\left(\sum_i\frac{c_i}{p_i}
      e^{p p_i[D(X_i\|G_{\Sigma_i})-D(G_{\Omega_i}\|G_{\Sigma_i})]}\right)\\
 &\ge\sum_i c_i\bigl[D(X_i\|G_{\Sigma_i})
                   -D(G_{\Omega_i}\|G_{\Sigma_i})\bigr].
\end{align*}
Rearranging gives \eqref{e:GeneEPI}, even if some of the weights
$\lambda_i$ vanish.
\end{proof}

\begin{proof}[Proof of Theorem~\ref{t:MainEPIIndep}]
We take $d_j=q_j$ in Theorem~\ref{t:Main(p=0)}.
To distinguish the Gaussian constants, we denote the one in
\eqref{e:FullRegEnt_Ind} with $A_i^\sharp = \infty$ and
$(B_j^\flat,B_j^\sharp) = (0,\infty)$ by
${\rm D}_{\indep}^{(\mathcal{G},0)}$.

On the right-hand side of \eqref{e:GeneEPI}, we choose the $\Omega_i$
to maximize the expression defining ${\rm D}_{\indep}^{(\mathcal{G},0)}$.
If the supremum is not attained, we take a maximizing sequence.
In either case, $\Omega_i^{-1} \ge \mathcal{A}_i^{\flat}$.
With this choice, adding the left-hand side of \eqref{e:GeneEPI}
to both sides of \eqref{e:FullRegEnt_Ind} gives
\begin{equation}\label{e:EPIFRBL_Ind}
\begin{aligned}
 &\frac1p\log\left(\sum_i\lambda_i e^{-p p_iD(X_i\|G_{\Sigma_i})}\right)\\
 &\le\frac12\mathbb E\langle X,\mathcal Q X\rangle
    -\sum_j q_jD_{0,\infty}(L_jX\|G_{\Gamma_j})
    + {\rm D}_{{\rm LC},\indep}^{(\mathcal G)} .
\end{aligned}
\end{equation}
Here ${\rm D}_{{\rm LC},\indep}^{(\mathcal G)}$ denotes the Gaussian
constant appearing in the exponent in \eqref{e:MainEPIIndep} for $p>0$.
Exponentiating both sides yields \eqref{e:MainEPIIndep}.
\end{proof}

\begin{proof}[Proof of Theorem~\ref{t:MainEPICoupling}]
The proof is almost identical to that of Theorem~\ref{t:MainEPIIndep}.
To distinguish the Gaussian constants, we denote the one in
\eqref{e:FullRegEnt} with $A_i^\sharp = \infty$ and
$(B_j^\flat,B_j^\sharp) = (0,\infty)$ by ${\rm D}^{(\mathcal{G},0)}$.

On the right-hand side of \eqref{e:GeneEPI}, we choose the $\Omega_i$
to maximize the expression defining ${\rm D}^{(\mathcal{G},0)}$.
If the supremum is not attained, we take a maximizing sequence.
In either case, $\Omega_i^{-1} \ge \mathcal{A}_i^{\flat}$.

As before, adding the left-hand side of \eqref{e:GeneEPI} to both sides
of \eqref{e:FullRegEnt} gives
\begin{equation}\label{e:EPIFRBL}
\begin{aligned}
 &\frac1p\log\left(\sum_i\lambda_i e^{-p p_iD(X_i\|G_{\Sigma_i})}\right)\\
 &\le {\rm D}_{{\rm LC}}^{(\mathcal G)}
   +\sup_{\overline X\in\Pi(X_1,\ldots,X_I)}
 \Bigg\{\frac12\mathbb E\langle\overline X,\mathcal Q\overline X\rangle
 -\sum_j q_jD_{0,\infty}(L_j\overline X\|G_{\Gamma_j})\Bigg\}.
\end{aligned}
\end{equation}
Exponentiating both sides yields \eqref{e:MainEPICoupling}.
\end{proof}

\fi 

\section*{Acknowledgements}
This work was supported by JSPS KAKENHI Grant Number 24KJ0030 (H.~Tsuji).
The second and third authors thank Emanuel Milman for the insights he
shared at an early stage of this project. These insights led us to the
entropic formulation of the forward--reverse Brascamp--Lieb inequality
with Gaussian weights.

\section*{Use of artificial intelligence}
In June 2026, we obtained all the results presented in this paper
except those in Section~3.4 derived in July 2026.
We developed the general framework and proved our main results
(Theorems~\ref{t:MainEPIIndep} and~\ref{t:MainEPICoupling}) without
using artificial intelligence.

The second author used ChatGPT 5.5 to assist with the linear algebra calculations
needed to evaluate the Gaussian constants. He later used ChatGPT 6.3
to help him draft and edit the manuscript and simplify some of the
more involved technical arguments in Sections~4.2 and~5.
The third author also used ChatGPT 6.2 Sol for English language editing.


\begin{thebibliography}{99}

\bibitem{Aishwarya_Li}
G.~Aishwarya and D.~Li,
\href{https://doi.org/10.1007/s00208-025-03294-4}{\textit{Entropic and functional forms of the dimensional Brunn--Minkowski inequality in Gauss space}},
Math. Ann. \textbf{393} (2025), 3025--3042.

\bibitem{Aishwarya_Rotem}
G.~Aishwarya and L.~Rotem,
\href{https://doi.org/10.1016/j.aim.2026.110841}{\textit{New Brunn--Minkowski and functional inequalities via convexity of entropy}},
Adv. Math. \textbf{490} (2026), Paper No.~110841.

\bibitem{Aliprantis_Border}
C.~D.~Aliprantis and K.~C.~Border,
\href{https://doi.org/10.1007/3-540-29587-9}{\textit{Infinite Dimensional Analysis: A Hitchhiker's Guide}},
3rd ed., Springer, Berlin, 2006.

\bibitem{Ammari}
B.~Ammari,
\textit{Regularized Brascamp--Lieb inequalities via optimal transport and study of equality cases},
preprint, \href{https://arxiv.org/abs/2603.21267}{arXiv:2603.21267} (2026).

\bibitem{Anantharam_Jog_Nair}
V.~Anantharam, V.~Jog and C.~Nair,
\href{https://doi.org/10.1109/TIT.2022.3192913}{\textit{Unifying the Brascamp--Lieb inequality and the entropy power inequality}},
IEEE Trans. Inform. Theory \textbf{68} (2022), 7665--7684.

\bibitem{Aras_Courtade}
E.~Aras and T.~A.~Courtade,
\textit{Entropy inequalities and Gaussian comparisons},
preprint, \href{https://arxiv.org/abs/2206.14182}{arXiv:2206.14182} (2022).

\bibitem{ABBN}
S.~Artstein, K.~M.~Ball, F.~Barthe and A.~Naor,
\href{https://doi.org/10.1090/S0894-0347-04-00459-X}{\textit{Solution of Shannon's problem on the monotonicity of entropy}},
J. Amer. Math. Soc. \textbf{17} (2004), 975--982.

\bibitem{AKM}
S.~Artstein-Avidan, B.~Klartag and V.~Milman,
\href{https://doi.org/10.1112/S0025579300015497}{\textit{The Santal\'o point of a function, and a functional form of the Santal\'o inequality}},
Mathematika \textbf{51} (2004), 33--48.

\bibitem{BallPhD}
K.~M.~Ball,
\textit{Isometric problems in $\ell_p$ and sections of convex sets},
Ph.D. thesis, University of Cambridge, 1986.

\bibitem{BBN}
K.~Ball, F.~Barthe and A.~Naor,
\href{https://doi.org/10.1215/S0012-7094-03-11912-2}{\textit{Entropy jumps in the presence of a spectral gap}},
Duke Math. J. \textbf{119} (2003), 41--63.

\bibitem{Ball_Nguyen}
K.~Ball and V.~H.~Nguyen,
\href{https://doi.org/10.4064/sm213-1-6}{\textit{Entropy jumps for isotropic log-concave random vectors and spectral gap}},
Studia Math. \textbf{213} (2012), 81--96.

\bibitem{Barron}
A.~R.~Barron,
\href{https://doi.org/10.1214/aop/1176992632}{\textit{Entropy and the central limit theorem}},
Ann. Probab. \textbf{14} (1986), 336--342.

\bibitem{Barthe}
F.~Barthe,
\href{https://doi.org/10.1007/s002220050267}{\textit{On a reverse form of the Brascamp--Lieb inequality}},
Invent. Math. \textbf{134} (1998), 335--361.

\bibitem{Barthe_Wolff}
F.~Barthe and P.~Wolff,
\href{https://doi.org/10.1090/memo/1359}{\textit{Positive Gaussian kernels also have Gaussian minimizers}},
Mem. Amer. Math. Soc. \textbf{276} (2022), no.~1359.

\bibitem{Beckner}
W.~Beckner,
\href{https://doi.org/10.2307/1970980}{\textit{Inequalities in Fourier analysis}},
Ann. of Math. (2) \textbf{102} (1975), 159--182.

\bibitem{BeCaChTa}
J.~Bennett, A.~Carbery, M.~Christ and T.~Tao,
\href{https://doi.org/10.1007/s00039-007-0619-6}{\textit{The Brascamp--Lieb inequalities: finiteness, structure and extremals}},
Geom. Funct. Anal. \textbf{17} (2008), 1343--1415.

\bibitem{BeCaTa}
J.~Bennett, A.~Carbery and T.~Tao,
\href{https://doi.org/10.1007/s11511-006-0006-4}{\textit{On the multilinear restriction and Kakeya conjectures}},
Acta Math. \textbf{196} (2006), 261--302.

\bibitem{Bizeul}
P.~Bizeul,
\href{https://doi.org/10.5802/crmath.390}{\textit{Entropy and information jump for log-concave vectors}},
C. R. Math. Acad. Sci. Paris \textbf{361} (2023), 487--493.

\bibitem{Bobkov19}
S.~G.~Bobkov,
\href{https://doi.org/10.1007/s10958-019-04466-9}
{\textit{Local limit theorems for densities in Orlicz spaces}},
J. Math. Sci. (N.Y.) \textbf{242} (2019), 52--68.

\bibitem{BCG}
S.~G.~Bobkov, G.~P.~Chistyakov and F.~G\"otze,
\href{https://doi.org/10.1214/12-AOP780}{\textit{Rate of convergence and Edgeworth-type expansion in the entropic central limit theorem}},
Ann. Probab. \textbf{41} (2013), 2479--2512.

\bibitem{Brascamp_Lieb}
H.~J.~Brascamp and E.~H.~Lieb,
\href{https://doi.org/10.1016/0001-8708(76)90184-5}{\textit{Best constants in Young's inequality, its converse, and its generalization to more than three functions}},
Adv. Math. \textbf{20} (1976), 151--173.

\bibitem{Brown_Purves}
L.~D.~Brown and R.~Purves,
\href{https://doi.org/10.1214/aos/1176342510}{\textit{Measurable selections of extrema}},
Ann. Statist. \textbf{1} (1973), 902--912.

\bibitem{Caffarelli}
L.~A.~Caffarelli,
\href{https://doi.org/10.1007/s002200000257}{\textit{Monotonicity properties of optimal transportation and the FKG and related inequalities}},
Comm. Math. Phys. \textbf{214} (2000), 547--563.

\bibitem{Carlen_Cordero}
E.~A.~Carlen and D.~Cordero-Erausquin,
\href{https://doi.org/10.1007/s00039-009-0001-y}{\textit{Subadditivity of the entropy and its relation to Brascamp--Lieb type inequalities}},
Geom. Funct. Anal. \textbf{19} (2009), 373--405.

\bibitem{Carlen_Lieb_Loss}
E.~A.~Carlen, E.~H.~Lieb and M.~Loss,
\href{https://doi.org/10.1007/BF02922101}{\textit{A sharp analog of Young's inequality on $S^N$ and related entropy inequalities}},
J. Geom. Anal. \textbf{14} (2004), 487--520.

\bibitem{Cordero_Fradelizi_Langharst}
D.~Cordero-Erausquin, M.~Fradelizi and D.~Langharst,
\href{https://doi.org/10.1017/fms.2025.41}{\textit{On a Santal\'o point for Nakamura--Tsuji's Laplace transform inequality}},
Forum Math. Sigma \textbf{13} (2025), Paper No.~e125.

\bibitem{Cordero_Fradelizi_Maurey}
D.~Cordero-Erausquin, M.~Fradelizi and B.~Maurey,
\href{https://doi.org/10.1016/j.jfa.2003.12.001}{\textit{The $(B)$ conjecture for the Gaussian measure of dilates of symmetric convex sets and related problems}},
J. Funct. Anal. \textbf{214} (2004), 410--427.

\bibitem{Courtade_Monotonicity}
T.~A.~Courtade,
\href{https://doi.org/10.4310/CIS.2016.v16.n2.a2}{\textit{Monotonicity of entropy and Fisher information: a quick proof via maximal correlation}},
Commun. Inf. Syst. \textbf{16} (2016), 111--115.

\bibitem{Courtade_GCI}
T.~A.~Courtade,
\textit{Convex-order minorants and an entropic Gaussian correlation inequality},
preprint, \href{https://arxiv.org/abs/2612.29273}{arXiv:2612.29273} (2026).

\bibitem{CFM}
T.~A.~Courtade, M.~Fathi and D.~Mikulincer,
\href{https://doi.org/10.5802/crmath.681}{\textit{Stochastic proof of the sharp symmetrized Talagrand inequality}},
C. R. Math. Acad. Sci. Paris \textbf{362} (2024), 1779--1784.

\bibitem{CFP}
T.~A.~Courtade, M.~Fathi and A.~Pananjady,
\href{https://doi.org/10.1109/TIT.2018.2808161}{\textit{Quantitative stability of the entropy power inequality}},
IEEE Trans. Inform. Theory \textbf{64} (2018), 5691--5703.

\bibitem{Courtade_Liu}
T.~A.~Courtade and J.~Liu,
\href{https://doi.org/10.1007/s12220-020-00398-y}{\textit{Euclidean forward--reverse Brascamp--Lieb inequalities: finiteness, structure, and extremals}},
J. Geom. Anal. \textbf{31} (2021), 3300--3350.

\bibitem{Courtade_Wang}
T.~A.~Courtade and E.~Wang,
\textit{Generalized Blaschke--Santal\'o-type inequalities, without symmetry restrictions},
preprint, \href{https://arxiv.org/abs/2509.08998}{arXiv:2509.08998} (2025).

\bibitem{Dembo_Cover_Thomas}
A.~Dembo, T.~M.~Cover and J.~A.~Thomas,
\href{https://doi.org/10.1109/18.104312}{\textit{Information theoretic inequalities}},
IEEE Trans. Inform. Theory \textbf{37} (1991), 1501--1518.

\bibitem{DE1997}
P.~Dupuis and R.~S.~Ellis,
\href{https://doi.org/10.1002/9781118165904}{\textit{A Weak Convergence Approach to the Theory of Large Deviations}},
Wiley Series in Probability and Statistics, John Wiley \& Sons, New York, 1997.

\bibitem{EM}
R.~Eldan and D.~Mikulincer,
\href{https://doi.org/10.1007/s00440-020-00967-w}{\textit{Stability of the Shannon--Stam inequality via the F\"ollmer process}},
Probab. Theory Related Fields \textbf{177} (2020), 891--922.

\bibitem{Eskenazis_Moschidis}
A.~Eskenazis and G.~Moschidis,
\href{https://doi.org/10.1016/j.jfa.2020.108914}{\textit{The dimensional Brunn--Minkowski inequality in Gauss space}},
J. Funct. Anal. \textbf{280} (2021), Paper No.~108914.

\bibitem{Fathi_1}
M.~Fathi,
\href{https://doi.org/10.1214/18-ECP179}{\textit{A sharp symmetrized form of Talagrand's transport-entropy inequality for the Gaussian measure}},
Electron. Commun. Probab. \textbf{23} (2018), Paper No.~81.

\bibitem{FraMey}
M.~Fradelizi and M.~Meyer,
\href{https://doi.org/10.1007/s00209-006-0078-z}{\textit{Some functional forms of Blaschke--Santal\'o inequality}},
Math. Z. \textbf{256} (2007), 379--395.

\bibitem{Gardner_Zvavitch}
R.~J.~Gardner and A.~Zvavitch,
\href{https://doi.org/10.1090/S0002-9947-2010-04891-3}{\textit{Gaussian Brunn--Minkowski inequalities}},
Trans. Amer. Math. Soc. \textbf{362} (2010), 5333--5353.

\bibitem{Gozlan}
N.~Gozlan,
\href{https://doi.org/10.1093/imrn/rnab087}{\textit{The deficit in the Gaussian log-Sobolev inequality and inverse Santal\'o inequalities}},
Int. Math. Res. Not. IMRN (2022), no.~17, 12940--12983.

\bibitem{Han_Zhu}
B.-X.~Han and Z.-N.~Zhu,
\textit{Sharp Poincar\'e interpolation along Wasserstein geodesics},
preprint, \href{https://arxiv.org/abs/2607.10769}{arXiv:2607.10769} (2026).

\bibitem{Kol26}
A.~V.~Kolesnikov,
\href{https://mathjournals.org/mmj/2026-026-004/2026-026-004-002.html}{\textit{Homogeneous maximizers of the Blaschke--Santal\'o-type functionals}},
Mosc. Math. J. \textbf{26} (2026), 459--488.

\bibitem{KLR25}
A.~V.~Kolesnikov, G.~Livshyts and L.~Rotem,
\textit{On $p$-Brunn--Minkowski and Brascamp--Lieb inequalities},
preprint, \href{https://arxiv.org/abs/2507.12099}{arXiv:2507.12099} (2025).

\bibitem{LM}
R.~Lata{\l}a and D.~Matlak,
\href{https://doi.org/10.1007/978-3-319-45282-1_17}
{\textit{Royen's proof of the Gaussian correlation inequality}},
in \textit{Geometric Aspects of Functional Analysis},
Lecture Notes in Math., vol.~2169,
Springer, Cham, 2017, pp.~265--275.

\bibitem{Lehec09}
J.~Lehec,
\href{https://doi.org/10.1016/j.crma.2008.11.015}{\textit{A direct proof of the functional Santal\'o inequality}},
C. R. Math. Acad. Sci. Paris \textbf{347} (2009), 55--58.

\bibitem{Lehec09-2}
J.~Lehec,
\href{https://doi.org/10.1007/s00013-008-3014-0}{\textit{Partitions and functional Santal\'o inequalities}},
Arch. Math. (Basel) \textbf{92} (2009), 89--94.

\bibitem{Lehec25}
J.~Lehec,
\href{https://doi.org/10.5802/crmath.849}{\textit{On the stochastic proof of the Blaschke--Santal\'o inequality}},
C. R. Math. Acad. Sci. Paris \textbf{364} (2026), 599--604.

\bibitem{Leindler}
L.~Leindler,
\href{https://acta.bibl.u-szeged.hu/14358/}{\textit{On a certain converse of H\"older's inequality. II}},
Acta Sci. Math. (Szeged) \textbf{33} (1972), 217--223.

\bibitem{Lieb}
E.~H.~Lieb,
\href{https://doi.org/10.1007/BF01940328}{\textit{Proof of an entropy conjecture of Wehrl}},
Comm. Math. Phys. \textbf{62} (1978), 35--41.

\bibitem{Lieb_Gaussian}
E.~H.~Lieb,
\href{https://doi.org/10.1007/BF01233426}{\textit{Gaussian kernels have only Gaussian maximizers}},
Invent. Math. \textbf{102} (1990), 179--208.

\bibitem{Liu_Courtade_Cuff_Verdu}
J.~Liu, T.~A.~Courtade, P.~W.~Cuff and S.~Verd\'u,
\href{https://doi.org/10.3390/e20060418}{\textit{A forward--reverse Brascamp--Lieb inequality: entropic duality and Gaussian optimality}},
Entropy \textbf{20} (2018), Paper No.~418.

\bibitem{Loomis_Whitney}
L.~H.~Loomis and H.~Whitney,
\href{https://doi.org/10.1090/S0002-9904-1949-09320-5}{\textit{An inequality related to the isoperimetric inequality}},
Bull. Amer. Math. Soc. \textbf{55} (1949), 961--963.

\bibitem{Madiman_Barron}
M.~Madiman and A.~Barron,
\href{https://doi.org/10.1109/TIT.2007.899484}{\textit{Generalized entropy power inequalities and monotonicity properties of information}},
IEEE Trans. Inform. Theory \textbf{53} (2007), 2317--2329.


\bibitem{Milman}
E.~Milman,
\href{https://doi.org/10.1007/s00440-025-01445-x}
{\textit{Gaussian correlation via inverse Brascamp--Lieb}},
Probab. Theory Related Fields \textbf{196} (2026),
1161--1175.

\bibitem{MNT_GCMPI}
E.~Milman, S.~Nakamura and H.~Tsuji,
\textit{The Gaussian conjugate Rogers--Shephard inequality},
preprint, \href{https://arxiv.org/abs/2602.07981}{arXiv:2602.07981} (2026).

\bibitem{MNT_Heterovariant}
E.~Milman, S.~Nakamura and H.~Tsuji,
\textit{Gaussian inequalities with different covariance matrices -- the heterovariant Gaussian Brunn--Minkowski inequality},
preprint, \href{https://arxiv.org/abs/2610.13596}{arXiv:2610.13596} (2026).

\bibitem{NT25}
S.~Nakamura and H.~Tsuji,
\href{https://doi.org/10.4171/JEMS/1720}{\textit{The functional volume product under heat flow}},
J. Eur. Math. Soc. (2025), published online first.

\bibitem{NT_Legendre}
S.~Nakamura and H.~Tsuji,
\href{https://doi.org/10.1007/s00222-025-01382-5}{\textit{A generalized Legendre duality relation and Gaussian saturation}},
Invent. Math. \textbf{243} (2026), 607--655.

\bibitem{NT_AJM}
S.~Nakamura and H.~Tsuji,
\textit{Hypercontractivity beyond Nelson's time and its applications to
Blaschke--Santal\'o inequality and inverse Santal\'o inequality},
Amer. J. Math., to appear,
\href{https://arxiv.org/abs/2212.02866}{arXiv:2212.02866}.


\bibitem{NT_GCI}
S.~Nakamura and H.~Tsuji,
\textit{The Gaussian correlation inequality for centered convex sets and the case of equality},
preprint, \href{https://arxiv.org/abs/2504.04337}{arXiv:2504.04337} (2025).





\bibitem{NT}
P.~Nayar and T.~Tkocz,
\href{https://doi.org/10.1090/S0002-9939-2013-11609-6}
{\textit{A note on a Brunn--Minkowski inequality for the Gaussian measure}},
Proc. Amer. Math. Soc. \textbf{141} (2013), 4027--4030.


\bibitem{Pinsker}
M.~S.~Pinsker,
\textit{Information and Information Stability of Random Variables and Processes},
Holden-Day, San Francisco, 1964.

\bibitem{Prekopa}
A.~Pr\'ekopa,
\href{https://acta.bibl.u-szeged.hu/14411/}{\textit{On logarithmic concave measures and functions}},
Acta Sci. Math. (Szeged) \textbf{34} (1973), 335--343.

\bibitem{Royen}
T.~Royen,
\href{https://www.pphmj.com/abstract/8713.htm}{\textit{A simple proof of the Gaussian correlation conjecture extended to some multivariate gamma distributions}},
Far East J. Theor. Stat. \textbf{48} (2014), 139--145.

\bibitem{Shannon}
C.~E.~Shannon,
\textit{A mathematical theory of communication},
Bell System Tech. J. \textbf{27} (1948), \href{https://doi.org/10.1002/j.1538-7305.1948.tb01338.x}{379--423} and \href{https://doi.org/10.1002/j.1538-7305.1948.tb00917.x}{623--656}.

\bibitem{Shlyakhtenko}
D.~Shlyakhtenko,
\href{https://doi.org/10.1073/pnas.0706451104}{\textit{Shannon's monotonicity problem for free and classical entropy}},
with an appendix by H.~Schultz,
Proc. Natl. Acad. Sci. USA \textbf{104} (2007), 15254--15258.

\bibitem{S1958}
M.~Sion,
\href{https://doi.org/10.2140/pjm.1958.8.171}{\textit{On general minimax theorems}},
Pacific J. Math. \textbf{8} (1958), no.~1, 171--176.

\bibitem{Stam}
A.~J.~Stam,
\href{https://doi.org/10.1016/S0019-9958(59)90348-1}{\textit{Some inequalities satisfied by the quantities of information of Fisher and Shannon}},
Inform. and Control \textbf{2} (1959), 101--112.

\bibitem{S1965}
V.~Strassen,
\href{https://doi.org/10.1214/aoms/1177700153}{\textit{The existence of probability measures with given marginals}},
Ann. Math. Statist. \textbf{36} (1965), no.~2, 423--439.

\bibitem{Talagrand}
M.~Talagrand,
\href{https://doi.org/10.1007/BF02249265}{\textit{Transportation cost for Gaussian and other product measures}},
Geom. Funct. Anal. \textbf{6} (1996), 587--600.

\bibitem{Tehranchi}
M.~R.~Tehranchi,
\href{https://doi.org/10.1214/17-ECP89}
{\textit{Inequalities for the Gaussian measure of convex sets}},
Electron. Commun. Probab. \textbf{22} (2017),
Paper No.~51.

\bibitem{Theobald}
C.~M.~Theobald,
\href{https://doi.org/10.1017/S0305004100051070}{\textit{An inequality for the trace of the product of two symmetric matrices}},
Math. Proc. Cambridge Philos. Soc. \textbf{77} (1975), 265--267.

\bibitem{Tulino_Verdu}
A.~M.~Tulino and S.~Verd\'u,
\href{https://doi.org/10.1109/TIT.2006.880066}{\textit{Monotonic decrease of the non-Gaussianness of the sum of independent random variables: a simple proof}},
IEEE Trans. Inform. Theory \textbf{52} (2006), 4295--4297.

\bibitem{Villani_Topics}
C.~Villani,
\href{https://doi.org/10.1090/gsm/058}{\textit{Topics in Optimal Transportation}},
Graduate Studies in Mathematics, vol.~58, American Mathematical Society, Providence, RI, 2003.

\bibitem{Villani_OT_OldNew}
C.~Villani,
\href{https://doi.org/10.1007/978-3-540-71050-9}{\textit{Optimal Transport: Old and New}},
Grundlehren der mathematischen Wissenschaften, vol.~338, Springer, Berlin, 2009.

\bibitem{Zhang22}
R.~Zhang,
\href{https://doi.org/10.4171/90-2/51}{\textit{The Brascamp--Lieb inequality and its influence on Fourier analysis}},
in \textit{The Physics and Mathematics of Elliott Lieb -- The 90th Anniversary}, Vol.~II,
EMS Press, Berlin, 2022, 585--628.

\end{thebibliography}
\end{document}